\documentclass[11pt,twoside]{article}
\usepackage{amsfonts}
\usepackage{amsmath,amssymb}
\usepackage{multicol}
\usepackage{graphicx}
\usepackage{caption}
\usepackage{subfigure}
\usepackage{cite}
\usepackage{tikz}
\usepackage{graphicx}
\usetikzlibrary{calc,backgrounds}
\usepackage[pagewise]{lineno}

\newtheorem{theorem}{Theorem}[section]
\newtheorem{lemma}[theorem]{Lemma}

\newtheorem{definition}[theorem]{Definition}
\newtheorem{remark}[theorem]{Remark}
\newtheorem{proposition}[theorem]{Proposition}

\numberwithin{equation}{section}
\newenvironment{proof}[1][Proof]{\noindent\textbf{#1.} }{\hfill $\Box$}

\allowdisplaybreaks \numberwithin{equation}{section}
\makeatletter
\begin{document}
\author{Suobing Zhang$^{a,b}$, Fu-Jie Jia$^{c}$,  Wei-Jie Sheng$^{d}$ and Zhi-Cheng Wang$^{b,}$ \thanks{Corresponding author (wangzhch@lzu.edu.cn).} \\
$^{a}$ School of Sciences, Southwest Petroleum University,\\
Chengdu, Sichuan 610500, People's Republic of China\\
$^{b}$ School of Mathematics and Statistics, Lanzhou University,\\
Lanzhou, Gansu 730000, People's Republic of China\\
$^{c}$ School of Mathematics \& Data Science,
Shaanxi University of Science \& Technology,
\\
Xi'an, Shaanxi 710021, People's Republic of China\\
$^{d}$ School of Mathematics, Harbin Institute of Technology, \\
Harbin, Heilongjiang 150001, People's Republic of China
}
\title{\textbf{Propagation phenomena of combustion reaction-diffusion equations in funnel-shaped domains}}

\date{}

\maketitle
\begin{abstract}
This paper is devoted to the large-time dynamics of solutions of combustion reaction-diffusion equations in funnel-shaped domains $\Omega$ of $\mathbb{R}^N$. Here, the funnel-shaped domain $\Omega$ consists of a straight part on the left and a conical part on the right. We first prove that there exists a unique axisymmetric entire solution $u$ emanating from a planar front in the straight part of $\Omega$ in a weighted sense. We then prove that $u$ always propagates completely in $\Omega$ when $N=2$, whereas for $N\geq 3$, $u$ either propagates completely in $\Omega$ or is blocked. Moreover, we prove that in all cases $u$ is a transition front. Finally, for $N\geq 3$, we establish sufficient geometric conditions for complete propagation and blocking.


\end{abstract}

\section{Introduction}

In this paper, we study the the following reaction-diffusion equations:
\begin{equation}\label{R-Dequ}
\left\{\begin{array}{l}
u_t=\Delta u+f(u),\quad t\in\mathbb{R},\;x\in\overline{\Omega},\\
\nu\cdot\nabla u=0,\quad\quad\quad\; t\in\mathbb{R},\;x\in\partial\Omega,
\end{array}\right.
\end{equation}
where $u_t:=\partial u/\partial t$ and $x:=(x_1,x_2,\cdots,x_N)$, and the vector $\nu=\nu(x)$ is the outward unit normal on the boundary $\partial\Omega$. The unbounded smooth domain
$\Omega\subset\mathbb{R}^N$ ($N\geq2$) is made up of a straight part and a conical part.
Namely, the left part $\Omega^-:=\Omega\cap\{x\in\mathbb{R}^N:\;x_1\leq0\}$ is a straight half-cylinder along the -$x_1$ direction with cross-section of radius $R>0$,
\begin{figure}
  \centering
  \includegraphics[width=11cm]{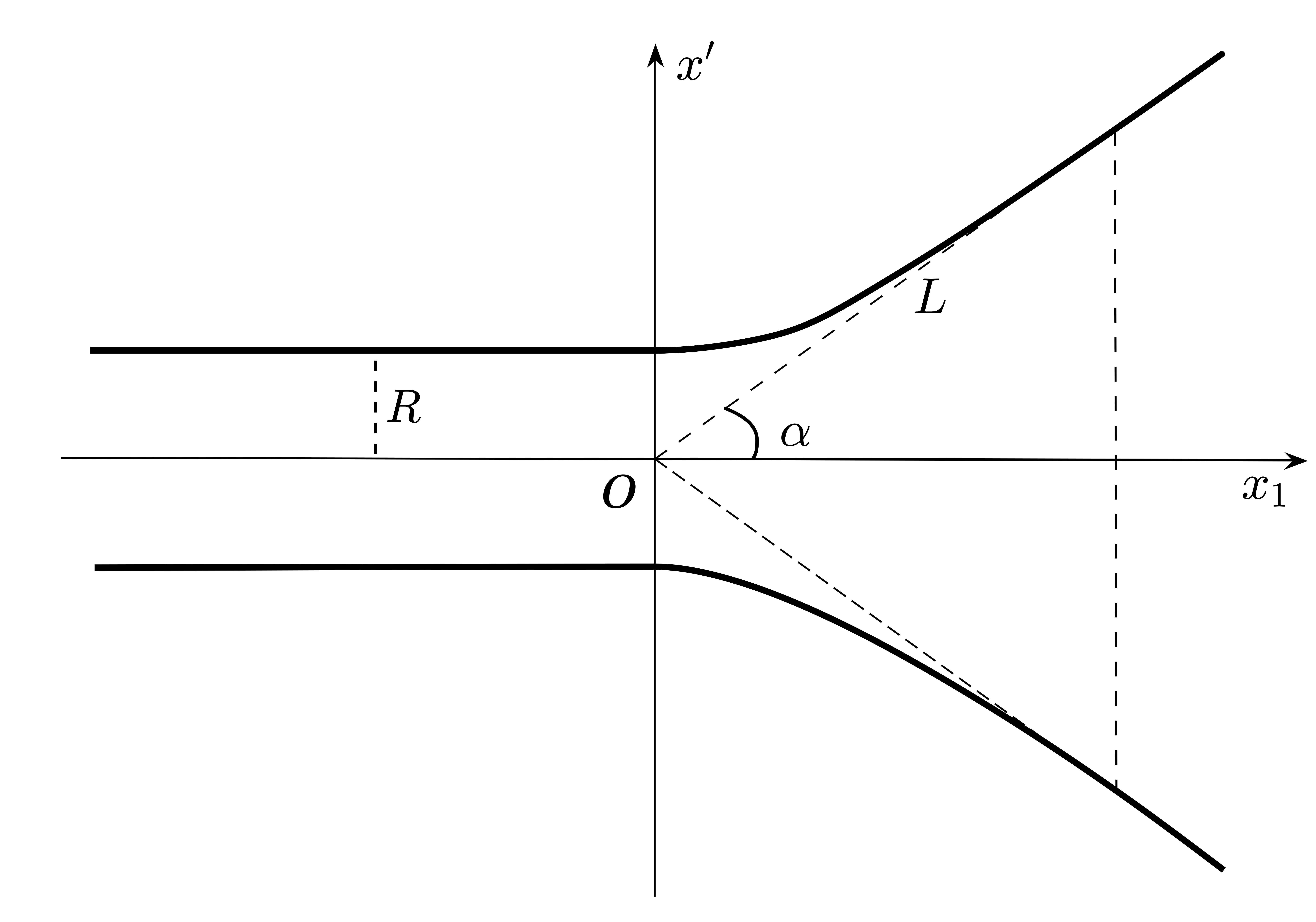}\\
  \caption{A schematic diagram for funnel-shaped domains.}\label{fsjpg}
\end{figure}
and the right part $\Omega^+:=\Omega\backslash\Omega^-$ is a cone-like set with respect to the $x_1$-axis with opening angle $\alpha\geq0$.
We express it mathematically as:
\begin{equation}\label{def of Omega}
\Omega=\left\{x=\left(x_1,x'\right)\in\Bbb{R}^N:\; x_1\in\Bbb{R},\;\left|x'\right|<h(x_1)\right\},
\end{equation}
where $|\cdot|$ represents the Euclidean norm and $h\in C^{2,p}(\Bbb{R})$ $(0<p<1)$ is a function satisfying $h:\Bbb{R}\rightarrow\Bbb{R}^+$ and
\begin{equation}\label{def of h}
\left\{\begin{array}{l}
0\leq h'\leq\tan\alpha\quad{\rm in}\;\Bbb{R},\quad\quad\quad\quad\quad\quad\quad{\rm for~some~ angle}\;\alpha\in[0,\pi/2),\\
h=R\quad{\rm in}\;(-\infty,0],\qquad\qquad\quad\quad\quad\quad{\rm for~some~radius}\;R>0,\\
h(x_1)=x_1\tan\alpha\quad{\rm in}\;[L\cos\alpha,+\infty),\quad{\rm for ~some}\;L>R\;{\rm when}\;\alpha\neq0.
\end{array}\right.
\end{equation}
Such a definition was first  given by Hamel and Zhang \cite[(1.7) and (1.8)]{Hamel2023}). An example of funnel-shaped domains is shown in Figure \ref{fsjpg}, see also Figure 1 in \cite{Hamel2023}).
Clearly, $\Omega$ is rotationally invariant with respect to the $x_1$-axis and is uniquely determined by parameters $R$, $\alpha$ and $L$. We refer to such a domain as funnel-shaped.
In particular, the domain $\Omega$ becomes a straight cylinder in $\Bbb{R}^N$ with cross-section of radius $R$ when $\alpha=0$.
Throughout the paper, we assume that
the nonlinear reaction term $f$ is of combustion type, namely, $f:[0,1]\rightarrow\Bbb{R}$ is a $C^{1,1}$ function and there is $\theta\in(0,1)$ such that
\begin{equation}\label{fcondition}
f=0\quad{\rm in}\;[0,\theta]\cup\{1\},\quad f>0\;{\rm in}\;(\theta,1)\quad{\rm and}\quad f'(1)<0.
\end{equation}
The constant $\theta$ is called the ignition temperature. For mathematical convenience, we assume that $f(u)=0$ for $u\in(-\infty,0)$ and $f(u)=f'(1)(u-1)$ for $u\in(1,+\infty)$. After this extension, $f$ is a $C^{1,1}(\Bbb{R},\Bbb{R})$ function.
In addition, there exist a constant $\delta_1>0$ small enough with $0<\delta_1<\min\{\theta/2,1-\theta\}$ and a constant $\kappa>0$ such that
\begin{equation}\label{deltakappa}
f(u)=0\quad\text{for\;all}\;u\leq\theta\quad\text{and}\quad f'(u)\leq-\kappa\quad\text{for\;all}\;u\geq1-\delta_1.
\end{equation}

The main objective of this paper is to investigate the propagation properties of entire solutions $u=u(t,x)$ of \eqref{R-Dequ} under assumptions \eqref{def of Omega}--\eqref{deltakappa}. A solution is said to be \emph{entire} if it is defined for all $t\in\mathbb{R}$. Before stating our main results, we recall some classical results on traveling fronts, transition fronts and propagation phenomena.

\subsection{Traveling fronts}

Reaction-diffusion equations and systems are widely used to model a variety of phenomena in physics, chemistry, biology and ecology, including heat conduction, combustion, population dynamics and wave propagation in the Belousov--Zhabotinskii reaction. See \cite{Aronson1975,Fife1977,Aronson1978,Belousov1959,Berestycki1985} and the references therein. Traveling fronts play a central role in the study of propagation phenomena. Under assumption \eqref{fcondition}, the one-dimensional reaction-diffusion equation $u_t=u_{xx}+f(u)$ in $\mathbb{R}$ admits a traveling front of the form $u(t,x)=\phi(x-ct)$, where $c>0$ is the wave speed and $\phi:\mathbb{R}\to(0,1)$ is a strictly decreasing wave profile. After a suitable translation, we have
\begin{equation}\label{planart-f}
\left\{
\begin{aligned}
&\phi''+c\phi'+f(\phi)=0\quad\text{in }\mathbb{R},\\
&\phi(-\infty)=1,\quad \phi(+\infty)=0,\quad \phi(0)=\theta.
\end{aligned}
\right.
\end{equation}
We refer to \cite{Aronson1975,Berestycki1985,shen2017} for related results. Since $f=0$ on $[0,\theta]$ and $\phi$ is strictly decreasing, it follows from \eqref{planart-f} that
\[
\phi(s)=\theta e^{-cs},\quad s\geq 0.
\]
In particular, we have
\begin{equation}\label{expas01}
\lim_{s\to+\infty}\frac{\phi'(s)}{\phi(s)}=-c.
\end{equation}
Furthermore, there exist positive constants $\lambda_1$, $C_i$ and $D_i$ $(i=1,2,3,4)$ such that
\begin{equation}\label{expas}
\left\{
\begin{aligned}
&C_1e^{-cs}\leq\phi(s)\leq C_2e^{-cs},
\quad D_1e^{-cs}\leq-\phi'(s)\leq D_2e^{-cs},
\quad s\geq 0,\\
&C_3e^{\lambda_1s}\leq1-\phi(s)\leq C_4e^{\lambda_1s},
\quad D_3e^{\lambda_1s}\leq-\phi'(s)\leq D_4e^{\lambda_1s},
\quad s<0.
\end{aligned}
\right.
\end{equation}

\subsection{Transition fronts}

For any $e\in\mathbb{S}^{N-1}$, the planar traveling front
$u(t,x)=\phi(x\cdot e-ct)$ in $\mathbb{R}^N$ is stationary in the frame
moving with velocity $ce$. At each fixed time, its level sets are parallel
hyperplanes orthogonal to $e$. Nonplanar traveling fronts arise in models of
premixed Bunsen flames and of the Belousov--Zhabotinskii reaction.
For results on V-shaped, pyramidal and conical fronts, we refer the reader to
\cite{Bonnet1999,Bu2018,Ninomiya1,Ninomiya2,Niu2018,Guo2021,Hamel22,Hamel41,Wang2016,ZW2026d}.
Berestycki and Hamel~\cite{Berestycki2007,Berestycki2012} introduced the
notion of a transition front to encompass both traveling fronts and fronts
whose shape changes with time. We recall their definition in the present setting.
Let $d_\Omega$ denote the geodesic distance in $\overline{\Omega}$.
For nonempty subsets $A,B$ of $\overline{\Omega}$ and $x\in\overline{\Omega}$, we set
\[
d_\Omega(A,B)=\inf_{a\in A,\,b\in B}d_\Omega(a,b),
\qquad
d_\Omega(x,A)=d_\Omega(\{x\},A).
\]
Consider two families $(\Omega_t^\pm)_{t\in\mathbb{R}}$ of nonempty open
subsets of $\Omega$ such that, for every $t\in\mathbb{R}$,
\begin{equation}\label{transition fronts1}
\left\{
\begin{aligned}
&\Omega_t^+\cap\Omega_t^-=\emptyset,\\
&\partial\Omega_t^+\cap\Omega
 =\partial\Omega_t^-\cap\Omega=:\Gamma_t\neq\emptyset,\\
&\Omega_t^+\cup\Omega_t^-\cup\Gamma_t=\Omega,\\
&\sup_{x\in\Omega_t^+}d_\Omega(x,\Gamma_t)
 =\sup_{x\in\Omega_t^-}d_\Omega(x,\Gamma_t)=+\infty.
\end{aligned}
\right.
\end{equation}
For each choice of sign, we further assume that
\begin{equation}\label{transition fronts2}
\lim_{r\to+\infty}\,
\inf_{\substack{t\in\mathbb{R}\\ x\in\Gamma_t}}\,
\sup_{\substack{y\in\Omega_t^\pm\\ d_\Omega(x,y)\leq r}}
d_\Omega(y,\Gamma_t)=+\infty.
\end{equation}
By \eqref{transition fronts2}, for every $M>0$ there exists $r_M>0$
such that, for every $t\in\mathbb{R}$ and $x\in\Gamma_t$, there exist
points $y^\pm=y^\pm_{t,x}$ satisfying
\begin{equation}\label{transition fronts3}
y^\pm\in\Omega_t^\pm,\quad
d_\Omega(x,y^\pm)\leq r_M,\quad
d_\Omega(y^\pm,\Gamma_t)\geq M.
\end{equation}
Finally, we assume that each interface $\Gamma_t$ can be covered by $n$ rotated
graphs, where $n\geq1$ is an integer independent of $t$. More precisely,
for every $t\in\mathbb{R}$, there exist open sets
$\omega_{i,t}\subset\mathbb{R}^{N-1}$, continuous functions
$\psi_{i,t}:\omega_{i,t}\to\mathbb{R}$ and rotations $R_{i,t}$ of
$\mathbb{R}^N$, $1\leq i\leq n$, such that
\begin{equation}\label{transition fronts4}
\Gamma_t\subset\bigcup_{i=1}^n
R_{i,t}\bigl(\{(\xi,\psi_{i,t}(\xi)):\xi\in\omega_{i,t}\}\bigr).
\end{equation}

\begin{definition}[\cite{Berestycki2007,Berestycki2012}]\label{def1}
A classical solution $u:\mathbb{R}\times\overline{\Omega}\to(0,1)$
of \eqref{R-Dequ} is called a \emph{transition front connecting $0$ and $1$}
if there exist families $(\Omega_t^\pm)_{t\in\mathbb{R}}$ and
$(\Gamma_t)_{t\in\mathbb{R}}$ satisfying \eqref{transition fronts1},
\eqref{transition fronts2} and \eqref{transition fronts4} such that,
for every $\varepsilon>0$, there exists $M_\varepsilon>0$ for which
\begin{equation}\label{def2}
\left\{
\begin{aligned}
u(t,x)&\geq 1-\varepsilon
&&\text{if }x\in\overline{\Omega_t^+}\ \text{and }d_\Omega(x,\Gamma_t)\geq M_\varepsilon,\\
u(t,x)&\leq\varepsilon
&&\text{if }x\in\overline{\Omega_t^-}\ \text{and }d_\Omega(x,\Gamma_t)\geq M_\varepsilon
\end{aligned}
\right.
\end{equation}
for all $t\in\mathbb{R}$. Moreover, $u$ is said to have a \emph{global mean speed}
$\gamma\geq0$ if
\begin{equation}\label{gammat-gammas}
\lim_{|t-s|\to+\infty}\frac{d_\Omega(\Gamma_t,\Gamma_s)}{|t-s|}=\gamma.
\end{equation}
\end{definition}

For homogeneous bistable reaction-diffusion equations in $\mathbb{R}^N$,
Hamel~\cite{Hamel2016} proved that all transition fronts connecting $0$ and $1$
have the same global mean speed, namely $|c_f|$, where $c_f$ denotes the
signed speed of the corresponding planar traveling front. He also constructed
nonstandard transition fronts whose level sets change shape over time.
Bu, Guo and Wang~\cite{Bu2019jdde} extended these results of Hamel~\cite{Hamel2016}
to combustion reaction-diffusion equations in $\mathbb{R}^N$.
Sheng, Wang and Wang~\cite{sww2021,sww2022} studied front propagation
in time-periodic bistable Lotka--Volterra competition-diffusion
systems and in the Belousov--Zhabotinskii reaction-diffusion system.
For further results on transition fronts, we refer to
\cite{Ding2015,Hamel2016Trans,Sheng2018,shen2017,Guo2025mathann,ZWJ2025}.

\subsection{Some classic results on propagation dynamics}

In this subsection, we review the role of domain geometry in front
propagation for equations of the form \eqref{R-Dequ}.
Let $u$ be an entire solution emanating from the planar front
$\phi(x_1-ct)$ in the sense that
\begin{equation}\label{classpastcondition}
\lim_{t\to-\infty}\,\sup_{x\in\overline{\Omega}}\,
\bigl|u(t,x)-\phi(x_1-ct)\bigr|=0.
\end{equation}
We say that \emph{blocking} occurs if there exists a function $u_\infty$
on $\overline{\Omega}$ such that
\begin{equation}\label{def block}
\left\{
\begin{aligned}
u(t,\cdot)&\to u_\infty
&&\text{locally uniformly in }\overline{\Omega}\text{ as }t\to+\infty,\\
u_\infty(x)&\to0
&&\text{as }x_1\to+\infty\text{ with }x\in\overline{\Omega}.
\end{aligned}
\right.
\end{equation}
We say that \emph{complete propagation} occurs if
\begin{equation}\label{def compro}
u(t,\cdot)\to1\quad\text{locally uniformly in }\overline{\Omega}
\quad\text{as }t\to+\infty.
\end{equation}

When $\alpha=0$ in~\eqref{def of h}, $\Omega$ is a straight cylinder
centered on the $x_1$-axis. For bistable equations with positive
planar wave speed, Guo, Hamel and Sheng~\cite{Guo2020} proved that every
transition front connecting $0$ and $1$ in such a cylinder is a planar
traveling front. An abrupt widening of the cylinder, however,
can block an incoming front~\cite{Berestycki2019cv,Chapuisat2005}.
For the bistable problem, Berestycki, Bouhours and
Chapuisat~\cite{Berestycki2019cv} proved that if the cross sections are
nonincreasing in $x_1$ with respect to set inclusion, then the
solution of \eqref{R-Dequ} emanating from the planar front propagates
completely in the sense of~\eqref{def compro}.
They also established complete propagation when the domain is star-shaped
with respect to the $x_1$-axis and contains a straight cylinder of
sufficiently large radius centered on that axis.
For related results on propagation in spatially or temporally periodic
media and on the formation of propagating terraces, see
\cite{Ducasse2018,Ducrot2016,Giletti2020,sww2023cv,Ducrot2014Trans}.
The classification and asymptotic behavior of transition fronts in domains
with multiple branches were studied in \cite{Guo2020cv,Guo2020}.
For bistable equations in domains with cylindrical branches, Guo, Hamel and
Sheng considered time-increasing entire solutions emanating from planar
fronts in some of the branches. They proved that, in the case of complete
propagation, each such solution is a transition front with global mean speed
equal to the planar wave speed. Moreover, it converges to planar fronts in
the remaining branches as $t\to+\infty$. In addition, Berestycki, Caffarelli and Nirenberg~\cite{Berestycki1997} established several monotonicity and symmetry results for positive solutions of semilinear elliptic equations in unbounded domains. They also obtained a one-dimensional symmetry result for bounded solutions that are monotone in some direction in $\mathbb{R}^2$.

In the exterior domain $\Omega=\mathbb{R}^N\setminus K$, where $K$ is a
smooth compact obstacle, Berestycki, Hamel and Matano~\cite{Berestycki2009}
constructed an entire solution emanating from a bistable planar front.
They proved that if $K$ is star-shaped or directionally convex with respect
to some hyperplane, then the solution converges uniformly in
$\overline{\Omega}$ to the same planar front as $t\to+\infty$.
Li~\cite{Li2021} established an analogous convergence result for time-periodic
bistable equations under the assumption of complete propagation.
Guo and Monobe~\cite{Guo2021mathann} proved that if an entire solution
emanating from a V-shaped front propagates completely in the sense of
\eqref{def compro}, then it recovers the shape of the incoming front
after passing the obstacle.
For further results on the influence of obstacles, spatial heterogeneities
and habitat geometry on propagation and population persistence, we refer to
\cite{Dowdall2018,Caputo2011,Ducrot2014Trans,AZ2017,Lewis2000,Sneyd1997,Roques2008,Nadin2015,Jia2024}.

For $\alpha>0$, the cross-sectional radius of the funnel-shaped domain
$\Omega$ defined by \eqref{def of Omega}--\eqref{def of h} grows linearly
as $x_1\to+\infty$. The planar front $\phi(x_1-ct)$ satisfies the Neumann
boundary condition in \eqref{R-Dequ} along the straight part of the boundary
but fails to do so along the conical part. It is therefore natural to ask
whether there exists an entire solution emanating from the planar front
in the straight part of $\Omega$ and, if so, how the widening of the domain
affects its long-time behavior.
In the bistable case, Hamel and Zhang~\cite{Hamel2023} proved the existence
and uniqueness of such an entire solution $u$. They further established that
$u$ either propagates completely in the sense of~\eqref{def compro} or is
blocked in the sense of~\eqref{def block}. In both cases, $u$ is a transition
front.

\subsection{The present work}

Motivated by \cite{Hamel2023,Berestycki2009,Wang2016,Guo2021mathann,sww2023cv},
we study front propagation for \eqref{R-Dequ} under the combustion
assumption \eqref{deltakappa} in the funnel-shaped domains $\Omega$
defined by \eqref{def of Omega}--\eqref{def of h}.
We first construct an entire solution $u=u(t,x)$ of \eqref{R-Dequ}
by means of sub- and supersolutions and the comparison principle.
This solution emanates from the planar front $\phi(x_1-ct)$ in the
weighted sense that
\begin{equation}\label{past condition}
\lim_{t\to-\infty}\,\sup_{x\in\overline{\Omega}}\,
\frac{\bigl|u(t,x)-\phi(x_1-ct)\bigr|}{\phi^\beta(x_1-ct)}=0
\end{equation}
for some $\beta\in(0,1)$. We further prove that $u$ is unique among
bounded entire solutions of \eqref{R-Dequ} satisfying \eqref{past condition}.
Since $0<\phi<1$, condition \eqref{past condition} implies
\eqref{classpastcondition}. The additional control it provides ahead
of the front plays a key role in the proof of uniqueness. Indeed,
$f$ vanishes on $[0,\theta]$, so that $f'(0)=0$. To overcome this
degeneracy, we use perturbations proportional to $\phi^\beta$ in the
comparison argument.

We next prove that $u$ propagates completely in every admissible
funnel-shaped domain when $N=2$. In this case, a logarithmic cutoff
argument shows that the stationary limit $u_\infty$ is constant and
hence equal to $1$. For $N\geq3$, we establish a dichotomy between
complete propagation and blocking (see Theorem~\ref{Ngeq3thm}).
Since every value in $[0,\theta]$ is an equilibrium, a key difficulty
in proving this dichotomy is to rule out intermediate limiting states.
To this end, we combine spatial decay estimates derived from
\eqref{past condition} with energy comparisons and stability estimates
adapted from Cabr\'e, Figalli, Ros-Oton and Serra~\cite{Cabre2020}.

We also prove that $u$ is a transition front in both cases.
If complete propagation occurs in the sense of~\eqref{def compro},
the global mean speed of $u$ coincides with the speed $c$ of the
incoming planar front. As $t\to+\infty$, each level set in the conical
part of $\Omega$ remains within a bounded distance of the sphere of
radius $ct-\frac{N-1}{c}\ln t$ centered at the origin, and $u$ converges
locally along the level set to a planar front propagating in the outward
radial direction. If $u$ is blocked
in the sense of~\eqref{def block}, its interfaces can be chosen to move
at speed $c$ for $t\leq0$ and to remain stationary for $t\geq0$.
Consequently, $u$ has no global mean speed.

Finally, for $N\geq3$, we obtain sufficient geometric conditions for
each of the two outcomes. Complete propagation occurs for all sufficiently
large inlet radii $R$, uniformly in $\alpha\in(0,\pi/2)$. If $\alpha$
is bounded away from $0$ and $L$ is bounded above, blocking occurs for
all sufficiently small $R$ with $R<L$. Thus, both phenomena occur in
suitably chosen funnel-shaped domains in every dimension $N\geq3$.
We conclude this section by recalling the definition of stability for
solutions of semilinear elliptic equations. For further details, we refer
to Dupaigne~\cite{Dupaigne2011}.

\begin{definition}[\cite{Dupaigne2011}]\label{def SS}
Let $f\in C^1(\mathbb R)$ and let $\mathcal D$ be a domain
in $\mathbb R^N$ with $N\geq1$.
A solution $W\in C^2(\overline{\mathcal D})$ of
$\Delta W+f(W)=0$ in $\mathcal D$ is said to be
\emph{stable} if
\begin{equation}\label{def semistable}
\int_{\mathcal D}
\left(|\nabla\varphi|^2-f'(W)\varphi^2\right)\,dx\geq0
\quad\text{for all }\varphi\in C_c^1(\overline{\mathcal D}).
\end{equation}
\end{definition}

\section{Main results}

In this section, we present the main results of this paper.
Our first result concerns the existence and qualitative properties
of an entire solution of \eqref{R-Dequ} satisfying
the weighted asymptotic condition \eqref{past condition}.

\begin{theorem}\label{wellposedness}
For any $R>0$ and $\alpha\in[0,\pi/2)$, problem \eqref{R-Dequ}
admits an entire solution $u=u(t,x)$ with the following properties.

\begin{enumerate}
\item[\textup{(I)}]
$0<u(t,x)<1$ and $u_t(t,x)>0$ for all
$(t,x)\in\mathbb R\times\overline{\Omega}$.
For each $t\in\mathbb R$, the function $u(t,\cdot)$ is
axisymmetric with respect to the $x_1$-axis in the sense that
it depends only on $x_1$ and $|x'|$, where
$x'=(x_2,\ldots,x_N)$.

\item[\textup{(II)}]
The solution $u$ emanates from the planar front $\phi(x_1-ct)$
in the sense of \eqref{past condition}.

\item[\textup{(III)}]
There exists a function $u_\infty\in C^2(\overline{\Omega})$
such that
\[
 u(t,\cdot)\longrightarrow u_\infty
 \quad\text{in }C^2_{\mathrm{loc}}(\overline{\Omega})
 \quad\text{as }t\to+\infty.
\]
Moreover, $0<u_\infty\leq1$ in $\overline{\Omega}$ and
$u_\infty$ satisfies
\begin{equation}\label{uinftyse}
\left\{
\begin{aligned}
 &\Delta u_\infty+f(u_\infty)=0
 &&\text{in }\Omega,\\
 &\nu\cdot\nabla u_\infty=0
 &&\text{on }\partial\Omega.
\end{aligned}
\right.
\end{equation}
Furthermore, $u_\infty$ is a stable solution of
\eqref{uinftyse} in the sense of \eqref{def semistable}.
\end{enumerate}
\end{theorem}

By the super- and subsolution method, we can prove that the entire solution $u(t,x)$ obtained in Theorem \ref{wellposedness} is unique.

\begin{theorem}\label{uniqueness}
Let $u(t,x)$ be the entire solution of \eqref{R-Dequ} and \eqref{past condition} given in Theorem \ref{wellposedness}. Then it is unique.
\end{theorem}

The following two theorems characterize the propagation dynamics
of the entire solution $u$ obtained in Theorem~\ref{wellposedness}.

\begin{theorem}\label{N=2thm}
Assume that $N=2$. For any $R>0$ and $\alpha\in[0,\pi/2)$, the solution
$u$ of \eqref{R-Dequ} and \eqref{past condition} given by Theorem \ref{wellposedness}
propagates completely in the sense of \eqref{def compro}.
\end{theorem}

\begin{theorem}\label{Ngeq3thm}
Assume that $N\ge3$. For any $R>0$ and $\alpha\in[0,\pi/2)$,
let $u$ be the solution of \eqref{R-Dequ} and \eqref{past condition} given by
Theorem \ref{wellposedness}. Then either $u$ propagates completely in the sense of \eqref{def compro} or it is blocked in the sense of \eqref{def block}.
\end{theorem}

We next prove that, in both cases, the entire solution $u$
is a transition front in the sense of Definition~\ref{def1}.
Moreover, $u$ has a global mean speed if and only if
it propagates completely.
To state these results, for $\lambda\in(0,1)$ and $t\in\mathbb R$,
we define the level and superlevel sets of $u(t,\cdot)$ by
\begin{equation}\label{LsuLs}
\mathcal A_\lambda(t)
=\{x\in\overline{\Omega}:u(t,x)=\lambda\},
\qquad
\mathcal B_\lambda(t)
=\{x\in\overline{\Omega}:u(t,x)>\lambda\}.
\end{equation}

\begin{theorem}\label{transitionfront-thm}
For each $R>0$ and $\alpha\in(0,\pi/2)$, we assume that $u$ is the solution of \eqref{R-Dequ} and \eqref{past condition} defined in Theorem \ref{wellposedness}. If $u$ propagates completely in the sense of \eqref{def compro}, then it is a transition front connection $0$ and $1$ with global mean speed $\gamma=c$. Moreover, $\left(\Gamma_t\right)_{t\in\Bbb{R}}$
and $\left(\Omega^\pm_t\right)_{t\in\Bbb{R}}$ in Definition \ref{def1} can be given by
\begin{equation}\label{lse1}
\begin{cases}
\Gamma_t=\left\{x \in \Omega: x_1=c t\right\} & \text { for } t \leq t_0, \\
\Gamma_t=\left\{x \in \Omega: x_1>0 \text { and }|x|=c t-\frac{N-1}{c} \ln t\right\} &~\text{for}~t>t_0
\end{cases}
\end{equation}
and
\begin{equation}\label{lse2}
\begin{cases}
\Omega_t^{\pm}=\left\{x \in \Omega: \pm\left(x_1-c t\right)<0\right\} & \text { for } t \leq t_0, \\
\Omega_t^{+}=\left\{x \in \Omega: x_1 \leq 0, \text { or } x_1>0 \text { and }|x|<c t-\frac{N-1}{c} \ln t\right\} & \text { for } t>t_0, \\
\Omega_t^{-}=\left\{x \in \Omega: x_1>0 \text { and }|x|>c t-\frac{N-1}{c} \ln t\right\} & \text { for } t>t_0,
\end{cases}
\end{equation}
where $t_0>0$ is large enough such that $c t-((N-1) / c) \ln t>L$ for all $t>t_0$.
Furthermore, the solution $u$ converges to planar fronts locally along its level sets as $t\rightarrow+\infty$.
Namely, for any $\lambda \in(0,1)$, any sequence $\left(t_n\right)_{n \in \mathbb{N}}$ diverging to $+\infty$ and any sequence $\left(x_n\right)_{n \in \mathbb{N}}$ in $\overline{\Omega}$ such that $u\left(t_n, x_n\right)=\lambda$, there holds
\begin{equation}\label{lse3}
u\left(t+t_n, x+x_n\right)-\phi\left(x \cdot \frac{x_n}{\left|x_n\right|}-c t+\phi^{-1}(\lambda)\right) \longrightarrow 0 \text { in } C_{(t, x) ; l o c}^{1,2}\left(\mathbb{R} \times \mathbb{R}^N\right) \text { as } n \rightarrow+\infty
\end{equation}
if $d\left(x_n, \partial \Omega\right) \rightarrow+\infty$ as $n \rightarrow+\infty$,
and the same limit holds with the additional restriction $x+x_n \in \overline{\Omega}$
if $\limsup _{n \rightarrow+\infty} d\left(x_n, \partial \Omega\right)<+\infty$.
Finally, for each $\lambda \in(0,1)$,
there exists $a^*>0$ such that the upper level set $\mathcal{B}_\lambda(t)$ satisfies
\begin{equation}\label{lse4}
\mathcal{C}_{a(t)-a^*} \subset \mathcal{B}_\lambda(t) \subset \mathcal{C}_{a(t)+a^*}
\end{equation}
for all $t$ large enough, where $\mathcal{C}_a$ and $a(t)$ are given by
\begin{equation}\label{lse5}
\mathcal{C}_a=\overline{\Omega^{-}} \cup\{x \in \overline{\Omega}:|x| \leq a\}, \quad a(t)=c t-\frac{N-1}{c} \ln t .
\end{equation}
\end{theorem}

\begin{theorem}\label{blocked-front-thm}
For any $R>0$ and $\alpha\in(0,\pi/2)$, let $u$ be the solution of \eqref{R-Dequ} satisfying \eqref{past condition} given by Theorem \ref{wellposedness}. If $u$ is blocked in the sense of \eqref{def block}, then $u$ is a transition front connecting $1$ and $0$ and has no global mean speed. More precisely, we can take
\begin{equation}\label{blocked-front-interfaces}
\left\{
\begin{array}{lll}
\Gamma_t=\{x\in\Omega:x_1=ct\}
& \text{and}\quad \Omega_t^\pm
=\{x\in\Omega:\pm(x_1-ct)<0\}
& \text{for } t\leq 0,\\[4pt]
\Gamma_t=\{x\in\Omega:x_1=0\}
& \text{and}\quad \Omega_t^\pm
=\{x\in\Omega:\pm x_1<0\}
& \text{for } t>0.
\end{array}
\right.
\end{equation}
\end{theorem}

Finally, we investigate how the geometry of the funnel-shaped
domain $\Omega$ affects the propagation dynamics of $u$ when $N\geq3$.
The following two theorems establish sufficient geometric conditions
for complete propagation and blocking, respectively.

\begin{theorem}\label{pr:large}
Assume that $N\geq 3$. There exists $R_0>0$ such that, for any $R\geq R_0$ and $\alpha\in(0,\pi/2)$, the unique solution $u$ of \eqref{R-Dequ} satisfying \eqref{past condition} propagates completely in the sense of \eqref{def compro}.
\end{theorem}

\begin{theorem}\label{pr:small}
Assume that $N\geq 3$. For any $L_*>0$ and
$\alpha_*\in(0,\pi/2)$, there exists $R_*>0$
such that, if
\[
    0<R\leq R_*,\qquad
    \alpha_*\leq\alpha<\frac{\pi}{2},\qquad
    R<L\leq L_*,
\]
then the unique solution $u$ of \eqref{R-Dequ} satisfying
\eqref{past condition} is blocked in the sense of \eqref{def block}.
\end{theorem}

The remainder of this paper is organized as follows.
In Section~\ref{sec-exist}, we prove Theorems~\ref{wellposedness} and~\ref{uniqueness}
on the existence and uniqueness of a bounded entire solution $u$
of \eqref{R-Dequ} satisfying the weighted asymptotic condition
\eqref{past condition}.
Section~\ref{sec-propagationdynamics} is devoted to the proofs of
Theorems~\ref{N=2thm} and~\ref{Ngeq3thm} concerning the propagation dynamics of $u$.
More precisely, we establish complete propagation for $N=2$
and a dichotomy between complete propagation and blocking for $N\geq3$.
In Section~\ref{sec-transitionfront}, we prove Theorems~\ref{transitionfront-thm} and~\ref{blocked-front-thm},
which show that $u$ is a transition front in both cases and admits
a global mean speed if and only if it propagates completely.
We further establish the local convergence of $u$ to planar fronts
along its level sets in the case of complete propagation.
Finally, in Section~\ref{sectionGeometric}, we prove Theorems~\ref{pr:large}
and~\ref{pr:small}, which provide sufficient geometric conditions for complete
propagation and blocking, respectively, when $N\geq3$.

\section{Existence and uniqueness of the entire solution}\label{sec-exist}

In this section, we prove Theorems~\ref{wellposedness}
and~\ref{uniqueness}.
We first construct a pair of sub- and supersolutions and establish
the existence of an entire solution $u$ satisfying \eqref{past condition}
by means of the comparison principle and standard parabolic estimates.
We then prove uniqueness by comparing any bounded entire solution
satisfying \eqref{past condition} with suitably perturbed time
translates of $u$.
In both arguments, to overcome the degeneracy of $f$ at $0$,
we employ the weight $\phi^\beta$ with $\beta\in(0,1)$
and exploit the asymptotic properties of the planar traveling front
$\phi$ described in \eqref{expas01} and \eqref{expas}.

\begin{lemma}\label{exsup-sub}
For any $\beta\in(0,1)$, there exist constants $\zeta>0$, $\rho>0$ and $T^*<0$ such that the functions
\begin{equation*}
w^+(t,x)=\phi\left(x_1-c\left(t+\rho e^{c^2(1-\beta)t}\right)\right)+\zeta\phi^\beta(x_1-ct)e^{c^2(1-\beta)t}
\end{equation*}
and
\begin{equation*}
w^-(t,x)=\phi\left(x_1-c\left(t-\rho e^{c^2(1-\beta)t}\right)\right)-\zeta\phi^\beta(x_1-ct)e^{c^2(1-\beta)t}
\end{equation*}
are a supersolution and a subsolution of \eqref{R-Dequ} for all $t\leq T^*$ and $x\in\overline\Omega$, respectively.
\end{lemma}

\begin{proof} For the sake of simplicity, we denote
$$
\xi^+(t,x)=x_1-c\left(t+\rho e^{c^2(1-\beta)t}\right)\;\text{and}\;
\xi^-(t,x)=x_1-c\left(t-\rho e^{c^2(1-\beta)t}\right).
$$
Clearly, $\xi^-(t,x)\geq x_1-ct\geq\xi^+(t,x)$ for all $t\in\Bbb{R}$ and $x\in\overline\Omega$.
Recall that $\delta_1$ is given by \eqref{deltakappa}. From \eqref{expas}, there exist two positive constants $\widetilde{C}$ and $\kappa_1$ such that
\begin{equation}\label{C1}
\phi'(s)\leq-\kappa_1\;\text{for\;all}\;s\in[-\widetilde{C},\widetilde{C}],\quad
-\frac{3}{2}c\leq\frac{\phi'(s)}{\phi(s)}\leq-\frac{1}{2}c\;\text{for\;all}\;s\in[\widetilde{C},+\infty)
\end{equation}
and
\begin{equation}\label{C}
\phi(s)\geq1-\frac{\delta_1}{2}\;\text{for\;all}\;s\in(-\infty,-\widetilde{C}],\quad
\phi(s)\leq\frac{\delta_1}{2}\;\text{for\;all}\;s\in[\widetilde{C},+\infty).
\end{equation}
In the following, we prove this lemma by two steps.

{\it Step 1. Verification of supersolution.} Firstly, for any $\rho>0$, we verify the boundary condition on $\partial\Omega$. By the definition of $w^+$, for all $t\in\Bbb{R}$ and $x\in\partial\Omega$, we have
$$
\nabla w^+(t,x)=\left(\phi'\left(\xi^+(t,x)\right)+\zeta\beta\phi^{\beta-1}(x_1-ct)\phi'(x_1-ct)e^{c^2(1-\beta)t},0,\cdots,0\right).
$$
From \eqref{def of Omega} and \eqref{def of h}, we know that
\begin{equation}\label{boundarycheck}
\nu_1(x)=0\;\text{if}\;x_1\leq0\quad\text{and}\quad\nu_1(x)\leq0\;\text{if}\;x_1>0,\quad x\in\partial\Omega,
\end{equation}
here $\nu_1(x)$ represents the first component of $\nu(x)$, where $\nu(x)$ is the
outward unit normal on the boundary $\partial\Omega$. Thus, one infers from $\phi'<0$ that
$$
\nu(x)\cdot\nabla w^+(t,x)=0\;\text{if}\;x_1\leq0\quad\text{and}\quad
\nu(x)\cdot\nabla w^+(t,x)\geq0\;\text{if}\;x_1>0.
$$
Hence, $\nu(x)\cdot\nabla w^+(t,x)\geq0$ for all $t\in\Bbb{R}$ and $x\in\partial\Omega$.

Next, we check that
$$
\mathcal{L}[w^+](t,x)=w^+_t-\Delta w^+-f(w^+)\geq0
$$
for $(t,x)\in(-\infty,T^*]\times\overline\Omega$ with $T^*<0$ defined later. From \eqref{deltakappa}, \eqref{planart-f}, $0<\beta<1$, $0\leq\phi\leq1$ and some computations, we obtain
\begin{align*}
&w^+_t-\Delta w^+-f(w^+)\\
=&\phi'\left(\xi^+(t,x)\right)\left(-c-\rho c^3(1-\beta)e^{c^2(1-\beta)t}\right)
-c\zeta\beta\phi^{\beta-1}(x_1-ct)\phi'(x_1-ct)e^{c^2(1-\beta)t}\\
&+\zeta\phi^\beta(x_1-ct)c^2(1-\beta)e^{c^2(1-\beta)t}-\phi''\left(\xi^+(t,x)\right)
-\zeta\beta\phi^{\beta-1}(x_1-ct)\phi''(x_1-ct)e^{c^2(1-\beta)t}\\
&-\zeta\beta(\beta-1)\phi^{\beta-2}(x_1-ct)\left(\phi'(x_1-ct)\right)^2e^{c^2(1-\beta)t}-f(w^+(t,x))\\
=&f\left(\phi\left(\xi^+(t,x)\right)\right)-f(w^+(t,x))
+\zeta\beta\phi^{\beta-1}(x_1-ct)f(\phi(x_1-ct))e^{c^2(1-\beta)t}\\
&-\phi'\left(\xi^+(t,x)\right)\rho c^3(1-\beta)e^{c^2(1-\beta)t}+\zeta\phi^\beta(x_1-ct)c^2(1-\beta)e^{c^2(1-\beta)t}\\
&-\zeta\beta(\beta-1)\phi^{\beta-2}(x_1-ct)\left(\phi'(x_1-ct)\right)^2e^{c^2(1-\beta)t}\\
\geq&f\left(\phi\left(\xi^+(t,x)\right)\right)-f(w^+(t,x))
-\phi'\left(\xi^+(t,x)\right)\rho c^3(1-\beta)e^{c^2(1-\beta)t}.
\end{align*}
Now we consider three cases.

{\it Case 1.} For any $t\in\Bbb{R}$ and $x\in\Omega$ satisfying $\xi^+(t,x)>\widetilde{C}$, and
\begin{equation}\label{tcondition1}
t\leq\frac{1}{c^2(1-\beta)}\ln\frac{\delta_1}{2\zeta}.
\end{equation}
Then, by \eqref{C} and \eqref{tcondition1}, we get
$$
0<\phi\left(\xi^+(t,x)\right)\leq w^+(t,x)\leq\frac{\delta_1}{2}+\zeta e^{c^2(1-\beta)t}\leq\delta_1<\theta.
$$
Thus, \eqref{deltakappa} implies that $f\left(\phi\left(\xi^+(t,x)\right)\right)=f(w^+(t,x))=0$. It then follows from $\phi'<0$ that $\mathcal{L}[w^+](t,x)\geq0$.

{\it Case 2.} For any $t\in\Bbb{R}$ and $x\in\Omega$ satisfying $\xi^+(t,x)<-\widetilde{C}$. By virtue of \eqref{C}, we have
$$
1-\delta_1\leq\phi\left(\xi^+(t,x)\right)\leq w^+(t,x).
$$
Therefore, using \eqref{deltakappa}, one has $f\left(\phi\left(\xi^+(t,x)\right)\right)\geq f(w^+(t,x))$. Hence, $\mathcal{L}[w^+](t,x)\geq0$ since $\phi'<0$.

{\it Case 3.} For any $t\in\Bbb{R}$ and $x\in\Omega$ satisfying $-\widetilde{C}\leq\xi^+(t,x)\leq \widetilde{C}$. From \eqref{C1}, one obtains
$$
-\phi'\left(\xi^+(t,x)\right)\rho c^3(1-\beta)e^{c^2(1-\beta)t}\geq\kappa_1\rho c^3(1-\beta)e^{c^2(1-\beta)t}.
$$
Moreover, one has
$f\left(\phi\left(\xi^+(t,x)\right)\right)-f(w^+(t,x))\geq-L_1\zeta e^{c^2(1-\beta)t}$,
where $L_1:=\max\nolimits_{u\in\Bbb{R}}|f'(u)|$. Hence,
$$
\mathcal{L}[w^+](t,x)\geq e^{c^2(1-\beta)t}\left(\kappa_1\rho c^3(1-\beta)-L_1\zeta\right)\geq0
$$
provided that $\rho\geq\frac{L_1\zeta}{\kappa_1c^3(1-\beta)}$.

To sum up, we have
$$
\mathcal{L}[w^+](t,x)\geq0\quad\text{for~all}\;x\in\Omega\;\text{and}\;t\leq\frac{1}{c^2(1-\beta)}\ln\frac{\delta_1}{2\zeta}.
$$

{\it Step 2. Verification of subsolution.} In this step, we show that $w^-$ is a subsolution. To this end, we first check the boundary condition on $\partial\Omega$. It is easy to calculate that
$$
\nabla w^-(t,x)=\left(\phi'\left(\xi^-(t,x)\right)-\zeta\beta\phi^{\beta-1}(x_1-ct)\phi'(x_1-ct)e^{c^2(1-\beta)t},0,\cdots,0\right).
$$
By \eqref{boundarycheck}, we know that $\nu(x)\cdot\nabla w^-(t,x)=0$ if  $x_1\leq0$. If $x_1>0$, let $t\leq-\widetilde{C}/c$, then we get
\begin{equation}\label{xi->x1}
\xi^-(t,x)=x_1-ct+c\rho e^{c^2(1-\beta)t}\geq x_1-ct\geq \widetilde{C}.
\end{equation}
It follows from \eqref{expas}, \eqref{C1}, \eqref{boundarycheck} and  \eqref{xi->x1} that
\begin{align*}
&\nu(x)\cdot\nabla w^-(t,x)\\
=&\phi'\left(\xi^-(t,x)\right)\nu_1(x)-\zeta\beta\phi^{\beta-1}(x_1-ct)\phi'(x_1-ct)e^{c^2(1-\beta)t}\nu_1(x)\\
=&\frac{\phi'\left(\xi^-(t,x)\right)}{\phi\left(\xi^-(t,x)\right)}\phi^{1-\beta}\left(\xi^-(t,x)\right)\phi^{\beta}\left(\xi^-(t,x)\right)\nu_1(x)
-\zeta\beta\frac{\phi'(x_1-ct)}{\phi(x_1-ct)}\phi^{\beta}(x_1-ct)e^{c^2(1-\beta)t}\nu_1(x)\\
\leq&-\frac{3}{2}cC^{1-\beta}_2e^{-c(1-\beta)\xi^-(t,x)}\phi^{\beta}(x_1-ct)\nu_1(x)
+\frac{1}{2}c\zeta\beta\phi^{\beta}(x_1-ct)e^{c^2(1-\beta)t}\nu_1(x)\\
\leq&-\frac{1}{2}c\nu_1(x)\phi^{\beta}(x_1-ct)e^{c^2(1-\beta)t}
\left(3C_2^{1-\beta}e^{-c(1-\beta)\left(x_1+c\rho e^{c^2(1-\beta)t}\right)}-\zeta\beta\right)\\
\leq&-\frac{1}{2}c\nu_1(x)\phi^{\beta}(x_1-ct)e^{c^2(1-\beta)t}
\left(3C_2^{1-\beta}-\zeta\beta\right)\\
\leq&0
\end{align*}
provided that $\zeta\geq\frac{3C_2^{1-\beta}}{\beta}$. Thus, $\nu(x)\cdot\nabla w^-(t,x)\leq0$ for all $t\leq-\widetilde{C}/c$ and $x\in\partial\Omega$.

For any $\rho\geq\frac{L_1\zeta}{\kappa_1c^3(1-\beta)}$, similar to {\it Step 1}, we can prove that
$$
\mathcal{L}[w^-](t,x)\leq0\quad\text{for~all}\;x\in\Omega\;\text{and}\;t\leq\frac{1}{c^2(1-\beta)}\ln\frac{\delta_1}{2\zeta}.
$$
Finally, let
$$
\zeta\geq\frac{3C_2^{1-\beta}}{\beta},\quad\rho\geq\frac{L_1\zeta}{\kappa_1c^3(1-\beta)},\quad
T^*:=\min\left\{\frac{1}{c^2(1-\beta)}\ln\frac{\delta_1}{2\zeta},-\frac{\widetilde{C}}{c}\right\}.
$$
Then, from the above discussions, we conclude that $w^+(t,x)$ and $w^-(t,x)$ are a supersolution and a subsolution of \eqref{R-Dequ} for all $t\leq T^*$ and $x\in\overline\Omega$, respectively. This completes the proof.
\end{proof}\\
\\
\noindent\textbf{Proof of Theorem \ref{wellposedness}}.
{\it Step 1. Proof of item {\rm (I)}}.
Fix $\beta\in(0,1)$ and take $\zeta,\rho,T^*$ as in Lemma \ref{exsup-sub}.
Let $\lambda=c^2(1-\beta)$ and $n_0\in\mathbb N$ be such that $n_0>-T^*$.
For each integer $n\ge n_0$, let $u_n$ be the unique bounded solution of \eqref{R-Dequ} for $(-n,+\infty)\times\overline\Omega$ with initial data $w^+(-n,\cdot)$. Since $f$ is globally Lipschitz and $f\le0$ on $[1,+\infty)$, the solution exists for $t\ge-n$ and
$0\le u_n\le1+\zeta e^{-\lambda n}$. By Lemma \ref{exsup-sub} and the comparison principle, we have
\begin{equation}\label{lemma1301}
 w^-(t,x)\le u_n(t,x)\le w^+(t,x)
 \quad\hbox{in }[-n,T^*]\times\overline\Omega.
\end{equation}
For $n>n_0$, $u_n(-n+1,\cdot)\le w^+(-n+1,\cdot)=u_{n-1}(-n+1,\cdot)$.
Thus $u_n\le u_{n-1}$ for $t\ge-n+1$. From parabolic estimates, $u_n$
converges in $C^{1,2}_{\rm loc}(\mathbb R\times\overline\Omega)$ to an
entire solution $0\le u\le1$ of \eqref{R-Dequ}.
Since $\Omega$ is axisymmetric and $w^+(-n,x)$ depends
only on $x_1$, for any orthogonal matrix $Q\in O(N-1)$,
the functions $u_n(t,x_1,Qx')$ and $u_n(t,x_1,x')$
satisfy the same initial-boundary value problem.
It then follows from the uniqueness of $u_n$ that
\[
u_n(t,x_1,Qx')=u_n(t,x_1,x')\quad\text{for\;all}\;t\ge -n\;\text{and}\;(x_1,x')\in\overline{\Omega}.
\]
Letting $n\to+\infty$, we conclude that $u$ is axisymmetric.
Moreover, \eqref{lemma1301} yields
\begin{equation}\label{lemma1302}
 w^-(t,x)\le u(t,x)\le w^+(t,x)
 \quad\hbox{in }(-\infty,T^*]\times\overline\Omega .
\end{equation}
Denote
$$
s=x_1-ct\quad\text{and}\quad N_1:=\sup\limits_{z\in\Bbb{R}}\left|\frac{\phi'(z)}{\phi(z)}\right|.
$$
Integrating $(\ln\phi)'$ between $s$ and $s\pm d$, with
$d=c\rho e^{\lambda t}$, we get $e^{-Md}\le\phi(s\pm d)/\phi(s)\le e^{Md}$.
Thus \eqref{lemma1302} and $\phi^{1-\beta}\le1$ yield
\[
 E(t):=\|u(t,\cdot)-\phi(x_1-ct)\|_\infty
 \le\sup_{\overline\Omega}\frac{|u(t,x)-\phi(s)|}{\phi^\beta(s)}
 \le e^{Mc\rho e^{\lambda t}}-1+\zeta e^{\lambda t}\longrightarrow0
 \quad(t\to-\infty).
\]
In particular, \eqref{past condition} holds. Since $u(t,ct,0)\to\theta$ as
$t\to-\infty$, by the strong maximum principle and the Hopf lemma, one gets $0<u<1$.

Fix $\tau>0$ and put $v(t,x)=u(t+\tau,x)$. Set
\[
 I:=\phi^{-1}([\theta/2,1-\delta_1/4])\quad\text{and}\quad
 m_\tau:=\min_{s\in I}(\phi(s-c\tau)-\phi(s))>0 .
\]
Take $T_\tau\le T^*-\tau$ so negative that, for $t\le T_\tau$,
\[
 E(t)+E(t+\tau)<\min\{\theta/2,\delta_1/4,m_\tau/2\}.
\]
If $\theta<u<1-\delta_1/2$, then $s\in I$ and
$v-u\ge m_\tau-E(t)-E(t+\tau)>m_\tau/2$.
If $u\ge1-\delta_1/2$, then $v\ge u-E(t)-E(t+\tau)\ge1-\delta_1$.
If $v<u\le\theta$, then $f(u)=f(v)=0$. Thus, by \eqref{deltakappa},
\[
 (\partial_t-\Delta)(u-v)=f(u)-f(v)\le0,
\]
where $t\le T_\tau$ and $u>v$.
For $S<T_\tau$, denote
$$
b_S=\|(u(S,\cdot)-v(S,\cdot))_+\|_\infty,\quad z=(u-v-b_S)_+,\quad p=e^{-\sqrt{1+|x|^2}}.
$$
Let $\chi_J$ be a cutoff function in $B_{2J}$, equal to $1$ on $B_J$,
with $|\nabla\chi_J|\le C/J$. Set $q_J=p\chi_J$ and
$Y_J(t)=\int_\Omega q_J^2z^2\,dx$. On $[S,T_\tau]$, testing with $q_J^2z$
and using $\partial_\nu(u-v)=0$, we obtain
\[
 \frac12Y_J'+\int_\Omega q_J^2|\nabla z|^2\,dx
 \le-2\int_\Omega q_J z\nabla q_J\cdot\nabla z\,dx
 \le\frac12\int_\Omega q_J^2|\nabla z|^2\,dx+2\int_\Omega z^2|\nabla q_J|^2\,dx .
\]
Since $|\nabla p|\le p$ and $0\le z\le1$, we further obtain
\[
 Y_J'\le8Y_J+CJ^{-2}\int_{\Omega\setminus B_J}p^2\,dx\quad\text{and}\quad Y_J(S)=0 .
\]
For fixed $S\le t\le T_\tau$, it follows from the Gronwall's inequality that
\[
 0\le Y_J(t)\le C(e^{8(t-S)}-1)J^{-2}\int_{\Omega\setminus B_J}p^2\,dx
 \longrightarrow0\quad\hbox{as }J\to+\infty .
\]
Thus, $u-v\leq b_S$ in $[S,T_\tau]\times\overline{\Omega}$.
Since $b_S\leq E(S)+E(S+\tau)\to 0$ as $S\to-\infty$,
we have
\[
u(t,x)\leq v(t,x)
\quad\text{for all }t\leq T_\tau
\text{ and }x\in\overline{\Omega}.
\]
Applying the comparison principle, we obtain
\[
u(t,x)\leq v(t,x)=u(t+\tau,x)
\quad\text{for all }(t,x)\in\mathbb R\times\overline{\Omega}.
\]
Since $\tau>0$ is arbitrary, we conclude that
\[
u_t(t,x)\geq 0
\quad\text{for all }(t,x)\in\mathbb R\times\overline{\Omega}.
\]
By virtue of the strong parabolic maximum
principle, we have
\begin{equation}\label{ut>0}
u_t(t,x)>0\quad\text{in}\;\Bbb{R}\times\overline\Omega.
\end{equation}
Moreover, since $u_n(-n,x)$ only depends on $x_1$, it follows from the strong parabolic maximum principle and the axisymmetry of $\Omega$ with respect to the $x_1$-axis that $u(t,x)$ is axisymmetric with respect to the $x_1$-axis. That is, $u(t,x)$ depends only on $x_1$ and $|x'|$, where $x'=(x_2,\cdots,x_N)$.

{\it Step 2. Proof of item {\rm (II)}}.
Now we check that $u$ satisfies \eqref{past condition}. From Lemma \ref{exsup-sub} and \eqref{lemma1302}, for any fixed $\beta\in(0,1)$, we have
\begin{align}\label{uphip1}
&\frac{\phi\left(x_1-c\left(t-\rho e^{c^2(1-\beta)t}\right)\right)-\phi(x_1-ct)}{\phi^\beta(x_1-ct)}
-\zeta e^{c^2(1-\beta)t}\nonumber\\
\leq&\frac{u(t,x)-\phi(x_1-ct)}{\phi^\beta(x_1-ct)}\leq\frac{\phi\left(x_1-c\left(t+\rho e^{c^2(1-\beta)t}\right)\right)-\phi(x_1-ct)}{\phi^\beta(x_1-ct)}
+\zeta e^{c^2(1-\beta)t}.
\end{align}
Denote
$$
M_1:=\left\|\frac{\phi'(\cdot)}{\phi(\cdot)}\right\|_{L^\infty(\Bbb{R})}.
$$
Then, it is easy to verify that the function
$$
h(y;s)=e^{-M_1y}\phi(s-y)
$$
is decreasing with respect to $y\in\Bbb{R}$. Thus, one has
\begin{equation}\label{M1fun1}
\frac{\phi(x_1-ct-mc\rho e^{c^2(1-\beta)t})}{\phi(x_1-ct)}\leq e^{M_1mc\rho e^{c^2(1-\beta)t}}\quad\text{for~all}\;(t,x)\in(-\infty,T^*]\times\overline\Omega,
\end{equation}
where $m\in[0,+\infty)$. It then follows from \eqref{M1fun1} and $0<\phi<1$ that
\begin{align}\label{supi1}
&\frac{\phi\left(x_1-c\left(t+\rho e^{c^2(1-\beta)t}\right)\right)-\phi(x_1-ct)}{\phi^\beta(x_1-ct)}\nonumber\\
=&\frac{-\phi'\left(x_1-ct-\theta_1c\rho e^{c^2(1-\beta)t}\right)c\rho e^{c^2(1-\beta)t}}{\phi\left(x_1-ct-\theta_1c\rho e^{c^2(1-\beta)t}\right)}\frac{\phi\left(x_1-ct-\theta_1c\rho e^{c^2(1-\beta)t}\right)}{\phi^\beta(x_1-ct)}\nonumber\\
\leq&M_1c\rho e^{c^2(1-\beta)t}\frac{\phi\left(x_1-ct-\theta_1c\rho e^{c^2(1-\beta)t}\right)}{\phi(x_1-ct)}\nonumber\\
\leq&M_1c\rho e^{c^2(1-\beta)t}e^{M_1\theta_1c\rho e^{c^2(1-\beta)t}}
\end{align}
for all $(t,x)\in(-\infty,T^*]\times\overline\Omega$, where $\theta_1\in(0,1)$. Similarly, we have
\begin{align}\label{subi1}
&\frac{\phi\left(x_1-c\left(t-\rho e^{c^2(1-\beta)t}\right)\right)-\phi(x_1-ct)}{\phi^\beta(x_1-ct)}\nonumber\\
=&\frac{\phi'\left(x_1-ct+\theta_2c\rho e^{c^2(1-\beta)t}\right)c\rho e^{c^2(1-\beta)t}}{\phi\left(x_1-ct+\theta_2c\rho e^{c^2(1-\beta)t}\right)}\frac{\phi\left(x_1-ct+\theta_2c\rho e^{c^2(1-\beta)t}\right)}{\phi^\beta(x_1-ct)}\nonumber\\
\geq&-M_1c\rho e^{c^2(1-\beta)t}
\end{align}
for all $(t,x)\in(-\infty,T^*]\times\overline\Omega$, where $\theta_2\in(0,1)$. Combining \eqref{uphip1}, \eqref{supi1} and \eqref{subi1}, we get
\begin{align*}
-M_1c\rho e^{c^2(1-\beta)t}-\zeta e^{c^2(1-\beta)t}
\leq\frac{u(t,x)-\phi(x_1-ct)}{\phi^\beta(x_1-ct)}
\leq M_1c\rho e^{c^2(1-\beta)t}e^{M_1\theta_1c\rho e^{c^2(1-\beta)t}}+\zeta e^{c^2(1-\beta)t}
\end{align*}
for all $(t,x)\in(-\infty,T^*]\times\overline\Omega$. From the above inequality, we immediately obtain
$$
\lim\limits_{t\rightarrow-\infty}\frac{u(t,x)-\phi(x_1-ct)}{\phi^\beta(x_1-ct)}=0\quad
{\rm uniformly~with~respect~to}\;x\in\overline{\Omega}.
$$

{\it Step 3. Proof of item {\rm (III)}}.
From $u_t>0$ and parabolic estimates, the function $u(t,x)$ converges in $C^2_{loc}(\overline{\Omega})$ to a solution $u_\infty$ of \eqref{uinftyse} as $t\rightarrow+\infty$.
In addition, $u_\infty$ satisfies $0<u_\infty\leq1$. Now we show that $u_{\infty}$ is a stable solution of \eqref{uinftyse} in $\overline{\Omega}$.
Let $\varphi\in C^1_c(\overline{\Omega})$ be any function with compact support. From \eqref{uinftyse} and \eqref{R-Dequ}, we obtain
\begin{equation}\label{uinftye}
0\leq u_t=\Delta(u-u_\infty)+f(u)-f(u_\infty)\quad\text{in}\;\Bbb{R}\times\overline{\Omega}.
\end{equation}
Note that $\nu(x)\cdot\nabla\left(u(t, x)-u_{\infty}(x)\right)=0$ for all $(t, x) \in \mathbb{R} \times \partial \Omega$. Multiplying \eqref{uinftye} by the nonnegative function $\varphi^2/(u_\infty-u(t, \cdot))$ and integrating by parts over $\overline{\Omega}$, at a fixed time $t\in\Bbb{R}$, we get
$$
\begin{aligned}
0&\leq\int_{\overline{\Omega}} \nabla\left(u_{\infty}-u(t, \cdot)\right) \cdot \nabla\left(\frac{\varphi^2}{u_{\infty}-u(t, \cdot)}\right)-\frac{f(u(t, \cdot))-f\left(u_{\infty}\right)}{u(t, \cdot)-u_{\infty}}\varphi^2 \\
&=\int_{\overline{\Omega}} 2 \frac{\varphi\nabla\left(u_{\infty}-u(t, \cdot)\right) \cdot \nabla \varphi}{u_{\infty}-u(t, \cdot)}-\frac{\left|\nabla\left(u_{\infty}-u(t, \cdot)\right)\right|^2 \varphi^2}{\left(u_{\infty}-u(t, \cdot)\right)^2}-\frac{f(u(t, \cdot))-f\left(u_{\infty}\right)}{u(t, \cdot)-u_{\infty}} \varphi^2 \\
&\leq\int_{\overline{\Omega}}|\nabla\varphi|^2-\frac{f(u(t, \cdot))-f\left(u_{\infty}\right)}{u(t, \cdot)-u_{\infty}}\varphi^2.
\end{aligned}
$$
Since $\varphi\in C^1_c(\overline{\Omega})$ and $u(t, \cdot) \rightarrow u_{\infty}$ as $t \rightarrow+\infty$ (at least) locally uniformly in $\overline{\Omega}$, passing to the limit as $t \rightarrow+\infty$ in the above inequality, we have
$$
\int_{\overline{\Omega}}|\nabla \varphi|^2-f^{\prime}\left(u_{\infty}\right)\varphi^2\geq0.
$$
Hence, we get the desired result. This completes the proof.$\quad\Box$

Next, we show the uniqueness of the entire solution obtained in Theorem \ref{wellposedness}. To this end, let $\Pi(\lambda):=\lambda^2+c\lambda$ for any $\lambda\in\Bbb{R}$. Then we have
\begin{equation}\label{pilambda}
\Pi(-\beta c)=-\beta(1-\beta)c^2<0\quad\text{for\;all}\;\beta\in(0,1).
\end{equation}

\noindent\textbf{Proof of Theorem \ref{uniqueness}}.
Let $v$ be another bounded entire solution of \eqref{R-Dequ} satisfying
\eqref{past condition}. By Theorem \ref{wellposedness}, we have
$0<u(t,x)<1$ and $u_t(t,x)>0$ for all $(t,x)\in\Bbb{R}\times\overline{\Omega}$. Let $\delta_1$ and $\kappa$ be as in \eqref{deltakappa}.
Fix $0<\bar\delta\le\delta_1/4$. For $t\in\mathbb R$, set
\[
 \Omega_{\bar\delta}(t)=
 \{x\in\overline\Omega:\bar\delta\le u(t,x)\le1-\bar\delta\}.
\]
By \eqref{past condition} and $\phi'<0$, there exist $X_{\bar\delta}>0$
and $T_{\bar\delta}<0$ such that, for $t\le T_{\bar\delta}$,
\begin{equation}\label{uq:strip}
 \Omega_{\bar\delta}(t)\subset
 \{x\in\overline\Omega:|x_1-ct|\le X_{\bar\delta}\}
 \subset\{x\in\mathbb R^N:x_1\le-1\}.
\end{equation}
Arguing as in \cite[Lemma~3.1]{Berestycki2009} and decreasing $T_{\bar\delta}$ if necessary,
there exists $\kappa_2>0$ such that
\begin{equation}\label{uq:ut}
 u_t(t,x)\ge\kappa_2\quad\hbox{for all }t\le T_{\bar\delta}
 \hbox{ and }x\in\Omega_{\bar\delta}(t).
\end{equation}
Indeed, let $(t_n)$ be any sequence tending to $-\infty$ and set
$u_n(s,y)=u(t_n+s,ct_n+y_1,y')$. By
\eqref{def of Omega}--\eqref{def of h}, for any compact
set $K\subset\mathbb R^N$, the translated domains coincide
with the straight cylinder $\mathbb R\times B'_R$ in $K$
for all $n$ large enough.
It follows from \eqref{past condition} and standard parabolic estimates
up to the Neumann boundary that
\[
 u_n(s,y)\longrightarrow\phi(y_1-cs)
 \quad\hbox{in } C^{1,2}_{\rm loc}
 \big(\mathbb R\times(\mathbb R\times\overline{B'_R})\big) .
\]
Thus \eqref{uq:strip} gives \eqref{uq:ut} with
$\kappa_2=\frac12\min_{|r|\le X_{\bar\delta}}(-c\phi'(r))>0$.

Since $0<\phi<1$, we may fix a common exponent
$\beta\in(0,1)$ in \eqref{past condition} for $u$ and $v$
(taking the smaller of the two exponents if necessary).
From \eqref{past condition}, for any $\varepsilon>0$,
there exists $T_\varepsilon\le T_{\bar\delta}$
such that, for all $t\le T_\varepsilon$ and $x\in\overline\Omega$,
\begin{equation}\label{uq:pastu}
|u(t,x)-\phi(x_1-ct)|\le\varepsilon\phi^\beta(x_1-ct),
\end{equation}
\begin{equation}\label{uq:pastv}
|v(t,x)-u(t,x)|\le\varepsilon\phi^\beta(x_1-ct).
\end{equation}
Since $\phi(0)=\theta$ and $\phi'<0$, there exist two positive constants $C_{\delta_1}$ and $D_{\delta_1}$ such that
\begin{equation}\label{uq:levels}
 \phi(-C_{\delta_1})=1-\frac{\delta_1}{2}
 \quad\hbox{and}\quad \phi(D_{\delta_1})=\frac{\delta_1}{2}.
\end{equation}
Set $w(s)=\phi^\beta(s)$ and
$g(s)=-\phi'(s)/\phi(s)$ for $s\in\mathbb R$. By \eqref{deltakappa} and \eqref{planart-f}, we have $\phi(s)=\theta e^{-cs}$ for $s\ge0$.
Since $(\phi'+c\phi)'=-f(\phi)\le0$ and $\phi'+c\phi=0$ on $[0,+\infty)$,
it follows that $0<g\le c$ on $\mathbb R$. Furthermore, we have
\[
Q(s):=-\frac{w''(s)+cw'(s)}{w(s)}
=\beta\frac{f(\phi(s))}{\phi(s)}
+\beta(1-\beta)g^2(s)\geq0\quad\text{for all }s\in\mathbb R
\]
and
\[
Q(s)=-\Pi(-\beta c)=\beta(1-\beta)c^2
\quad\text{for all }s\geq0.
\]
In view of \eqref{pilambda}, we can choose $\vartheta>0$ and $\sigma>0$ such that
\begin{equation}\label{uq:params}
 2\vartheta\le\min\{\kappa,\beta(1-\beta)c^2\}
 \quad\text{and}\quad\sigma\vartheta\kappa_2\ge 2\vartheta+L_1 .
\end{equation}
From now on, take
$0<\varepsilon\le\min\{\delta_1/4,1/(\sigma\beta c^2)\}$.
For $t_0\le T_\varepsilon-\sigma\varepsilon$ and
$0\le t\le T_\varepsilon-t_0-\sigma\varepsilon$, set
\[
 p(t)=\varepsilon e^{-\vartheta t},\quad
 \zeta_\pm(t)=t_0+t\pm\sigma\varepsilon(1-e^{-\vartheta t}),
 \quad z_\pm=x_1-c\zeta_\pm(t).
\]
Denote $u_\pm=u(\zeta_\pm(t),x)$, $w_\pm=w(z_\pm)$ and define
$U^\pm(t,x)=u_\pm\pm p(t)w_\pm$. By \eqref{uq:pastv},
\begin{equation}\label{uq:initial}
 U^-(0,x)\le v(t_0,x)\le U^+(0,x)
 \quad\hbox{for all }x\in\overline\Omega .
\end{equation}
By \eqref{def of Omega}--\eqref{def of h}, $\nu_1\le0$ on $\partial\Omega$.
Since $w'<0$ and $\partial_\nu u=0$, we have
\[
 \pm\partial_\nu U^\pm(t,x)=\pm\partial_\nu u(\zeta_\pm(t),x)
                    +p\,w'(z_\pm)\nu_1(x)\ge0\quad\hbox{on }\partial\Omega.
\]
Let $\mathcal{L}U=U_t-\Delta U-f(U)$ and set
$a_\pm=\int_0^1 f'(u_\pm\pm rpw_\pm)\,dr$.
Since $0<g(s)\leq c$ for all $s\in\mathbb R$ and
$0<p(t)\leq\varepsilon$, it follows from the choice of
$\varepsilon$ that
\[
0\leq c\sigma\vartheta p\beta g(z_\pm)
\leq\sigma\vartheta\varepsilon\beta c^2
\leq\vartheta.
\]
Combining this estimate with
$\zeta_\pm'(t)=1\pm\sigma\vartheta p(t)$ and
$w'(s)=-\beta g(s)w(s)$, we obtain
\begin{equation}\label{uq:operator}
 \begin{aligned}
 \frac{\pm\mathcal L U^\pm}{p}
 &=\sigma\vartheta u_t(\zeta_\pm(t),x)
   +w_\pm\big(Q(z_\pm)-\vartheta-a_\pm
              \pm c\sigma\vartheta p\beta g(z_\pm)\big)\\
 &\ge\sigma\vartheta u_t(\zeta_\pm(t),x)
   +w_\pm\big(Q(z_\pm)-2\vartheta-a_\pm\big).
 \end{aligned}
\end{equation}
Note that
\begin{equation}\label{uq:times}
 \zeta_-(t)\le\zeta_+(t)\le t_0+t+\sigma\varepsilon
 \le T_\varepsilon\le T_{\bar\delta}.
\end{equation}
We now consider three cases.

\textit{Case 1.} $z_\pm\le-C_{\delta_1}$.
By \eqref{uq:pastu} and \eqref{uq:levels}, for $0\le r\le1$, we have
\begin{equation}\label{uq:left}
 u_\pm\pm r p w_\pm\ge\phi(z_\pm)-2\varepsilon
 \ge1-\frac{\delta_1}{2}-2\varepsilon\ge1-\delta_1 .
\end{equation}
Hence $a_\pm\le-\kappa$. By $u_t>0$, $Q\ge0$,
\eqref{uq:params} and \eqref{uq:operator}, we get
$\pm\mathcal L U^\pm\ge p w_\pm(\kappa-2\vartheta)\ge0$.

\textit{Case 2.} $z_\pm\ge D_{\delta_1}$.
From \eqref{uq:pastu} and \eqref{uq:levels}, for $0\le r\le1$, one has
\begin{equation}\label{uq:rightu}
u_\pm\le\phi(z_\pm)+\varepsilon\le\frac{3\delta_1}{4}
\end{equation}
and
\begin{equation}\label{uq:right}
u_\pm\pm r p w_\pm\le\frac{3\delta_1}{4}+\varepsilon\le\delta_1<\theta.
\end{equation}
Thus $a_\pm=0$ and $Q(z_\pm)=\beta(1-\beta)c^2$.
By \eqref{uq:params} and \eqref{uq:operator}, we get
\[
 \pm\mathcal L U^\pm\ge p w_\pm\big(\beta(1-\beta)c^2-2\vartheta\big)\ge0.
\]

\textit{Case 3.} $-C_{\delta_1}<z_\pm<D_{\delta_1}$. Since $\phi'<0$, we have
\begin{equation}\label{uq:middle}
 \frac{\delta_1}{2}=\phi(D_{\delta_1})<\phi(z_\pm)
 <\phi(-C_{\delta_1})=1-\frac{\delta_1}{2}.
\end{equation}
By \eqref{uq:pastu}, $\bar\delta\le\delta_1/4\le u_\pm
\le1-\delta_1/4\le1-\bar\delta$.
Thus \eqref{uq:ut} and \eqref{uq:times} yield $u_t(\zeta_\pm(t),x)\ge\kappa_2$.
Since $0<w_\pm\le1$ and $|a_\pm|\le L_1$, we infer from
\eqref{uq:operator} and \eqref{uq:params} that
$\pm\mathcal L U^\pm\ge p(\sigma\vartheta\kappa_2-2\vartheta-L_1)\ge0$.

By \eqref{uq:initial} and the comparison principle, one has
\[
 U^-(t,x)\le v(t_0+t,x)\le U^+(t,x)
 \quad\hbox{for }0\le t\le T_\varepsilon-t_0-\sigma\varepsilon,\;
 x\in\overline\Omega .
\]
Fix $s\le T_\varepsilon-\sigma\varepsilon$. Taking $t=s-t_0$ and
letting $t_0\to-\infty$, we obtain
\[
 u(s-\sigma\varepsilon,x)\le v(s,x)\le u(s+\sigma\varepsilon,x)
 \quad\hbox{for all }x\in\overline\Omega .
\]
Applying the comparison principle again, we obtain that
the above inequalities hold for all $s\in\mathbb R$.
Since $\sigma$ is independent of $\varepsilon$,
letting $\varepsilon\to0^+$ yields $v\equiv u$.
This completes the proof.$\quad\Box$

\section{Propagation dynamics of the entire solution}\label{sec-propagationdynamics}

In this section, we prove Theorems~\ref{N=2thm} and~\ref{Ngeq3thm}.
Since every constant in $[0,\theta]$ is a stable equilibrium
in the combustion case, the Liouville-type argument employed
by Hamel and Zhang~\cite{Hamel2023} in the bistable case
cannot be directly applied to exclude intermediate limiting states.
For $N=2$, we use a logarithmic cutoff argument to show that
$u_\infty\equiv1$.
For $N\geq3$ and $\alpha>0$, we combine the weighted asymptotic
condition \eqref{past condition} with energy comparisons on conical
annuli to establish that the spherical mean of $u_\infty$ converges
to either $0$ or $1$ at infinity.
In the former case, by employing a rescaling argument and stability
estimates adapted from Cabr\'e, Figalli, Ros-Oton and
Serra~\cite{Cabre2020}, we rule out concentration near the axis
and obtain the uniform decay of $u_\infty$ as $x_1\to+\infty$.

\subsection{Proof of Theorem \ref{N=2thm}}\label{subsectionN=2}

\noindent\textbf{Proof of Theorem \ref{N=2thm}}.
Denote
\begin{equation}\label{DefoU}
 U(x):=u_\infty(x)=\lim_{t\to+\infty}u(t,x),\quad x\in\overline\Omega.
\end{equation}
By Theorem \ref{wellposedness}, we have
\[
 0<U\le1,\quad -\Delta U=f(U)\ge0\quad\hbox{in }\Omega,\quad
 \partial_\nu U=0\quad\hbox{on }\partial\Omega .
\]
For $b>1$, set
\[
 \eta_b(x)=
 \begin{cases}
  1,&|x|\le b,\\[2pt]
  \displaystyle\frac{\ln(b^2/|x|)}{\ln b},&b<|x|<b^2,\\[5pt]
  0,&|x|\ge b^2 .
 \end{cases}
\]
Multiplying the equation by $\eta_b^2(1-U)$, integrating
by parts over $\Omega$ and using the Neumann boundary
condition and Young's inequality, we obtain
\[
 \begin{aligned}
 \int_\Omega\eta_b^2|\nabla U|^2\,dx+
  \int_\Omega\eta_b^2(1-U)f(U)\,dx&=2\int_\Omega\eta_b(1-U)\nabla U\cdot\nabla\eta_b\,dx\\
 &\le\frac12\int_\Omega\eta_b^2|\nabla U|^2\,dx+
  2\int_\Omega(1-U)^2|\nabla\eta_b|^2\,dx .
 \end{aligned}
\]
Fix $a>0$ and let $b>\max\{1,a\}$. Since $N=2$,
$0<U\leq 1$ and $(1-U)f(U)\geq 0$, using polar
coordinates, we obtain
\[
\begin{aligned}
0\leq\int_{\Omega\cap B_a}|\nabla U|^2\,dx
\leq\int_{\Omega}\eta_b^2|\nabla U|^2\,dx
\leq4\int_{\mathbb R^2}|\nabla\eta_b|^2\,dx=\frac{8\pi}{(\ln b)^2}
\int_b^{b^2}\frac{dr}{r}
=\frac{8\pi}{\ln b}.
\end{aligned}
\]
Letting $b\to+\infty$ gives $\nabla U=0$ in $\Omega\cap B_a$.
Since $a>0$ is arbitrary and $\Omega$ is connected, we get $U\equiv q$ in $\overline{\Omega}$
for some $q\in(0,1]$. On the other hand,
for each $s\in\mathbb R$, it follows from $u_t>0$ and \eqref{past condition} that
\[
 q\ge\lim_{t\to-\infty}u(t,ct+s,0)=\phi(s).
\]
Letting $s\to-\infty$ yields $q\geq 1$. Hence $q=1$ and
$U\equiv 1$ in $\overline{\Omega}$. It then follows from
Theorem \ref{wellposedness} that
\[
u(t,\cdot)\to 1\quad\text{in }C_{\rm loc}^2(\overline{\Omega})
\;\text{as }t\to+\infty.
\]
This completes the proof.$\quad\Box$

\subsection{Proof of Theorem \ref{Ngeq3thm}}\label{subsectionNg3}

\begin{lemma}\label{thm uinfty>theta}
Let $N\geq2$ and let $0<u_\infty\leq1$ be a solution of \eqref{uinftyse} in $\overline{\Omega}$. If $\liminf\limits_{x\in\overline{\Omega},x_1\rightarrow+\infty}u_\infty(x)>\theta$, then $u_\infty\equiv1$ in $\overline{\Omega}$, where $\Omega$ and $\theta$ are given in \eqref{def of Omega}-\eqref{def of h} and \eqref{deltakappa}, respectively.
\end{lemma}

\begin{proof}
First, using the condition $\liminf\nolimits_{x\in\overline{\Omega},x_1\rightarrow+\infty}u_\infty(x)>\theta$, by an argument similar to that in \cite[Lemma 3.2]{Hamel2023}, we can prove that
\begin{equation}\label{uinfryr1}
u_\infty(x) \to 1\quad\text{uniformly in}\;\left(x_2,\dots,x_N\right) \text{ as } x_1\to+\infty,\;x\in\overline{\Omega}.
\end{equation}
Let $g$ be any given $C^{1,1}([0,1],\Bbb{R})$ function which satisfies
\begin{equation}\label{Fung}
g(0)=g\left(\theta_3\right)=g(1)=0,\;g'(0)<0,\;g'(1)<0,\;g'(\theta_3)>0,
\end{equation}
\begin{equation}\label{Fung1}
g<0\;\text{in}\;(0,\theta_3),\;0<g\leq f\;\text{on}\;(\theta_3,1),\;\int_0^1g(s)ds>0,
\end{equation}
where the constant $\theta_3$ satisfies $\theta<\theta_3<1$ with $\theta$ being the ignition temperature defined in \eqref{deltakappa}, $f$ satisfies condition \eqref{deltakappa}.
Clearly, $g$ is a bistable nonlinearity and $f\geq g$ on $[0,1]$. Then, according to the classical results about bistable reaction-diffusion equations (see \cite{Aronson1978,Fife1977}), we know that there exist $c_g>0$ and a $C^2(\Bbb{R})$ function $\phi_g:\Bbb{R}\rightarrow(0,1)$ such that
\begin{equation*}
\left\{\begin{array}{l}
\phi_g''+c_g\phi_g'+g(\phi_g)=0\quad{\rm in}\;\mathbb{R},\\
\phi_g(-\infty)=1,\;\phi_g(+\infty)=0.
\end{array}\right.
\end{equation*}
Now we extend $g$ to $\Bbb{R}\backslash[0,1]$ so that the extended function belongs to $C^{1,1}(\Bbb{R},\Bbb{R})$ as follows: $g(s)=g'(0)s$ for $s<0$, and $g(s)=g'(1)(s-1)$ for $s>1$.
Then, by \eqref{Fung} and \eqref{Fung1}, there exists $\varrho>0$ small enough such that the $C^1(\Bbb{R})$ function $g-\varrho$ satisfies
$$
g(\alpha_\varrho)-\varrho=g(\theta_\varrho)-\varrho=g(\beta_\varrho)-\varrho=0
$$
for some $\alpha_\varrho<0<\theta<\theta_3<\theta_\varrho<\beta_\varrho<1$, with
\begin{equation*}
\left\{\begin{array}{l}
g'(\alpha_\varrho)<0,\;g'(\theta_\varrho)>0,\;g'(\beta_\varrho)<0,\\
g-\varrho<0\;\text{in}\;(\alpha_\varrho,\theta_\varrho),\;g-\varrho>0\;\text{in}\;(\theta_\varrho,\beta_\varrho),\;\int_{\alpha_\varrho}^{\beta_\varrho}(g-\varrho)>0.
\end{array}\right.
\end{equation*}
Clearly, there are $c_\varrho>0$ and a $C^2(\Bbb{R})$ function $\phi_\varrho:\Bbb{R}\rightarrow(\alpha_\varrho,\beta_\varrho)$ such that
\begin{equation}\label{planart-fb1}
\left\{\begin{array}{l}
\phi_\varrho''+c_\varrho\phi_\varrho'+g(\phi_\varrho)-\varrho=0\quad{\rm in}\;\mathbb{R},\\
\phi_\varrho(-\infty)=\beta_\varrho,\;\phi_\varrho(+\infty)=\alpha_\varrho.
\end{array}\right.
\end{equation}
In addition, there holds $f\geq g-\varrho$ on $[\alpha_\varrho,1]$. From $u_\infty>0$, \eqref{uinfryr1} and \eqref{planart-fb1}, there exists $X_1>0$ such that
\begin{equation}\label{initial3.2}
u_\infty(x)\geq\phi_\varrho\left(-x_1+X_1\right)\quad\text{for~all}\;x\in\overline{\Omega}.
\end{equation}
For all $(t,x)\in\Bbb{R}\times\Bbb{R}^N$, let $u^-(t,x):=\phi_\varrho\left(-x_1-c_\varrho t+X_1\right)$.
Then we have $\nu \cdot \nabla u^-\leq0$ by $\phi_\varrho'<0$ and \eqref{boundarycheck}. In addition, by $f\geq g-\varrho$ on $[\alpha_\varrho,1]$ and \eqref{planart-fb1}, one has
\begin{equation}\label{cp2}
-\Delta u_{\infty}-f\left(u_{\infty}\right)=u^-_t-\Delta u^--g(u^-)+\varrho
\geq u^-_t-\Delta u^--f(u^-)\quad\text{in}\;\Bbb{R}\times\Bbb{R}^N.
\end{equation}
It then follows from \eqref{initial3.2}, \eqref{cp2} and the comparison principle that
\begin{equation}\label{cp3}
u_\infty(x)\geq u^-(t,x)=\phi_\varrho\left(-x_1-c_\varrho t+X_1\right)\quad\text{in}\;(t,x)\in[0,+\infty)\times\overline{\Omega}.
\end{equation}
Letting $t\rightarrow+\infty$, by \eqref{cp3}, we obtain
$$
u_\infty(x)\geq\phi_\varrho\left(-\infty\right)=\beta_\varrho\quad\text{in}\;\overline{\Omega}.
$$
Combining with $\theta<\beta_\varrho\leq u_\infty\leq1$ and $f>0$ in $(\theta,1)$, we obtain that $u_\infty\equiv1$ in $\overline{\Omega}$.
This completes the proof.
\end{proof}\\

In what follows, let $N\geq3$, $R>0$ and $\alpha\in[0,\pi/2)$.
Let $u$ and $U$ be as in Theorem~\ref{wellposedness} and \eqref{DefoU}, respectively.
By \eqref{past condition}, for some $\beta\in(0,1)$, we have
\begin{equation}\label{fn:1}
 \sup_{x\in\overline\Omega}
 \frac{|u(t,x)-\phi(x_1-ct)|}{\phi^\beta(x_1-ct)}
 \longrightarrow0\quad\text{as }t\to-\infty.
\end{equation}
In the following lemmas and propositions, we assume that $\alpha>0$.
Set
\[
 \mathcal C=\{x\in\mathbb R^N:x_1>0,\ |x'|<x_1\tan\alpha\},
 \quad\Sigma=\mathcal C\cap\mathbb S^{N-1},\quad r=|x|.
\]
For $0<a<b\leq+\infty$, let $A_{a,b}=\mathcal C\cap\{a<r<b\}$
and $D_a=A_{a,+\infty}$. For $r>L$ and $w$ integrable on $r\Sigma$, let
\[
 \bar w(r)=\frac{1}{|\Sigma|}\int_\Sigma w(r\omega)\,d\omega.
\]
Set $v_s(y)=U(sy)$ for $s>0$ and $y\in s^{-1}\overline\Omega$, and
$\mathcal F(z)=\int_0^z f(q)\,dq$ for $z\in[0,1]$.
For $x_0\in\mathbb R^N$ and $\lambda>0$, set
\[
 \Omega_\lambda=\frac{\Omega-x_0}{\lambda},\quad
 v(y)=U(x_0+\lambda y),\quad y\in\overline{\Omega_\lambda}.
\]
Denote by
\[
\Gamma_\lambda=\{y\in\partial\Omega_\lambda:
(x_0+\lambda y)_1>L\cos\alpha\}
\]
the conical part of $\partial\Omega_\lambda$.
As shown in the proof of Theorem~\ref{wellposedness}, $U$ is stable in the
sense of Definition~\ref{def SS}.
Taking $\varphi(x)=\xi((x-x_0)/\lambda)$ in \eqref{def semistable} and changing variables,
we obtain
\begin{equation}\label{fn:2}
 \int_{\Omega_\lambda}\!
 \big(|\nabla\xi|^2-\lambda^2 f'(v)\xi^2\big)\,dy\geq0
 \quad\text{for all }\xi\in C_c^1(\overline{\Omega_\lambda}).
\end{equation}
For each such rescaling, denote
\[
 g=|\nabla v|,\quad D=|D^2v|^2-|\nabla g|^2,
\]
where $\nabla g$ is understood in the weak sense.
The following estimates are inspired by the geometric
inequality of Sternberg and Zumbrun \cite{Sternberg1998}
and the arguments of Cabr\'e, Figalli, Ros-Oton and
Serra \cite[Lemma~2.3 and Step~1 of the proof of
Proposition~2.4]{Cabre2020}.
Here we also take into account the Neumann boundary
condition on the conical part of the domain.

\begin{lemma}\label{fn:stab}
Let $\eta\in C_c^1(\overline{\Omega_\lambda})$ be such that
$\operatorname{supp}\eta\cap\partial\Omega_\lambda\subset\Gamma_\lambda$.
Then
\begin{equation}\label{fn:4}
 \int_{\Omega_\lambda}\eta^2 D\,dy
 \leq\int_{\Omega_\lambda}g^2|\nabla\eta|^2\,dy
\end{equation}
and
\begin{equation}\label{fn:5}
 \int_{\Omega_\lambda}\eta^2\Big(
  \lambda^2\big|\nabla(\mathcal F(v))\big|
  +\big|\nabla(g^2)\big|\Big)\,dy
 \leq C_N
 \left(\int_{\Omega_\lambda}\eta^2g^2\,dy\right)^{1/2}
 \left(\int_{\Omega_\lambda}g^2|\nabla\eta|^2\,dy\right)^{1/2},
\end{equation}
where $C_N>0$ depends only on $N$.
\end{lemma}

\begin{proof}
All volume integrals in this proof are taken over $\Omega_\lambda$.
By a change of variables, we have
\[
 -\Delta v=\lambda^2 f(v)\quad\text{in }\Omega_\lambda,\quad
 \partial_\nu v=0\quad\text{on }\partial\Omega_\lambda.
\]
Taking $\xi=(g^2+\delta^2)^{1/2}\eta$ in \eqref{fn:2} and letting
$\delta\to0^+$, we obtain by dominated convergence that
\[
 \int\lambda^2 f'(v)g^2\eta^2\,dy
 \leq\int\left(\eta^2|\nabla g|^2+
 \eta\nabla(g^2)\cdot\nabla\eta+g^2|\nabla\eta|^2\right)\,dy.
\]
By elliptic regularity, $v$ is of class $C^{3,\gamma}$ locally in
$\Omega_\lambda$ and up to $\Gamma_\lambda$ for some $\gamma\in(0,1)$.
Differentiating the equation for $v$, we obtain
\[
 \frac12\Delta(g^2)=|D^2v|^2-\lambda^2 f'(v)g^2
 \quad\text{in }\Omega_\lambda.
\]
On $\Gamma_\lambda$, $\nabla v$ is tangent to the boundary.
Differentiating $\nu\cdot\nabla v=0$ in the direction $\nabla v$ and
using the convexity of the cone, we get
\[
 \frac12\partial_\nu(g^2)
 =-\langle D_{\nabla v}\nu,\nabla v\rangle\leq0
 \quad\text{on }\Gamma_\lambda.
\]
Multiplying the identity for $\Delta(g^2)/2$ by $\eta^2$, integrating
by parts and using the above inequalities, we obtain
\[
 \int\eta^2D\,dy\leq\int g^2|\nabla\eta|^2\,dy
 +\frac12\int_{\Gamma_\lambda}\eta^2\partial_\nu(g^2)\,dS_y
 \leq\int g^2|\nabla\eta|^2\,dy.
\]
This proves \eqref{fn:4}.

We now prove \eqref{fn:5}. At each point where $g>0$, choose an orthonormal
basis $(E_1,\ldots,E_N)$ with $E_1=\nabla v/g$. In this basis, write
$v_{ij}=D^2v[E_i,E_j]$ and set $\tau=\sum_{i=2}^N v_{ii}$.
Since $\nabla g=D^2v\,E_1$, we have
\[
 D=\sum_{i=2}^N\sum_{j=1}^N v_{ij}^2,\quad
 |\tau|\leq\sqrt{(N-1)D},\quad v_{11}=-\lambda^2 f(v)-\tau.
\]
It follows from $f(v)\geq0$ that
\[
 |D^2v|\leq |v_{11}|+\sqrt{2D}\leq\lambda^2 f(v)+C_N\sqrt D.
\]
Set $\tau=0$ on $\{g=0\}$, where $\nabla g=0$ almost everywhere.
Thus $D\geq0$ almost everywhere and
\[
 \operatorname{div}(g\nabla v)=g\Delta v+\nabla g\cdot\nabla v
 =-2\lambda^2g f(v)-g\tau\quad\text{a.e. in }\Omega_\lambda.
\]
Multiplying by $\eta^2$, integrating by parts and using $\partial_\nu v=0$,
we obtain
\[
 2\int\eta^2\lambda^2 g f(v)\,dy
 =2\int\eta g\nabla v\cdot\nabla\eta\,dy-\int\eta^2g\tau\,dy.
\]
From the Cauchy--Schwarz inequality and \eqref{fn:4}, one has
\[
 \int\eta^2g\big(\lambda^2 f(v)+\sqrt D\big)\,dy
 \leq C_N\left(\int\eta^2g^2\,dy\right)^{1/2}
          \left(\int g^2|\nabla\eta|^2\,dy\right)^{1/2}.
\]
Since $|\nabla(\mathcal F(v))|=g f(v)$ and
$|\nabla(g^2)|\leq2g|D^2v|\leq2\lambda^2 g f(v)+C_Ng\sqrt D$,
we obtain \eqref{fn:5}. This completes the proof.
\end{proof}

\begin{proposition}\label{fn:mean}
Let $a>2L$. Then $\bar U(r)\to\ell$ as $r\to+\infty$ for some
$\ell\in[0,\theta]\cup\{1\}$. Moreover, for every $0<b_1<b_2<+\infty$,
\begin{equation}\label{fn:3}
 \int_{D_a}r^{2-N}|\nabla U|^2\,dx<+\infty,\qquad
 v_s\rightarrow\ell\quad\text{in }H^1(A_{b_1,b_2})
 \quad\text{as }s\to+\infty.
\end{equation}
The convergence of $v_s$ is uniform on
$\{y\in\overline{A_{b_1,b_2}}:\angle(y,e_1)\geq\gamma_0\}$
for every $\gamma_0\in(0,\alpha)$.
If $\ell=1$, then $U\equiv1$ in $\overline\Omega$.
If $\ell\leq\theta$, then $\int_{D_a}r^{2-N}\mathcal F(U)\,dx<+\infty$.
\end{proposition}

\begin{proof}
For $w=U$ or $w=(1-U)^2$, the Neumann condition yields
\[
\big(r^{N-1}\bar w'(r)\big)'
=r^{N-1}\overline{\Delta w}(r)
\quad\text{for }r>L.
\]
Since $\Delta U\leq0$, $r^{N-1}\bar U'(r)$ is nonincreasing.
Hence $\bar U$ is eventually monotone and converges to some
$\ell\in[0,1]$ as $r\to+\infty$.
For $w=(1-U)^2$, we have
$\Delta w=2|\nabla U|^2+2(1-U)f(U)\geq2|\nabla U|^2$.
Integrating the identity for $\bar w$ twice, we obtain, for $b>a$,
\[
 \bar w(b)-\bar w(a)
 =a^{N-1}\bar w'(a)\int_a^b r^{1-N}\,dr
 +\frac{1}{N-2}\int_a^b r\left(1-\left(\frac rb\right)^{N-2}\right)
 \overline{\Delta w}(r)\,dr.
\]
Since $w$ is bounded and $N\geq3$, letting $b\to+\infty$ yields
\[
 \frac{1}{|\Sigma|}\int_{D_a}r^{2-N}|\nabla U|^2\,dx
 =\int_a^\infty r\,\overline{|\nabla U|^2}(r)\,dr
 \leq\frac12\int_a^\infty r\,\overline{\Delta w}(r)\,dr<+\infty.
\]
Fix $0<b_1<b_2<+\infty$. For all sufficiently large $s$, one has
\[
 \int_{A_{b_1,b_2}}|\nabla v_s|^2\,dy
 =s^{2-N}\int_{A_{sb_1,sb_2}}|\nabla U|^2\,dx
 \leq b_2^{N-2}\int_{D_{sb_1}}r^{2-N}|\nabla U|^2\,dx
 \rightarrow0\quad\text{as }s\to+\infty.
\]
Since $\bar U(sr)\to\ell$ uniformly for $r\in[b_1,b_2]$,
Poincar\'e's inequality yields \eqref{fn:3}.
For $\psi\in C_c^\infty(A_{b_1,b_2})$ with
$\int_{A_{b_1,b_2}}\psi\,dy=1$, we have
\[
f(\ell)=\lim_{s\to+\infty}\int_{A_{b_1,b_2}}f(v_s)\psi\,dy
=\lim_{s\to+\infty}s^{-2}\int_{A_{b_1,b_2}}
\nabla v_s\cdot\nabla\psi\,dy=0.
\]
Hence $\ell\in[0,\theta]\cup\{1\}$.
Choose $\chi\in C_c^\infty(\mathbb R)$ with $\chi=1$ on $[1,4]$ and
$\operatorname{supp}\chi\subset(1/2,8)$. For $s>2L$, define $\eta$ on
$s^{-1}\overline\Omega$ by
\[
 \eta(y)=
 \begin{cases}
 \chi(|y|),&y_1>0,\\
 0,&y_1\leq0.
 \end{cases}
\]
Since $R<L<s/2$, applying \eqref{fn:5} with
$x_0=0$ and $\lambda=s$, we obtain
\[
 \int_{A_{1,4}}\left(\big|\nabla(|\nabla v_s|^2)\big|
 +s^2\big|\nabla(\mathcal F(v_s))\big|\right)\,dy
 \leq C I(s),\quad
 I(s):=\int_{A_{1/2,8}}|\nabla v_s|^2\,dy.
\]
By \eqref{fn:3}, $I(s)\to0$ and hence $|\nabla v_s|^2\to0$ in
$W^{1,1}(A_{1,4})$. By rotational invariance and uniqueness in Theorem~2.2,
$U$ is axially symmetric. Denote $v_s(y)=V_s(y_1,\rho)$ with $\rho=|y'|$.
For $0<\gamma_0<\alpha$, consider the planar sector
\[
 Q_{\gamma_0}=\{(t,\rho):1<(t^2+\rho^2)^{1/2}<4,\;
 t>0,\;t\tan\gamma_0<\rho<t\tan\alpha\}.
\]
Since $\sin\gamma_0\leq\rho\leq4$ on $Q_{\gamma_0}$ and
$|\nabla v_s(y)|^2=|\nabla V_s(y_1,\rho)|^2$, we have
\[
|\nabla V_s|^2\to0\quad\text{in }
W^{1,1}(Q_{\gamma_0})\hookrightarrow L^2(Q_{\gamma_0}).
\]
Moreover, \eqref{fn:3} and $0\leq V_s\leq1$ yield
$V_s\to\ell$ in $L^4(Q_{\gamma_0})$. Hence
\[
V_s\to\ell\quad\text{in }
W^{1,4}(Q_{\gamma_0})\hookrightarrow C^0(\overline{Q_{\gamma_0}}).
\]
Taking $r=2s$ gives
\begin{equation}\label{fn:6}
\sup_{\substack{\omega\in\overline\Sigma\\
\angle(\omega,e_1)\geq\gamma_0}}
|U(r\omega)-\ell|\longrightarrow0
\quad\text{as }r\to+\infty.
\end{equation}

If $\ell=1$, then $\Delta(1-v_s)=s^2f(v_s)\geq0$.
By the mean-value inequality and \eqref{fn:3}, we have
\[
\sup_{\substack{\omega\in\overline\Sigma\\
\angle(\omega,e_1)\leq\alpha/2}}
(1-v_s(2\omega))
\leq C\|1-v_s\|_{L^2(A_{1,4})}\longrightarrow0.
\]
Together with \eqref{fn:6} for $\gamma_0=\alpha/2$,
this yields $U(x)\to1$ as $x_1\to+\infty$.
Hence $U\equiv1$ in $\overline\Omega$ by Lemma~\ref{thm uinfty>theta}.

If $\ell\leq\theta$, set $s_j=2^ja$ and $I_j=I(s_j)$
for $j\geq0$, and
\[
B(s)=\frac{1}{|A_{s,2s}|}
\int_{A_{s,2s}}\mathcal F(U)\,dx
\quad\text{for }s\geq a.
\]
Since $a/2>L$, bounded overlap gives
\[
\sum_{j\geq0}I_j
=\sum_{j\geq0}s_j^{2-N}
\int_{A_{s_j/2,8s_j}}|\nabla U|^2\,dx
\leq C\int_{D_{a/2}}r^{2-N}|\nabla U|^2\,dx
<+\infty
\]
by \eqref{fn:3} and local regularity on $\overline{A_{a/2,a}}$.
By the $L^1$ Poincar\'e inequality on $A_{1,4}$
and \eqref{fn:5}, we have
\[
s_j^2|B(s_j)-B(s_{j+1})|
\leq C\int_{A_{1,4}}s_j^2
\big|\nabla(\mathcal F(v_{s_j}))\big|\,dy
\leq CI_j.
\]
By \eqref{fn:3}, $B(s_j)\to\mathcal F(\ell)=0$.
Using
\[
B(s_j)=\sum_{k\geq j}\big(B(s_k)-B(s_{k+1})\big),
\quad
\int_{A_{s_j,2s_j}}r^{2-N}\mathcal F(U)\,dx
\leq |A_{1,2}|s_j^2B(s_j)
\]
together with $s_j^2/s_k^2=4^{j-k}$ and
$\sum_{j=0}^k4^{j-k}\leq4/3$, we obtain
\begin{equation}\label{fn:7}
s_j^2B(s_j)\leq C\sum_{k\geq j}4^{j-k}I_k,
\quad
\int_{D_a}r^{2-N}\mathcal F(U)\,dx
\leq C\sum_{j\geq0}s_j^2B(s_j)
\leq C\sum_{k\geq0}I_k<+\infty.
\end{equation}
This completes the proof.
\end{proof}

Fix $T\in\mathbb R$ and $L<a<b<+\infty$.
Set $A=A_{a,b}$, $v=u(T,\cdot)$ and let
\[
E_A(w)=\int_A\left(\frac12|\nabla w|^2-\mathcal F(w)\right)\,dx
\quad\text{for }w\in H^1(A),\quad 0\leq w\leq1.
\]
For $W\in H^1(A)$ satisfying $0<c_W\leq W\leq v$
a.e. in $A$, define $a_W$ and $G$ by
\[
u(a_W(x),x)=W(x),\quad
G(x)=(\nabla_x u)(a_W(x),x)
\quad\text{for a.e. }x\in A.
\]

\begin{lemma}\label{fn:energy}
If $W$ has trace $v$ on $a\Sigma\cup b\Sigma$, then
\begin{equation}\label{fn:8}
E_A(W)-E_A(v)
=\int_A\int_{a_W(x)}^T u_t^2\,dt\,dx
+\frac12\int_A|\nabla W-G|^2\,dx\geq0.
\end{equation}
Moreover, let $H\in H^1(A)$ solve
\[
\begin{cases}
\Delta H=0 & \text{in } A,\\
H=v & \text{on } a\Sigma\cup b\Sigma,\\
\partial_\nu H=0 & \text{on } \partial A\cap\partial\Omega.
\end{cases}
\]
Then $Z=(v-H)_+$ satisfies
\begin{equation}\label{fn:9}
\frac12\int_A|\nabla Z|^2\,dx
\leq\int_{\{v>H\}}\big(\mathcal F(v)-\mathcal F(H)\big)\,dx
\leq\int_A\mathcal F(U)\,dx.
\end{equation}
\end{lemma}

\begin{proof}
By \eqref{fn:1}, we can choose $S<T$ such that
$\sup_{\overline A}u(S,\cdot)<c_W$. Set
$m:=\min_{[S,T]\times\overline A}u_t>0$.
By the implicit function theorem and the Sobolev chain rule,
$a_W\in H^1(A)$ and
\[
 0\leq T-a_W\leq\frac{v-W}{m},\quad
 \nabla W=G+u_t(a_W(x),x)\nabla a_W\quad\text{a.e. in }A.
\]
Set
\[
 e(t,x)=\tfrac12|\nabla u(t,x)|^2-\mathcal F(u(t,x)),\quad
 J(x)=\int_{a_W(x)}^T u_t(t,x)\nabla u(t,x)\,dt.
\]
Then $J\in H^1(A;\mathbb R^N)$. Since
$\operatorname{div}(u_t\nabla u)=e_t+u_t^2$, one gets
\[
\operatorname{div}J
=e(T,x)-e(a_W(x),x)+\int_{a_W(x)}^T u_t^2\,dt
-G\cdot(\nabla W-G).
\]
Since $a_W=T$ on $a\Sigma\cup b\Sigma$ and
$\partial_\nu u=0$ on the lateral boundary,
$J\cdot\nu=0$ on $\partial A$. Hence
\[
0=\int_A\operatorname{div}J\,dx
=E_A(v)+\int_A\int_{a_W(x)}^T u_t^2\,dt\,dx
+\int_A\left(\frac12|G|^2-G\cdot\nabla W
+\mathcal F(W)\right)\,dx.
\]
Completing the square gives \eqref{fn:8}.

By the maximum principle, we obtain $0<\min_{\overline A}v\leq H\leq1$.
Set $W=v-Z=\min\{v,H\}$.
Testing the equation for $H$ with $Z$ yields
\[
\int_A\nabla H\cdot\nabla Z\,dx=0.
\]
Thus,
\begin{equation*}
\int_A\big(|\nabla v|^2-|\nabla W|^2\big)\,dx
=\int_A|\nabla Z|^2\,dx.
\end{equation*}
Since $v\leq U$ and $\mathcal F$ is nondecreasing on $[0,1]$,
\eqref{fn:8} yields \eqref{fn:9}. This completes the proof.
\end{proof}

\begin{lemma}\label{fn:tail}
For $a>L$ and $T\in\mathbb R$, set $v=u(T,\cdot)$ on $\overline{D_a}$.
Then $v\in H^1(D_a)$ and $\bar v(r)\to0$ as~$r\to+\infty$.
\end{lemma}

\begin{proof}
By \eqref{fn:1} and $\phi(z)=\theta e^{-cz}$ for $z\geq0$,
one can choose $t_0<T$ with $u(t_0,x)\leq Ce^{-\beta c x_1}$ in $D_a$.
Since $x_1\geq r\cos\alpha$, we have
\[
\int_{D_a}u(t_0,x)^2\,dx
\leq C\int_a^\infty r^{N-1}e^{-2\beta cr\cos\alpha}\,dr<+\infty.
\]
For $\xi\in C_c^1((a,+\infty))$, testing with $\xi(r)^2u$ gives
\[
Y'(t)+\int_{D_a}\xi^2|\nabla u|^2\,dx
\leq 2\|f'\|_\infty Y(t)+4\int_{D_a}u^2|\nabla\xi|^2\,dx,
\quad
Y(t)=\int_{D_a}\xi^2u(t,x)^2\,dx.
\]
For $0<\lambda\leq1$ and $J>2a$, take
$\xi(r)=\eta(r)e^{-\lambda r}\chi_J(r)$ with smooth cutoff functions
$0\leq\eta,\chi_J\leq1$ satisfying
\[
\eta(r)=
\begin{cases}
0 & \text{near }a,\\
1 & \text{for }r\geq2a,
\end{cases}
\quad
\chi_J(r)=
\begin{cases}
1 & \text{for }r\leq J,\\
0 & \text{for }r\geq2J,
\end{cases}
\quad
|\chi_J'(r)|\leq\frac{C}{J}.
\]
Since $0<u<1$,
\[
4\int_{D_a}u^2|\nabla\xi|^2\,dx
\leq C_a+CY(t)+CJ^{N-2}e^{-2\lambda J}.
\]
By Gronwall's inequality on $[t_0,T]$, we obtain
\[
Y(T)\leq C_{a,T}\big(1+J^{N-2}e^{-2\lambda J}\big)
\]
with $C_{a,T}$ independent of $\lambda$ and $J$. Thus,
\[
\int_{D_a}\eta^2e^{-2\lambda r}v^2\,dx
=\lim_{J\to+\infty}Y(T)\leq C_{a,T}
\quad(0<\lambda\leq1).
\]
Letting $\lambda\to0^+$ gives $v\in L^2(D_a)$.
For $\xi=\eta\chi_J$, $u_t>0$ implies $Y'(T)\geq0$, whence
\[
\int_{A_{2a,J}}|\nabla v|^2\,dx
\leq C_a+C\|v\|_{L^2(D_a)}^2.
\]
Thus $v\in H^1(D_a)$ by local regularity on $\overline{A_{a,2a}}$.
By Jensen's inequality, one has
\[
\int_a^\infty\big(\bar v^2+|\bar v'|^2\big)\,dr
\leq\frac{a^{1-N}}{|\Sigma|}
\int_{D_a}\big(v^2+|\nabla v|^2\big)\,dx<+\infty.
\]
Hence $\bar v(r)\to0$ as $r\to+\infty$.
\end{proof}

\begin{remark}
{\rm
The role of considering the solution at a finite time
deserves some explanation.
Let $v=u(T,\cdot)$. By Lemma~\ref{fn:tail}, $\bar v(r)\to0$
as $r\to+\infty$ for each fixed $T$, whereas
$\bar v(r)\to\bar U(r)$ as $T\to+\infty$
for each fixed $r>L$.
In general, these two limits cannot be interchanged.
Suppose that $0<\ell\leq\theta$.
For any sufficiently small $\kappa_0>0$ and all
sufficiently large $T$, there exists a largest radius
$R_T$ such that
\[
 \bar v(R_T)=\kappa_0,\quad
 \bar v(r)\leq\kappa_0\quad\text{for all }r\geq R_T,
\]
with $R_T\to+\infty$ as $T\to+\infty$.
The equality at $R_T$ provides a positive lower bound
for the spherical mean of a suitable truncation of $v$,
while the inequality beyond $R_T$, combined with the
energy comparison in Lemma~\ref{fn:energy} and the weighted energy
estimate in Proposition~\ref{fn:mean}, enables us to derive
a conflicting upper bound.
}
\end{remark}

\begin{proposition}\label{fn:positive}
The limit $\ell$ in Proposition~\ref{fn:mean} does not belong to $(0,\theta]$.
\end{proposition}

\begin{proof}
Suppose that $0<\ell\leq\theta$. For $T\in\mathbb R$, set $v=u(T,\cdot)$.
For $L_0\geq8$ and $s/L_0>L$, let $H$ and $Z=(v-H)_+$ be as in
Lemma~\ref{fn:energy} on $A=A_{s/L_0,L_0s}$.
If $\bar v(L_0s)\leq\kappa_0$, integrating $(r^{N-1}\bar H')'=0$ gives
\begin{equation}\label{fn:10}
0\leq\bar H(r)\leq\kappa_0+
\frac{r^{2-N}-(L_0s)^{2-N}}{(s/L_0)^{2-N}-(L_0s)^{2-N}}
\leq\kappa_0+C_N L_0^{2-N},\quad \frac{s}{2}\leq r\leq4s.
\end{equation}
Since $0\leq H\leq1$, using local elliptic estimates up to the conical wall
and \eqref{fn:10}, we obtain
\[
\|H(s\,\cdot)\|_{C^1(\overline{A_{1,2}})}
\leq C\|H(s\,\cdot)\|_{L^2(A_{1/2,4})}
\leq C_0\big(\kappa_0+C_N L_0^{2-N}\big)^{\frac{1}{2}},
\]
where $C_0=C_0(N,\alpha)$.
Set $\varepsilon_*=(\theta/(4C_0))^2$.
If, in addition, $\kappa_0+C_N L_0^{2-N}\leq\varepsilon_*$, then
\begin{equation}\label{fn:11}
H\leq\frac{\theta}{4},\quad |\nabla H|\leq\frac{C}{s}
\quad\text{in }A_{s,2s}.
\end{equation}
Choose $\kappa_0$, $M$ and $L_0$ successively so that
\[
0<\kappa_0<\min\{\ell/2,\varepsilon_*/2\},\quad
M>2,\quad M^{2-N}<\theta\kappa_0/4,\quad
L_0\geq\max\{8,M\},\quad C_NL_0^{2-N}\leq\varepsilon_*/2.
\]
For each sufficiently large $r_*>2ML_0L$, take $T=T(r_*)$
such that $\bar v(r_*)>\kappa_0$.
By Lemma~\ref{fn:tail} and the continuity of $\bar v$,
$R_T=\max\{r\geq r_*:\bar v(r)=\kappa_0\}$ is well defined and
\begin{equation}\label{fn:12}
\bar v(R_T)=\kappa_0,\quad \bar v(r)\leq\kappa_0
\quad\text{for }r\geq R_T.
\end{equation}
Set $a_T=R_T/M$. For $s\geq a_T$, we have $s/L_0>2L$ and $L_0s\geq R_T$.
On $B_s^+=A_{s,2s}\cap\{v>\theta/2\}$, \eqref{fn:11} and \eqref{fn:12} yield
\[
Z=v-H\geq\frac{\theta}{4},\quad
|\nabla v|^2\leq2|\nabla Z|^2+\frac{C}{s^2}.
\]
From the scaled Poincar\'e inequality and \eqref{fn:9}, we have
\begin{equation}\label{fn:13}
s^{-2}|B_s^+|+\int_{B_s^+}|\nabla v|^2\,dx
\leq C\left(s^{-2}\int_A Z^2\,dx+\int_A|\nabla Z|^2\,dx\right)
\leq C\int_{A_{s/L_0,L_0s}}\mathcal F(U)\,dx.
\end{equation}
Set $s_j=2^ja_T$ for $j\geq0$.
By \eqref{fn:13}, bounded overlap and \eqref{fn:7}, we obtain
\begin{equation}\label{fn:14}
\begin{aligned}
\int_{D_{a_T}\cap\{v>\frac{\theta}{2}\}}
r^{2-N}|\nabla v|^2\,dx
&\leq\sum_{j\geq0}s_j^{2-N}
\int_{B_{s_j}^+}|\nabla v|^2\,dx\\
&\leq C\sum_{j\geq0}s_j^{2-N}
\int_{A_{\frac{s_j}{L_0},L_0s_j}}\mathcal F(U)\,dx\\
&\leq C\int_{D_{\frac{a_T}{L_0}}}
r^{2-N}\mathcal F(U)\,dx
=o(1)\quad\text{as }r_*\to+\infty.
\end{aligned}
\end{equation}

Choose a concave function $P\in C^2([0,1])$ with
\[
P(0)=0,\quad
P'=1\ \text{on }\left[0,\frac{\theta}{2}\right],\quad
P'=0\ \text{on }\left[\frac{3\theta}{4},1\right].
\]
Then $0\leq P'\leq1$ and $(\theta/2)v\leq P(v)\leq v$.
Set $G=-P''(v)|\nabla v|^2\geq0$ in $D_{a_T}$.
Since $P'(v)f(v)=0$ and $u_t>0$, we have
\begin{equation}\label{fn:15}
-\Delta P(v)=-P'(v)u_t(T,\cdot)-P''(v)|\nabla v|^2\leq G.
\end{equation}
As $P''=0$ on $[0,\theta/2]$, \eqref{fn:14} gives
\[
\int_{D_{a_T}}r^{2-N}G\,dx
\leq\|P''\|_\infty
\int_{D_{a_T}\cap\left\{v>\frac{\theta}{2}\right\}}r^{2-N}|\nabla v|^2\,dx=o(1)
\quad\text{as }r_*\to+\infty.
\]
Set $m(r)=\overline{P(v)}(r)$ for $r\geq a_T$.
By \eqref{fn:15}, the Neumann condition and Lemma~\ref{fn:tail}, one gets
\[
-(r^{N-1}m')'\leq r^{N-1}\bar G,\quad
0\leq m(r)\leq\bar v(r)\to0\quad\text{as }r\to+\infty.
\]
For $b>R_T$ and $a_T\leq r\leq b$, let
\[
B(r)=\left(\frac{a_T}{r}\right)^{N-2}+m(b)
+\frac{1}{N-2}\int_{a_T}^b
\max\{r,s\}^{2-N}s^{N-1}\bar G(s)\,ds.
\]
Then
\[
r^{N-1}B'(r)=(2-N)a_T^{N-2}-\int_{a_T}^r s^{N-1}\bar G(s)\,ds,
\quad -(r^{N-1}B')'=r^{N-1}\bar G.
\]
Since $B(a_T)\geq1\geq m(a_T)$ and $B(b)\geq m(b)$, it then follows from the comparison principle that
$m\leq B$ on $[a_T,b]$.
For fixed $T$, let $b\to+\infty$ in $m(R_T)\leq B(R_T)$.
By \eqref{fn:12} and $\max\{R_T,s\}^{2-N}\leq s^{2-N}$, we obtain
\begin{equation}\label{fn:16}
\frac{\theta\kappa_0}{2}\leq m(R_T)
\leq M^{2-N}+\frac{1}{(N-2)|\Sigma|}
\int_{D_{a_T}}r^{2-N}G\,dx
\leq\frac{\theta\kappa_0}{4}+o(1),
\end{equation}
a contradiction as $r_*\to+\infty$. This completes the proof.
\end{proof}

\begin{remark}
{\rm
It follows from Propositions~\ref{fn:mean} and~\ref{fn:positive}
that $\ell\in\{0,1\}$.
However, these two cases require different arguments.
When $\ell=1$, the subharmonicity of $1-U$ allows us to obtain
uniform convergence near the $x_1$-axis by means of the mean value
inequality, as shown in the proof of Proposition~\ref{fn:mean}.
When $\ell=0$, the same argument is no longer applicable,
since $U$ is superharmonic and the corresponding mean value
inequality provides only a lower bound for $U$.
More precisely, it follows from the uniform convergence away
from the $x_1$-axis established in Proposition~\ref{fn:mean}
that, if $\ell=0$ and $U$ fails to converge uniformly to $0$
as $x_1\to+\infty$, then there exist a constant $k>0$ and
a sequence $(x_j)_{j\geq1}$ in $\overline{\Omega}$ such that
\[
 x_{j,1}\to+\infty,\quad U(x_j)\geq k,\quad
 \frac{|x_j'|}{x_{j,1}}\to0
 \quad\text{as }j\to+\infty.
\]
This observation motivates the choice of the rescaling
in the following lemma.
}
\end{remark}

\begin{lemma}\label{fn:select}
Suppose that $\ell=0<\limsup_{x_1\to+\infty}U(x)$.
For each $e\in\mathbb S^{N-2}$, there exist $0<k<\theta$,
$0<\delta<\min\{1/4,(\sin\alpha)/2\}$, $t_j\to+\infty$ and $d_j>0$ such that
\begin{equation}\label{fn:17}
\begin{gathered}
U(t_j,d_je)\geq k,\quad \frac{d_j}{t_j}\to0,\\
|x'|\leq2d_j\quad\text{whenever }|x_1-t_j|\leq\delta t_j
\ \text{and }U(x)\geq k.
\end{gathered}
\end{equation}
Set
\[
L_j=\frac{\delta t_j}{16d_j},\quad
w_j(y)=U((t_j,0)+d_jy),\quad
\mu_j(y)=d_j^2f(w_j(y))\quad\text{for }y\in B_{16L_j}.
\]
Then $L_j\to+\infty$ and $w_j$ is a stable axisymmetric solution of
$-\Delta w_j=\mu_j\geq0$ in $B_{16L_j}$. Moreover,
\begin{equation}\label{fn:18}
\mu_j=0\quad\text{for }|y'|>2,\quad
w_j(0,e)\geq k,\quad
\varepsilon_j:=\frac{1}{|B_{L_j}|}\int_{B_{L_j}}w_j(y)\,dy\to0.
\end{equation}
\end{lemma}

\begin{proof}
Fix $0<\delta<\min\{1/4,(\sin\alpha)/2\}$. By assumption and axial symmetry, we can choose
$0<k<\theta$, $s_j\to+\infty$ and $r_j\geq0$
with $U(s_j,r_je)\geq2k$.
Set
\[
K=\{(t,d):t\geq0,\ 0\leq d\leq h(t),\ U(t,de)\geq k\}.
\]
By \eqref{fn:6}, we have $d/t\to0$ on $K$ as $t\to+\infty$ and hence
$\operatorname{dist}((s_j,r_je),\partial\Omega)\to+\infty$.
For large $j$, interior estimates give
\[
\sup_{B_1((s_j,r_je))}|\nabla U|\leq C_0.
\]
Hence,
\begin{equation*}
(s_j,r_j+d_0)\in K\quad
\text{for }d_0=\min\left\{\frac{1}{2},\frac{k}{1+C_0}\right\}.
\end{equation*}
Since $td/(s_j^2+t^2)$ vanishes at infinity on the closed set $K$, we obtain $(t_j,d_j)\in K$ with
\[
\frac{t_jd_j}{s_j^2+t_j^2}
=\max_{(t,d)\in K}\frac{td}{s_j^2+t^2}
\geq\frac{r_j+d_0}{2s_j},\quad
\frac{s_jd_0}{2}\leq t_jd_j\leq t_jh(t_j).
\]
Thus $t_j\to+\infty$ and $d_j/t_j\to0$.
For $|x_1-t_j|\leq\delta t_j$ and $U(x)\geq k$,
by the choice of $(t_j,d_j)$, we obtain
\[
\frac{|x'|}{d_j}
\leq\frac{t_j(s_j^2+x_1^2)}{x_1(s_j^2+t_j^2)}
\leq\max\left\{\frac{t_j}{x_1},\frac{x_1}{t_j}\right\}
\leq\frac{1}{1-\delta}<2.
\]
For large $j$, $L_j>1$ and $B_{\delta t_j}((t_j,0))\subset\Omega$.
The stability of $w_j$ in $B_{16L_j}$ follows from \eqref{fn:2}.
By \eqref{fn:17}, we have $w_j(y)<k<\theta$
and hence $\mu_j(y)=0$ whenever $|y'|>2$.
Since $d_jL_j/t_j=\delta/16$, we obtain from \eqref{fn:3} that
\[
\varepsilon_j
=\frac{1}{|B_{L_j}|}\int_{B_{L_j}}w_j(y)\,dy
=\frac{1}{|B_{\frac{\delta}{16}}|}
\int_{B_{\frac{\delta}{16}}(e_1)}v_{t_j}(z)\,dz\to0.
\]
This completes the proof.
\end{proof}

\begin{lemma}\label{fn:mass}
Let $\mu_j$ be as in Lemma~\ref{fn:select} and set
$M_j(R)=\int_{B_R}\mu_j(y)\,dy$ for $0<R<16L_j$.
Then
\begin{equation}\label{fn:19}
M_j(R)\leq CR^{\sigma_N},\quad
\sigma_N=\min\left\{1,\frac{N-3}{2}\right\},\quad 1\leq R\leq L_j,
\end{equation}
where $C$ is independent of $j$ and $R$.
\end{lemma}

\begin{proof}
Let $\rho=|y'|$ and, for $0<s<16L_j$, set
\[
E_j(s)=\int_{B_s}|\nabla w_j|^2\,dy,\quad
Q_j(s)=\int_{B_s}\frac{|\partial_\rho w_j|^2}{\rho^2}\,dy.
\]
For $0<s\leq8L_j$, choose a cutoff function $\eta\in C_c^\infty(B_{2s})$
with $0\leq\eta\leq1$, $\eta=1$ on $B_s$ and $s|\nabla\eta|+s^2|\Delta\eta|\leq C$.
Since $\Delta(1-w_j)^2=2|\nabla w_j|^2+2(1-w_j)\mu_j$ and
$\int_{B_{2s}}\Delta\eta\,dy=0$, we obtain after integration by parts that
\begin{equation}\label{fn:19a}
2E_j(s)\leq\int_{B_{2s}}\big((1-w_j)^2-1\big)\Delta\eta\,dy
\leq\frac{C}{s^2}\int_{B_{2s}}w_j\,dy\leq Cs^{N-2}.
\end{equation}
For $\rho>0$, $D^2w_j$ has eigenvalue $\partial_\rho w_j/\rho$ in the
$N-2$ angular directions orthogonal to $\nabla w_j$.
Hence
\[
D=|D^2w_j|^2-\big|\nabla|\nabla w_j|\big|^2
\geq(N-2)\frac{|\partial_\rho w_j|^2}{\rho^2}\quad\text{a.e. in }B_{16L_j}.
\]
By \eqref{fn:4} at scale $s$ and \eqref{fn:19a} at scale $2s$, we have
\begin{equation}\label{fn:19b}
(N-2)Q_j(s)\leq\int_{B_s}D\,dy
\leq\frac{C}{s^2}E_j(2s)\leq Cs^{N-4}\quad(0<s\leq4L_j).
\end{equation}
Fix cutoff functions $0\leq\psi,\chi\leq1$ with $\chi$ radial and
\[
\begin{cases}
\psi\in C_c^\infty((-2,2)), & \psi=1\quad\text{on }[-1,1],\\
\chi\in C_c^\infty(B'_3), & \chi=1\quad\text{on }B'_2.
\end{cases}
\]
For $1\leq R\leq L_j$, set $\zeta(y)=\psi(y_1/R)\chi(y')$.
Since $\zeta=1$ on $B_R\cap\{|y'|\leq2\}$ and $\operatorname{supp}\zeta\subset B_{4R}$,
we obtain from \eqref{fn:18} that
\[
M_j(R)\leq\int_{B_{4R}}\zeta\mu_j\,dy
=\int_{B_{4R}}\nabla w_j\cdot\nabla\zeta\,dy
=-\int_{B_{4R}}w_j\Delta\zeta\,dy
\leq C\left(R+\frac{1}{R}\right)\leq CR.
\]
Moreover, $\|\partial_1\zeta\|_2\leq C/\sqrt R$ and
$\|\rho\partial_\rho\zeta\|_2\leq C\sqrt R$.
By the Cauchy--Schwarz inequality and
\eqref{fn:19a}--\eqref{fn:19b}, we have
\begin{equation}\label{fn:19c}
\thickmuskip=3mu
\medmuskip=3mu
M_j(R)\leq\|\partial_1\zeta\|_2\sqrt{E_j(4R)}
+\|\rho\partial_\rho\zeta\|_2\sqrt{Q_j(4R)}
\leq C\left(\sqrt{\frac{E_j(4R)}{R}}+\sqrt{R Q_j(4R)}\right)
\leq CR^{\frac{N-3}{2}}.
\end{equation}
This completes the proof.
\end{proof}

\begin{proposition}\label{fn:zero}
If $\ell=0$, then $U(x)\to0$ as $x_1\to+\infty$, uniformly in $x'$.
\end{proposition}

\begin{proof}
Suppose that $\limsup_{x_1\to+\infty}U(x)>0$.
Let $k$, $L_j$, $w_j$, $\mu_j$ and $\varepsilon_j$ be as in Lemma~\ref{fn:select}.
Set $\sigma=\sigma_N<\min\{N-2,2\}$ and let $m_j(r)$ be the mean of $w_j$
on $\partial B_r$ for $0<r<16L_j$. By the divergence theorem, we have
\[
|\mathbb S^{N-1}|r^{N-1}m_j'(r)
=\int_{\partial B_r}\partial_\nu w_j\,dS_y=-M_j(r)\leq0.
\]
Hence
\[
m_j(L_j)\leq\frac{1}{|B_{L_j}|}\int_{B_{L_j}}w_j\,dy=\varepsilon_j.
\]
By Lemma~\ref{fn:mass}, we obtain
\[
m_j(r)=m_j(L_j)+\frac{1}{|\mathbb S^{N-1}|}
\int_r^{L_j}s^{1-N}M_j(s)\,ds
\leq\varepsilon_j+Cr^{2+\sigma-N},\quad 1\leq r\leq L_j.
\]
Since $w_j\leq1$ in $B_1$, we have
\begin{equation}\label{fn:20}
\int_{B_R}w_j\,dy
\leq |B_1|+|\mathbb S^{N-1}|\int_1^R r^{N-1}m_j(r)\,dr
\leq C\big(\varepsilon_jR^N+R^{2+\sigma}\big),
\quad 1\leq R\leq L_j.
\end{equation}
From \eqref{fn:19a} and \eqref{fn:20}, we obtain
\begin{equation}\label{fn:21}
E_j(R)\leq\frac{C}{R^2}\int_{B_{2R}}w_j\,dy
\leq C\big(\varepsilon_jR^{N-2}+R^\sigma\big),
\quad 1\leq R\leq\frac{L_j}{2}.
\end{equation}
Fix $R\geq1$. Since $L_j\geq4R$ for large $j$ and $\varepsilon_j\to0$, we obtain from
\eqref{fn:19b} and \eqref{fn:21} that
\begin{equation}\label{fn:22}
(N-2)\limsup_{j\to+\infty}Q_j(R)
\leq\frac{C}{R^2}\limsup_{j\to+\infty}E_j(2R)
\leq CR^{\sigma-2}.
\end{equation}
By axial symmetry and \eqref{fn:22}, we have
\[
\limsup_{j\to+\infty}\int_{B_b}|\nabla_{y'}w_j|^2\,dy
\leq b^2\limsup_{j\to+\infty}Q_j(R)\leq Cb^2R^{\sigma-2},\quad 0<b<R.
\]
Letting $R\to+\infty$ gives $\nabla_{y'}w_j\to0$ in $L^2_{\mathrm{loc}}(\mathbb R^N)$.
By \eqref{fn:21} and $0\leq w_j\leq1$, we obtain a subsequence such that
\[
w_j\to W\quad\text{weakly in }H^1_{\mathrm{loc}}(\mathbb R^N)
\quad\text{and strongly in }L^2_{\mathrm{loc}}(\mathbb R^N).
\]
Thus $\nabla_{y'}W=0$ and $-\Delta W\geq0$ in distributions.
As a bounded concave function of $y_1$ alone, $W$ is constant.
It then follows from \eqref{fn:20} that
\[
0\leq W=\frac{1}{|B_R|}\int_{B_R}W\,dy
\leq CR^{2+\sigma-N}\to0\quad\text{as }R\to+\infty.
\]
With a cutoff function $\eta\in C_c^\infty(B_4)$ equal to $1$ on $B_3$,
we obtain from \eqref{fn:5} and \eqref{fn:19a} that
\[
\big\||\nabla w_j|^2\big\|_{W^{1,1}(B_3)}
\leq CE_j(4)\leq C\int_{B_8}w_j\,dy\to0.
\]
Let $w_j(y_1,y')=W_j(y_1,\rho)$ with $\rho=|y'|$ and set $K=(-1/2,1/2)\times(1/2,3/2)$.
Using cylindrical coordinates and the two-dimensional Sobolev inequality, we obtain
\[
\|W_j\|_{L^4(K)}^4\leq C\|w_j\|_{L^2(B_3)}^2\to0
\]
and
\[
\|\nabla W_j\|_{L^4(K)}^2
\leq C\big\||\nabla W_j|^2\big\|_{W^{1,1}(K)}
\leq C\big\||\nabla w_j|^2\big\|_{W^{1,1}(B_3)}\to0.
\]
Thus $W_j\to0$ in $W^{1,4}(K)$. By Morrey's inequality and \eqref{fn:18}, we obtain the contradiction
\[
0<k\leq W_j(0,1)\to0.
\]
This completes the proof.
\end{proof}\\
\\
\noindent\textbf{Proof of Theorem \ref{Ngeq3thm}}.
For $\alpha>0$, Propositions~\ref{fn:mean} and~\ref{fn:positive} imply
$\ell\in\{0,1\}$. If $\ell=1$, then $U\equiv1$ by
Proposition~\ref{fn:mean}. That is, $u$ propagates completely in the sense of \eqref{def compro}.
If $\ell=0$, Proposition~\ref{fn:zero} gives
\[
 \lim_{a\to+\infty}\sup_{x\in\overline\Omega,\,x_1\geq a}U(x)=0.
\]
Hence $u$ is blocked.
For $\alpha=0$, let $m(s)$ be the mean of $U(s,\cdot)$ over $B_R'$.
By the Neumann condition, we have
\[
 -m''(s)=\frac{1}{|B_R'|}\int_{B_R'}f(U(s,x'))\,dx'\geq0,\quad s\in\mathbb R.
\]
Thus $m$ is bounded and concave on $\mathbb R$. Hence $m$ is constant.
Since $f(U)$ is nonnegative and has zero mean on each cross section,
we have $f(U)\equiv0$.
By~\eqref{fn:1} and $u\leq U$, we obtain
\[
 \sup_{\Omega}U\geq\lim_{t\to-\infty}u(t,ct+s,0)=\phi(s)>\theta,\quad s<0.
\]
Since $U(\Omega)$ is a connected subset of $[0,\theta]\cup\{1\}$,
we obtain $U\equiv1$. This completes the proof.$\quad\Box$

\section{Long-time behaviors of solutions and transition fronts}\label{sec-transitionfront}

In this section, we prove Theorems~\ref{transitionfront-thm}
and~\ref{blocked-front-thm}.
We show that the entire solution $u$ is a transition front in both
cases by explicitly specifying the families
$(\Omega_t^\pm)_{t\in\mathbb R}$ and $(\Gamma_t)_{t\in\mathbb R}$.
In the case of complete propagation, the main difficulty lies in
constructing suitable sub- and supersolutions to overcome the
degeneracy of $f$ at $0$.
To this end, we again employ the weight $\phi^\beta$
(see Lemmas~\ref{lem:funnel51} and~\ref{lem:funnel52}).
Combining the resulting estimates with a Liouville-type result
for almost planar transition fronts, we establish the local
convergence of $u$ to planar fronts along its level sets
as $t\to+\infty$.
In the case of blocking, we exploit the monotonicity of $u$ in time
and the asymptotic behavior of $u_\infty$ at infinity.
We first introduce some notation.
Let $\alpha\in(0,\pi/2)$ and let $u(t,x)$ be as in Theorem \ref{wellposedness}.
Denote
$$
N_2:=\sup\limits_{z\in\Bbb{R}}\left|\frac{\phi''(z)}{\phi(z)}\right|\quad\text{and}\quad\vartheta(t)=\frac{2(\ln (t+1))^{3 / 2}}{3},\quad t\in[0,+\infty).
$$
Let
$$
\beta^*=\min\left\{\frac{1}{2},-\frac{f'(1)}{10N_1},-\frac{f'(1)}{10N_2}\right\}.
$$
Recall that $L>0$ is defined in \eqref{def of h} and $N_1=\sup\nolimits_{z\in\Bbb{R}}\left|\phi'(z)/\phi(z)\right|$.
\begin{lemma}\label{lem:funnel51}
For each $\beta\in(0,\beta^*]$, there exist $\tau>0$, $\tau_1<0$,
$z_1\in\mathbb R$ and $\delta,\mu>0$ such that
\[
 u(t,x)\leq\phi(\xi^+(t,x))
 +\delta\phi^\beta(\xi^+(t,x))
 \big(e^{-\mu(|x|-L)}+e^{-\delta\vartheta(t-\tau_1)}\big)
\]
for all $t\geq\tau_1$ and $x\in\overline{\Omega^+}$ with $|x|\geq L$, where
\[
 \xi^+(t,x)=|x|-c(t-\tau_1+\tau)+\frac{N-1}{c}\ln(t-\tau_1+\tau)+z_1.
\]
\end{lemma}

\begin{proof}
\textit{Step 1. Choice of parameters.}
By~\eqref{planart-f} and \eqref{expas}, we have $0<N_1,N_2<+\infty$.
Moreover,
\begin{equation}\label{eq:funnel501}
 0\leq\vartheta(t)\leq t,\quad
 0\leq\vartheta'(t)=\frac{\sqrt{\ln(t+1)}}{t+1}<1,\quad t\geq0.
\end{equation}
Since $\vartheta(t)/\ln(t+1)\to+\infty$ as $t\to+\infty$,
we have $e^{-a\vartheta}\in L^1(0,+\infty)$ for all $a>0$.
Fix $\beta\in(0,\beta^*]$. By~\eqref{pilambda}, we have
$\Pi(-\beta c)=-\beta(1-\beta)c^2<0$.
With $\lambda_1$ as in \eqref{expas}, choose $\mu$ and then $\delta$ such that
\begin{gather}
 0<\mu<\min\left\{\frac{1}{2},\sqrt{\frac{-f'(1)}{10}},
          \sqrt{-\frac{\Pi(-\beta c)}{8}},-\frac{\Pi(-\beta c)}{24c}\right\},
          \label{eq:funnel502}\\
 0<\delta<\min\left\{\frac{\theta}{4},\frac{\mu c}{2},\frac{\lambda_1}{2},
          \frac{c}{2},-\frac{\Pi(-\beta c)}{8},-\frac{f'(1)}{10},\mu^2\right\},
          \label{eq:funnel503}\\
 f'(v)\leq\frac{f'(1)}{2},\quad v\in[1-4\delta,1].
          \label{eq:funnel504}
\end{gather}
Choose $\tau_0\geq1$ and $\eta>0$ such that
\begin{gather}
 \frac{N-1}{c}\ln t\leq\frac{ct}{2},\quad t\geq\tau_0,\label{eq:funnel505}\\
 e^{\frac{-\lambda_1\eta}{2}}\leq\frac{L}{c\tau_0}.\label{eq:funnel506}
\end{gather}
By~\eqref{planart-f}, we have $\phi(s)=\theta e^{-cs}$ for $s\geq0$. In particular,
\begin{align*}
 \beta^2\left(\frac{\phi'(s)}{\phi(s)}\right)^2
 +c\beta\frac{\phi'(s)}{\phi(s)}
 &\longrightarrow\Pi(-\beta c)\quad\text{as }s\to+\infty,\\
 \beta\left(\frac{\phi'(s)}{\phi(s)}\right)^2
 -\beta\frac{\phi''(s)}{\phi(s)}
 &\longrightarrow0\quad\text{as }s\to+\infty.
\end{align*}
Therefore, there exists $C>0$ large enough such that
\begin{align}
 \phi(-s)\geq1-\delta\theta,\quad \phi(s)\leq\delta\theta
 &\quad\text{for all }s\geq C,\label{eq:funnel507}\\
 -\frac{3c}{2}\leq\frac{\phi'(s)}{\phi(s)}\leq-\frac{c}{2}
 &\quad\text{for all }s\geq C,\label{eq:funnel508}\\
 \beta^2\left(\frac{\phi'(s)}{\phi(s)}\right)^2+c\beta\frac{\phi'(s)}{\phi(s)}
 \leq\frac{\Pi(-\beta c)}{2}
 &\quad\text{for all }s\geq C,\label{eq:funnel509}\\
 \beta\left(\frac{\phi'(s)}{\phi(s)}\right)^2-\beta\frac{\phi''(s)}{\phi(s)}
 \geq\frac{\Pi(-\beta c)}{8}
 &\quad\text{for all }s\geq C.\label{eq:funnel510}
\end{align}
After increasing $C$ further if necessary, we obtain from \eqref{planart-f} and \eqref{expas} that
\begin{equation}\label{eq:funnel511}
 \min\left\{\frac{N-1}{c\tau_0}\frac{\phi'(s)}{\phi(s)},
 -\left(\frac{\phi'(s)}{\phi(s)}\right)^2,
 -\frac{\phi''(s)}{\phi(s)},\frac{\phi'(s)}{\phi(s)}\right\}
 >\frac{f'(1)}{10},\quad s\leq-C.
\end{equation}
Let $\kappa_3=\min_{[-C,C]}(-\phi')>0$. Then
\begin{equation}\label{eq:funnel512}
 \phi'(s)\leq-\kappa_3,\quad |s|\leq C.
\end{equation}
Let $L_1=\max_{[0,1]}|f'|$ and choose $\sigma>0$ such that
\begin{equation}\label{eq:funnel513}
 \kappa_3\sigma\geq L_1+N_2+2\mu N_1+\mu^2.
\end{equation}
By~\eqref{eq:funnel501}, \eqref{eq:funnel503} and
$\max_{y\geq0}\sqrt{y}\,e^{-y}=1/\sqrt{2e}$, we have
\begin{equation}\label{eq:funnel514}
 0\leq\delta\vartheta'(s)\leq\frac{\delta}{\sqrt{2e}}
 <\frac{\mu^2}{2},\quad s\geq0.
\end{equation}
Set
\begin{equation}\label{eq:funnel515}
 \omega=\sigma\delta\int_0^\infty
 \big(e^{-\delta\vartheta(s)}+e^{-\delta s}\big)\,ds<+\infty.
\end{equation}
For the next lemma, choose $\widehat C>0$ such that
\begin{equation}\label{eq:funnel516}
 \theta^{1-\beta} e^{2\beta c(1+\omega)-c(1-\beta)(C+\widehat C)}
 \leq\delta.
\end{equation}
With $D_4,D_2,C_1$ as in \eqref{expas}, set
\[
 D_-=\frac{D_4}{\phi^\beta(-C+2(1+\omega))},\quad
 D_+=\frac{D_2}{C_1^\beta}.
\]
By~\eqref{eq:funnel503}, we have $2\delta<\min\{\lambda_1,c\}$.
Choose $M_1,M_2\geq C$ such that, for all $s\geq0$,
\begin{equation}\label{eq:funnel517}
 \max\left\{\frac{(N-1)D_-}{c\tau_0}e^{-\lambda_1(M_1+\vartheta(s))/2},
 \frac{(N-1)D_+}{L}e^{-c(M_2+\widehat C+\vartheta(s))/2}\right\}
 \leq\delta^2e^{-\delta\vartheta(s)}.
\end{equation}
After multiplication by $e^{\delta\vartheta(s)}$, both terms are maximal at $s=0$. Set
\begin{equation}\label{eq:funnel518}
 \begin{gathered}
 M=\max\{M_1+1+\omega+\eta+\widehat C,\ M_2+3(1+\omega)+\widehat C\},\\
 B=2C+\widehat C+2(1+\omega).
 \end{gathered}
\end{equation}
For $\tau\geq\tau_0$, $s\geq0$ and $x\in\overline{\Omega^+}$ with $r=|x|\geq L$, set
\[
 A(s,x)=\frac{N-1}{r}-\frac{N-1}{c(s+\tau)},\quad
 \zeta(s,x)=r-c(s+\tau)+\frac{N-1}{c}\ln(s+\tau)-L-B+C,
\]
\begin{equation}\label{eq:funnel519}
 \Lambda(s)=\sup_{\substack{x\in\overline{\Omega^+},\,|x|\geq L\\
                   |\zeta(s,x)|\leq M+\vartheta(s)}}|A(s,x)|.
\end{equation}
By~\eqref{eq:funnel505} and \eqref{eq:funnel518}, we have $\zeta(s,Le_1)<0$.
The radii in \eqref{eq:funnel519} thus form a nonempty compact interval
with continuous endpoints. Hence $\Lambda$ is continuous.
For these radii and $y=s+\tau$, we have
\[
 |r-cy|\leq L+B-C+M+\frac{N-1}{c}\ln y+\vartheta(s)
 \leq K_0\big(1+(\ln y)^{3/2}\big).
\]
Thus $2r\geq cy$ for large $\tau$, uniformly in $s\geq0$, and
\[
 |A(s,x)|=\frac{(N-1)|r-cy|}{rcy}\leq K\frac{1+(\ln y)^{3/2}}{y^2},
\]
where $K$ is independent of $\tau$. Consequently,
\[
 0\leq\int_0^\infty\Lambda(s)\,ds
 \leq K\int_\tau^\infty\frac{1+(\ln y)^{3/2}}{y^2}\,dy
 \longrightarrow0\quad\text{as }\tau\to+\infty.
\]
Fix $\tau\geq\max\{\tau_0,L/c\}$ such that
\begin{equation}\label{eq:funnel520}
 \int_0^\infty\Lambda(s)\,ds<1,\quad
 \frac{3(N-1)}{2\tau}<-\frac{\Pi(-\beta c)}{8}.
\end{equation}
For $s\geq0$, set
\begin{equation}\label{eq:funnel521}
 \rho(s)=\int_0^s\left[\Lambda(y)+\sigma\delta
 \big(e^{-\delta\vartheta(y)}+e^{-\delta y}\big)\right]\,dy.
\end{equation}
By~\eqref{eq:funnel515} and \eqref{eq:funnel520}--\eqref{eq:funnel521}, we have
\begin{gather}
 \rho'(s)=\Lambda(s)+\sigma\delta
 \big(e^{-\delta\vartheta(s)}+e^{-\delta s}\big)>0,\label{eq:funnel522}\\
 0\leq\rho(s)<\rho_\infty:=\rho(+\infty)
 =\int_0^\infty\Lambda(y)\,dy+\omega<1+\omega.\label{eq:funnel523}
\end{gather}
From \eqref{eq:funnel518}, we obtain
\begin{equation}\label{eq:funnel524}
M\geq\max\{M_1+\rho_\infty+\eta+\widehat C,\ M_2+3\rho_\infty+\widehat C\},\quad
B\geq2C+\widehat C+2\rho_\infty.
\end{equation}
By~\eqref{eq:funnel506}, \eqref{eq:funnel517}, \eqref{eq:funnel524} and $c\tau\geq L$, we obtain
\begin{equation}\label{eq:funnel525}
 \max\left\{
 \frac{(N-1)D_-}{L}e^{-\lambda_1(M+\vartheta(s)-\widehat C-\rho_\infty)/2},
 \frac{(N-1)D_+}{c\tau}e^{-c(M+\vartheta(s)-\rho_\infty)/2}
 \right\}\leq\delta^2e^{-\delta\vartheta(s)}.
\end{equation}

\textit{Step 2. Initial and boundary conditions.}
By~\eqref{past condition}, we have
\[
 \varepsilon(t):=\sup_{x\in\overline\Omega}|u(t,x)-\phi(x_1-ct)|
 \longrightarrow0\quad\text{as }t\to-\infty.
\]
Choose $\tau_1<0$ such that
$\phi(-c\tau_1)+\sup_{t\leq\tau_1}\varepsilon(t)\leq\theta$.
Let $V(t,x)=\phi(x_1-c(t-\tau_1))$.
For $t\leq\tau_1$ and $x\in\overline\Omega$ with $x_1\geq c(t-\tau_1)$, we have
\[
 u(t,x)\leq\phi(-c\tau_1)+\varepsilon(t)\leq\theta,\quad V(t,x)\leq\theta.
\]
Both solve the heat equation, with $u\leq V=\theta$ on $x_1=c(t-\tau_1)$
and $\partial_\nu V=\phi'\nu_1\geq 0$ on
$\partial\Omega\cap\{x_1>c(t-\tau_1)\}$ by
\eqref{def of Omega}--\eqref{def of h}. For $T<\tau_1$, we have
\[
 u(T,x)\leq\phi(x_1-cT)+\varepsilon(T)\leq V(T,x)+\varepsilon(T).
\]
It then follows from the comparison principle that $u\leq V+\varepsilon(T)$ for $T\leq t\leq\tau_1$. Letting $T\to-\infty$ gives $u\leq V$.

For $t\leq\tau_1$ and $x\in\overline{\Omega^+}$ with $r=|x|\geq L$,
let $W(t,x)=\phi(r-L-c(t-\tau_1))$. Since $W\leq\theta$ and $x\cdot\nu=0$ on
$\partial\Omega^+\cap\{|x|>L\}$, we have
\[
 W_t-\Delta W=-\frac{N-1}{r}\phi'(r-L-c(t-\tau_1))\geq0,\quad
 \partial_\nu W=0\quad\text{on }\partial\Omega^+\cap\{|x|>L\}.
\]
Since $u\leq V\leq W$ on $r=L$ and $u\leq V\leq\phi(-c(T-\tau_1))$ at $t=T$,
we have $u\leq W+\phi(-c(T-\tau_1))$ on $[T,\tau_1]$ by the comparison principle.
Letting $T\to-\infty$, we obtain
\begin{equation}\label{eq:funnel526}
 u(t,x)\leq\phi(r-L-c(t-\tau_1))\leq\phi(r-L),\quad
 t\leq\tau_1,\quad x\in\overline{\Omega^+},\quad r\geq L.
\end{equation}
For fixed $T$, set
$\psi(t,x)=e^{(2N+1)(t-T)}(1+|x-Le_1|^2)$.
By \eqref{def of Omega}--\eqref{def of h}, we have
\begin{gather*}
\psi_t-\Delta\psi
=e^{(2N+1)(t-T)}\big(1+(2N+1)|x-Le_1|^2\big)>0,\\[4pt]
\partial_\nu\psi
=2e^{(2N+1)(t-T)}
\frac{h(x_1)+(L-x_1)h'(x_1)}
{\sqrt{1+h'(x_1)^2}}\geq0
\quad\text{on }\partial\Omega.
\end{gather*}
Both comparisons follow by adding $\varepsilon\psi$ to each
supersolution, truncating the domains at $|x|=\ell$ and letting
first $\ell\to+\infty$ and then $\varepsilon\to0^+$.
For $t\geq\tau_1$ and $x\in\overline{\Omega^+}$ with $r\geq L$, set
$s=t-\tau_1$, $\bar\xi(t,x)=\zeta(s,x)-\rho(s)$ and
\[
 E=\delta\phi^\beta(\bar\xi)e^{-\delta\vartheta(s)},\quad
 F=\delta\phi^\beta(\bar\xi)e^{-\mu(r-L)},\quad
 \bar u=\min\{\phi(\bar\xi)+E+F,1\}.
\]
At $s=0$, \eqref{eq:funnel505} gives $\bar\xi\leq r-L$, hence
$\bar u\geq u$ by \eqref{eq:funnel526}. On $r=L$, we have
$\bar\xi\leq-B+C\leq-C$. By~\eqref{eq:funnel507} and $\phi(0)=\theta$, we get
\[
 \phi(\bar\xi)+F\geq1-\delta\theta+\delta\theta^\beta\geq1.
\]
Thus $\bar u=1$ on $r=L$ and $\partial_\nu\bar u=0$
on $\partial\Omega^+\cap\{|x|>L\}$.

\textit{Step 3. Supersolution inequality.}
Let $g(z)=-\phi'(z)/\phi(z)$. By~\eqref{planart-f}, we have
\[
 Q(z):=-\frac{(\phi^\beta)''(z)+c(\phi^\beta)'(z)}{\phi^\beta(z)}
 =\beta\frac{f(\phi(z))}{\phi(z)}+\beta(1-\beta)g(z)^2\geq0.
\]
By~\eqref{eq:funnel508}--\eqref{eq:funnel510}, we obtain
\[
 0<g(z)\leq\frac{3c}{2},\quad
 Q(z)\geq-\frac{\Pi(-\beta c)}{2}+\frac{\Pi(-\beta c)}{8}
 =-\frac{3}{8}\Pi(-\beta c),\quad z\geq C.
\]
Since $\bar\xi_t-\Delta\bar\xi=-c-\rho'-A$ and $\nabla\bar\xi=x/r$, we have
\begin{gather*}
 (\partial_t-\Delta)\phi^\beta(\bar\xi)
 =\big[Q(\bar\xi)+\beta g(\bar\xi)(\rho'+A)\big]\phi^\beta(\bar\xi),\\
 \Delta e^{-\mu(r-L)}
 =\left(\mu^2-\frac{\mu(N-1)}{r}\right)e^{-\mu(r-L)},\\
 2\nabla\phi^\beta(\bar\xi)\cdot\nabla e^{-\mu(r-L)}
 =2\mu\beta g(\bar\xi)\phi^\beta(\bar\xi)e^{-\mu(r-L)}.
\end{gather*}
On $\{\bar u<1\}$, we obtain
\begin{equation}\label{eq:funnel527}
 \begin{aligned}
 \mathcal L\bar u:&=\bar u_t-\Delta\bar u-f(\bar u)\\
 &=f(\phi(\bar\xi))-f(\bar u)-\phi'(\bar\xi)(\rho'+A)
 +\big[Q(\bar\xi)+\beta g(\bar\xi)(\rho'+A)\big](E+F)-\delta\vartheta'(s)E\\
 &\quad+\left(\frac{\mu(N-1)}{r}-\mu^2-2\mu\beta g(\bar\xi)\right)F.
 \end{aligned}
\end{equation}

\textit{Case 1. $\zeta(s,x)>M+\vartheta(s)$.}
By~\eqref{eq:funnel523}--\eqref{eq:funnel524}, we have
\begin{equation}\label{eq:funnel528}
 \bar\xi>M+\vartheta(s)-\rho_\infty\geq C.
\end{equation}
By~\eqref{eq:funnel503} and \eqref{eq:funnel507}, we have
$\phi(\bar\xi)\leq\bar u\leq\delta\theta+2\delta<\theta$. Hence
\begin{equation}\label{eq:funnel529}
 f(\phi(\bar\xi))=f(\bar u)=0.
\end{equation}
By~\eqref{expas} and $2\beta\leq1$, one has
\begin{equation}\label{eq:funnel530}
 \frac{-\phi'(\bar\xi)}{\phi^\beta(\bar\xi)}
 \leq D_+e^{-c(1-\beta)\bar\xi}
 \leq D_+e^{-c(M+\vartheta(s)-\rho_\infty)/2}.
\end{equation}
For all $s\geq0$ and $r\geq L$, we have
\begin{gather}
 A(s,x)\geq-\frac{N-1}{c(s+\tau)}\geq-\frac{N-1}{c\tau},
 \label{eq:funnel531}\\
 A(s,x)\geq-\frac{N-1}{c\tau_0}.\label{eq:funnel532}
\end{gather}
By~\eqref{eq:funnel525} and \eqref{eq:funnel530}--\eqref{eq:funnel531}, we obtain
\begin{equation}\label{eq:funnel533}
 -\phi'(\bar\xi)A\geq
 -\frac{(N-1)D_+}{c\tau}e^{-c(M+\vartheta(s)-\rho_\infty)/2}
 \phi^\beta(\bar\xi)\geq-\delta E.
\end{equation}
Since $\rho'>0$, we obtain from \eqref{eq:funnel508}, \eqref{eq:funnel520}
and \eqref{eq:funnel531} that
\begin{gather}
 \beta g(\bar\xi)(\rho'+A)E\geq-\frac{3\beta(N-1)}{2\tau}E
 \geq\frac{\Pi(-\beta c)}{8}E,\label{eq:funnel534}\\
 \beta g(\bar\xi)(\rho'+A)F\geq-\frac{3\beta(N-1)}{2\tau}F
 \geq\frac{\Pi(-\beta c)}{8}F.\label{eq:funnel535}
\end{gather}
By~\eqref{eq:funnel502}--\eqref{eq:funnel503} and $2\beta\leq1$, we have
\begin{equation}\label{eq:funnel536}
 2\delta<-\frac{\Pi(-\beta c)}{4},\quad
 \mu^2+3\mu\beta c<-\frac{1+\beta}{8}\Pi(-\beta c)
 <-\frac{\Pi(-\beta c)}{4}.
\end{equation}
Substituting these bounds into \eqref{eq:funnel527}, we obtain
\[
 \mathcal L\bar u\geq-\frac{\Pi(-\beta c)}{4}(E+F)
 -2\delta E-(\mu^2+3\mu\beta c)F\geq0.
\]

\textit{Case 2. $\zeta(s,x)<-M-\vartheta(s)$.}
By~\eqref{eq:funnel518} and $\rho\geq0$, we have
\begin{equation}\label{eq:funnel537}
 \bar\xi\leq\zeta(s,x)<-M_1-\vartheta(s)\leq-C.
\end{equation}
Since $1-4\delta\leq\phi(\bar\xi)\leq\bar u<1$ by \eqref{eq:funnel507},
we obtain from \eqref{eq:funnel504} that
\begin{equation}\label{eq:funnel538}
 f(\phi(\bar\xi))-f(\bar u)\geq-\frac{f'(1)}{2}(E+F).
\end{equation}
Since $\phi(\bar\xi)\geq\phi(-C+2(1+\omega))$, it follows from
\eqref{expas}, \eqref{eq:funnel517} and \eqref{eq:funnel532} that
\begin{equation}\label{eq:funnel539}
 -\phi'(\bar\xi)A\geq-\frac{(N-1)D_-}{c\tau_0}
 e^{-\lambda_1(M_1+\vartheta(s))/2}\phi^\beta(\bar\xi)\geq-\delta E.
\end{equation}
By~\eqref{eq:funnel511} and \eqref{eq:funnel532}, we have
\[
 \beta g(\bar\xi)(\rho'+A)\geq-\frac{\beta(N-1)}{c\tau_0}g(\bar\xi)
 \geq\frac{f'(1)}{10}.
\]
By~\eqref{eq:funnel502}--\eqref{eq:funnel503} and $\beta\leq\beta^*$, one has
\[
 \max\{2\delta,\mu^2+2\mu\beta N_1\}\leq-\frac{f'(1)}{5}.
\]
Using these estimates and $Q\geq0$ in \eqref{eq:funnel527}, we obtain
\[
 \mathcal L\bar u\geq-\frac{2f'(1)}{5}(E+F)
 -2\delta E-(\mu^2+2\mu\beta N_1)F
 \geq-\frac{f'(1)}{5}(E+F)\geq0.
\]

\textit{Case 3. $|\zeta(s,x)|\leq M+\vartheta(s)$.}
By~\eqref{eq:funnel519} and \eqref{eq:funnel522}, we have
\begin{equation}\label{eq:funnel540}
 \rho'+A\geq\sigma\delta\big(e^{-\delta\vartheta(s)}+e^{-\delta s}\big)>0.
\end{equation}

\textit{Subcase 3.1. $|\bar\xi|\leq C$.}
By~\eqref{eq:funnel512}, we have $-\phi'(\bar\xi)\geq\kappa_3$.
Moreover, \eqref{eq:funnel505}, \eqref{eq:funnel518} and the definition of $L_1$ give
\begin{gather}
 r-L\geq\frac{c}{2}(s+\tau)+B-2C+\rho(s)\geq\frac{cs}{2},
 \label{eq:funnel541}\\
 f(\phi(\bar\xi))-f(\bar u)\geq-L_1(E+F).\label{eq:funnel542}
\end{gather}
Thus $E\leq\delta e^{-\delta\vartheta(s)}$ and
$F\leq\delta e^{-\mu cs/2}\leq\delta e^{-\delta s}$ by \eqref{eq:funnel503}.
By~\eqref{eq:funnel513}--\eqref{eq:funnel514} and \eqref{eq:funnel540}--\eqref{eq:funnel542}, we obtain
\[
 \mathcal L\bar u\geq\kappa_3\sigma\delta
 \big(e^{-\delta\vartheta(s)}+e^{-\delta s}\big)
 -\left(L_1+\frac{\mu^2}{2}\right)E-(L_1+\mu^2+2\mu\beta N_1)F\geq0.
\]

\textit{Subcase 3.2. $\bar\xi\geq C$.}
The argument for \eqref{eq:funnel529} still applies. By~\eqref{eq:funnel536} and \eqref{eq:funnel540}, we get
\[
 \mathcal L\bar u\geq-\frac{3}{8}\Pi(-\beta c)(E+F)
 -\delta E-(\mu^2+3\mu\beta c)F\geq0.
\]

\textit{Subcase 3.3. $\bar\xi\leq-C$.}
As in Case~2, we have \eqref{eq:funnel538}. By~\eqref{eq:funnel540} and $Q\geq0$, we obtain
\[
 \mathcal L\bar u\geq-\frac{f'(1)}{2}(E+F)
 -\delta E-(\mu^2+2\mu\beta N_1)F\geq0.
\]

Thus $\mathcal L\bar u\geq0$ on $\{\bar u<1\}$. Since $u\leq1$, we have
\[
 (\partial_t-\Delta)(u-\bar u)\leq f(u)-f(\bar u)
 \leq L_1(u-\bar u)\quad\text{on }\{u>\bar u\}.
\]
Applying the comparison principle as in Step~2, with
$2N+1+L_1$ in place of $2N+1$, we obtain
\[
 u(t,x)\leq\bar u(t,x)\leq\phi(\bar\xi)+\delta\phi^\beta(\bar\xi)
 \big(e^{-\mu(r-L)}+e^{-\delta\vartheta(s)}\big)
\]
for all $t\geq\tau_1$ and $x\in\overline{\Omega^+}$ with $r\geq L$.
Set $z_1=-L-B+C-\rho_\infty$. By~\eqref{eq:funnel523}, we have
\[
 \bar\xi(t,x)-\xi^+(t,x)=\rho_\infty-\rho(t-\tau_1)\geq0.
\]
Since $\phi$ and $\phi^\beta$ are decreasing, we obtain the desired bound.
This completes the proof.
\end{proof}

\begin{lemma}\label{lem:funnel52}
Assume that $u$ propagates completely in the sense of \eqref{def compro}.
Fix $\beta\in(0,\beta^*]$ and take $\tau,\delta,\mu$ as in Lemma~\ref{lem:funnel51}.
Then there exist $\tau_2>0$ and $z_2,z_3\in\mathbb R$ such that
\[
 u(t,x)\geq\phi(\xi^-(t,x))-\delta\phi^\beta(\xi^-_1(t,x))
 \big(e^{-\mu(|x|-L)}+e^{-\delta\vartheta(t-\tau_2)}\big)
\]
for all $t\geq\tau_2$ and $x\in\overline{\Omega^+}$ with $|x|\geq L$, where
\[
 \xi^-(t,x)=|x|-c(t-\tau_2+\tau)+\frac{N-1}{c}\ln(t-\tau_2+\tau)+z_2,
 \quad \xi^-_1(t,x)=\xi^-(t,x)+z_3-z_2.
\]
\end{lemma}

\begin{proof}
\textit{Step 1. Construction of the subsolution.}
We use the notation and parameters of Lemma~\ref{lem:funnel51}.
Set
\[
 r=|x|,\quad \ell_0=L+B+c\tau-\frac{N-1}{c}\ln\tau.
\]
By~\eqref{eq:funnel505}, $\ell_0>L$. By~\eqref{def compro}, there exists $\tau_2>0$ such that
\begin{equation}\label{eq:funnel543}
 u(t,x)\geq1-\delta\phi^\beta(B-C),\quad
 t\geq\tau_2,\quad x\in\overline{\Omega^+},\quad L\leq r\leq\ell_0.
\end{equation}
Here $B-C=C+\widehat C+2(1+\omega)$ by \eqref{eq:funnel518}.
For $s=t-\tau_2\geq0$ and $x\in\overline{\Omega^+}$ with $r\geq L$, set
\begin{gather*}
 \widetilde\xi=\zeta(s,x)+\widehat C+\rho(s),\quad
 \underline\xi=\zeta(s,x)+\widehat C+2(1+\omega)-\rho(s),\\
 E=\delta\phi^\beta(\underline\xi)e^{-\delta\vartheta(s)},\quad
 F=\delta\phi^\beta(\underline\xi)e^{-\mu(r-L)},\quad
 \underline u=\max\{\phi(\widetilde\xi)-E-F,0\}.
\end{gather*}

\textit{Step 2. Initial and boundary conditions.}
At $s=0$, $\underline\xi=\widetilde\xi+2(1+\omega)=r-\ell_0+B-C$ and
$E=\delta\phi^\beta(\underline\xi)$. By~\eqref{eq:funnel543}, we know
\[
 \underline u(\tau_2,x)\leq1-\delta\phi^\beta(B-C)\leq u(\tau_2,x),
 \quad L\leq r\leq\ell_0.
\]
For $r\geq\ell_0$, $\widetilde\xi\geq C+\widehat C>0$ at $s=0$.
By~\eqref{planart-f} and \eqref{eq:funnel516}, we have
\[
 \frac{\phi(\widetilde\xi)}{\phi^\beta(\underline\xi)}
 =\theta^{1-\beta}e^{2\beta c(1+\omega)-c(1-\beta)\widetilde\xi}
 \leq\delta,\quad \underline u(\tau_2,x)=0\leq u(\tau_2,x).
\]
On $r=L$, \eqref{eq:funnel505} and \eqref{eq:funnel518} give
\[
 \underline\xi=-c(s+\tau)+\frac{N-1}{c}\ln(s+\tau)-C-\rho(s)\leq-C.
\]
Since $\phi(\underline\xi)\geq\theta\geq\phi(B-C)$, it follows from \eqref{eq:funnel543} that
\[
 \underline u(t,x)\leq1-\delta\theta^\beta\leq u(t,x)\quad\text{on }r=L.
\]
By~\eqref{def of Omega}--\eqref{def of h}, one has
\[
 \partial_\nu r=\frac{x\cdot\nu}{r}=0,\qquad
 \partial_\nu\underline u=0\quad\text{on }\partial\Omega^+\cap\{|x|>L\}.
\]

\textit{Step 3. Subsolution inequality.}
Since
\[
 (\partial_t-\Delta)\widetilde\xi=-c+\rho'-A,\quad
 (\partial_t-\Delta)\underline\xi=-c-\rho'-A,\quad
 \nabla\widetilde\xi=\nabla\underline\xi=\frac{x}{r},
\]
we obtain, as in \eqref{eq:funnel527}, on $\{\underline u>0\}$,
\begin{equation}\label{eq:funnel544}
\begin{aligned}
\mathcal L\underline u
:&=\underline u_t-\Delta\underline u-f(\underline u)\\
&=f(\phi(\widetilde\xi))-f(\underline u)
  +\phi'(\widetilde\xi)(\rho'-A)
  -\big[Q(\underline\xi)+\beta g(\underline\xi)(\rho'+A)\big](E+F)\\
&\quad +\delta\vartheta'(s)E
  +\left(\mu^2+2\mu\beta g(\underline\xi)
  -\frac{\mu(N-1)}{r}\right)F.
\end{aligned}
\end{equation}

\textit{Case 1. $\zeta(s,x)>M+\vartheta(s)$.}
By~\eqref{eq:funnel518} and \eqref{eq:funnel523}, we have
\begin{gather}
 0<\underline\xi-\widetilde\xi=2(1+\omega-\rho(s))\leq2(1+\omega),
 \label{eq:funnel545}\\
 \underline\xi>\widetilde\xi>M+\vartheta(s)+\widehat C+\rho(s)\geq C.
 \label{eq:funnel546}
\end{gather}
Since $0\leq\underline u\leq\phi(\widetilde\xi)\leq\theta$ and $r\geq L$, one has
\begin{gather}
 f(\phi(\widetilde\xi))=f(\underline u)=0,\label{eq:funnel547}\\
 A(s,x)\leq\frac{N-1}{r}\leq\frac{N-1}{L}.\label{eq:funnel548}
\end{gather}
From \eqref{eq:funnel545}--\eqref{eq:funnel546} and $M\geq C$,
we obtain
\begin{equation}\label{eq:funnel549}
\widetilde\xi-\beta\underline\xi
\geq(1-\beta)(C+\widehat C+\vartheta(s))-2\beta(1+\omega).
\end{equation}
Since $c(1-\beta)\geq c/2>\delta$ by \eqref{eq:funnel503},
we deduce from \eqref{planart-f}, \eqref{eq:funnel516}
and \eqref{eq:funnel549} that
\begin{equation}\label{eq:funnel550}
\frac{\phi(\widetilde\xi)}{\phi^\beta(\underline\xi)}
=\theta^{1-\beta}e^{-c(\widetilde\xi-\beta\underline\xi)}
\leq\delta e^{-c(1-\beta)\vartheta(s)}
\leq\delta e^{-\delta\vartheta(s)}.
\end{equation}
Consequently, we have
\begin{equation}\label{eq:funnel551}
\phi(\widetilde\xi)\leq E,\quad
\underline u=\max\{\phi(\widetilde\xi)-E-F,0\}=0.
\end{equation}
In the remaining two cases, it suffices to consider
the region where $\underline u>0$.

\textit{Case 2. $\zeta(s,x)<-M-\vartheta(s)$.}
By~\eqref{eq:funnel518} and \eqref{eq:funnel523}, there hold
\begin{gather}
 \widetilde\xi\leq-M-\vartheta(s)+\widehat C+\rho_\infty\leq-C,
 \label{eq:funnel552}\\
 \underline\xi\leq-M-\vartheta(s)+\widehat C+2(1+\omega)
 \leq-C-(1+\omega)-\vartheta(s)\leq-C.
 \label{eq:funnel553}
\end{gather}
By~\eqref{eq:funnel507}, $1-4\delta\leq1-\delta\theta-2\delta
 \leq\underline u\leq\phi(\widetilde\xi)<1$. Hence \eqref{eq:funnel504} gives
\begin{equation}\label{eq:funnel554}
 f(\phi(\widetilde\xi))-f(\underline u)\leq\frac{f'(1)}{2}(E+F).
\end{equation}
By~\eqref{expas} and \eqref{eq:funnel552}--\eqref{eq:funnel553}, we have
\[
 \frac{-\phi'(\widetilde\xi)}{\phi^\beta(\underline\xi)}
 \leq\frac{D_4 e^{\lambda_1\widetilde\xi}}{\phi^\beta(-C+2(1+\omega))}
 \leq D_- e^{-\lambda_1(M+\vartheta(s)-\widehat C-\rho_\infty)/2}.
\]
By virtue of~\eqref{eq:funnel525} and \eqref{eq:funnel548}, we get
\begin{equation}\label{eq:funnel555}
 -A\phi'(\widetilde\xi)\leq\frac{(N-1)D_-}{L}
 e^{-\lambda_1(M+\vartheta(s)-\widehat C-\rho_\infty)/2}
 \phi^\beta(\underline\xi)\leq\delta E.
\end{equation}
From~\eqref{eq:funnel511}, \eqref{eq:funnel532} and \eqref{eq:funnel553}, one has
\[
 -\beta g(\underline\xi)(\rho'+A)
 \leq\frac{\beta(N-1)}{c\tau_0}g(\underline\xi)\leq-\frac{f'(1)}{10}.
\]
By~\eqref{eq:funnel502}--\eqref{eq:funnel503} and $\beta\leq\beta^*$, there holds
\[
 \max\{2\delta,\mu^2+2\mu\beta N_1\}\leq-\frac{f'(1)}{5}.
\]
Using $Q\geq0$, $\phi'(\widetilde\xi)\rho'\leq0$ and \eqref{eq:funnel554}--\eqref{eq:funnel555}
in \eqref{eq:funnel544}, we obtain
\[
 \mathcal L\underline u\leq\frac{2f'(1)}{5}(E+F)+2\delta E
 +(\mu^2+2\mu\beta N_1)F\leq\frac{f'(1)}{5}(E+F)\leq0.
\]

\textit{Case 3. $|\zeta(s,x)|\leq M+\vartheta(s)$.}
By virtue of~\eqref{eq:funnel519} and \eqref{eq:funnel522}, we have
\begin{gather}
 \rho'-A\geq\sigma\delta\big(e^{-\delta\vartheta(s)}+e^{-\delta s}\big)>0,
 \label{eq:funnel556}\\
 \rho'+A\geq\sigma\delta\big(e^{-\delta\vartheta(s)}+e^{-\delta s}\big)>0.
 \label{eq:funnel557}
\end{gather}

\textit{Subcase 3.1. $|\widetilde\xi|\leq C$.}
By~\eqref{eq:funnel512}, $-\phi'(\widetilde\xi)\geq\kappa_3$.
By~\eqref{eq:funnel505}, \eqref{eq:funnel524} and the definition of $L_1$,
\begin{gather}
 r-L\geq\frac{c}{2}(s+\tau)+B-2C-\widehat C-\rho_\infty\geq\frac{cs}{2},
 \label{eq:funnel558}\\
 f(\phi(\widetilde\xi))-f(\underline u)\leq L_1(E+F).
 \label{eq:funnel559}
\end{gather}
From~\eqref{eq:funnel503} and \eqref{eq:funnel558}, we know
\[
 E\leq\delta e^{-\delta\vartheta(s)},\quad F\leq\delta e^{-\mu cs/2}\leq\delta e^{-\delta s}.
\]
It follows from~\eqref{eq:funnel513} and \eqref{eq:funnel514} that
\[
 \max\{L_1+\delta\vartheta'(s),\,L_1+\mu^2+2\mu\beta N_1\}
 \leq L_1+\mu^2+2\mu N_1\leq\kappa_3\sigma.
\]
Using \eqref{eq:funnel556}--\eqref{eq:funnel559} in \eqref{eq:funnel544}, we obtain
\[
 \mathcal L\underline u\leq-\kappa_3\sigma\delta
 \big(e^{-\delta\vartheta(s)}+e^{-\delta s}\big)+\kappa_3\sigma(E+F)\leq0.
\]

\textit{Subcase 3.2. $\widetilde\xi>C$.}
Since $\underline\xi>\widetilde\xi>C$ and $0<\underline u\leq\phi(\widetilde\xi)\leq\theta$, we have
\[
 f(\phi(\widetilde\xi))=f(\underline u)=0,\quad
 g(\underline\xi)=c,\quad Q(\underline\xi)=-\Pi(-\beta c).
\]
By~\eqref{eq:funnel536}, \eqref{eq:funnel544} and \eqref{eq:funnel556}--\eqref{eq:funnel557}, one then has
\[
 \mathcal L\underline u\leq\Pi(-\beta c)(E+F)+\delta E+(\mu^2+2\mu\beta c)F\leq0.
\]

\textit{Subcase 3.3. $\widetilde\xi<-C$.}
By~\eqref{eq:funnel507}, $1-4\delta\leq\underline u\leq\phi(\widetilde\xi)<1$,
so \eqref{eq:funnel554} holds. By~\eqref{eq:funnel544}, \eqref{eq:funnel556}--\eqref{eq:funnel557},
$Q\geq0$ and $\beta g(\underline\xi)\leq\beta N_1\leq-f'(1)/10$, we know
\[
 \mathcal L\underline u\leq\frac{f'(1)}{2}(E+F)+\delta E+(\mu^2+2\mu\beta N_1)F\leq0.
\]

Since $\{\underline u>u\}\subset\{\underline u>0\}$, we have
\[
 (\partial_t-\Delta)(\underline u-u)\leq f(\underline u)-f(u)
 \leq L_1(\underline u-u)\quad\text{on }\{\underline u>u\}.
\]
Applying the comparison principle as in Step~3 of the proof of
Lemma~\ref{lem:funnel51}, we obtain
\[
 u(t,x)\geq\underline u(t,x),\quad t\geq\tau_2,\;
 x\in\overline{\Omega^+},\; r\geq L.
\]
Set $z_2=-L$ and $z_3=-L-C-\rho_\infty$. From~\eqref{eq:funnel518} and \eqref{eq:funnel523}, we have
\[
 \widetilde\xi-\xi^-=-C-2(1+\omega)+\rho(s)<0,\quad
 \underline\xi-\xi^-_1=\rho_\infty-\rho(s)>0.
\]
Since $\phi'<0$, we conclude that
\[
 u(t,x)\geq\underline u(t,x)\geq\phi(\widetilde\xi)-E-F
 \geq\phi(\xi^-)-\delta\phi^\beta(\xi^-_1)
 \big(e^{-\mu(r-L)}+e^{-\delta\vartheta(s)}\big).
\]
This completes the proof.
\end{proof}\\
\\
\noindent\textbf{Proof of Theorem \ref{transitionfront-thm}}.
\textit{Step 1. Transition front and global mean speed.}
Fix $t^*\in\mathbb R$.
Using \eqref{past condition} and Theorem~\ref{wellposedness}, we obtain
\[
 1\geq\inf_{t\geq t^*}u(t,x)\geq u(S,x)=\phi(x_1-cS)+o(1)
\]
uniformly in $x\in\overline\Omega$ as $S\to-\infty$.
Letting first $x_1\to-\infty$ and then $S\to-\infty$, we obtain
\begin{equation}\label{tf:560}
 u(t,x)\to1\quad\text{as }x_1\to-\infty,\quad\text{uniformly for }t\geq t^*.
\end{equation}
For each $A\geq L$, combining \eqref{tf:560} on $\{x_1<-b\}$
for sufficiently large $b>0$ with \eqref{def compro} on
the compact set $\mathcal C_A\cap\{x_1\geq-b\}$, we obtain
\[
 \inf_{x\in\mathcal C_A}u(t,x)\to1\quad\text{as }t\to+\infty.
\]
Fix $\beta\in(0,\beta^*]$ and take the parameters of Lemmas~\ref{lem:funnel51}
and~\ref{lem:funnel52}. With $r=|x|$, $a(t)$ as in \eqref{lse5} and
$b_i=c(\tau_i-\tau)+z_i$ for $i=1,2$, we have
\[
 \xi^+(t,x)=r-a(t)+b_1+O(t^{-1}),\quad
 \xi^-(t,x)=r-a(t)+b_2+O(t^{-1})
\]
uniformly in $x$ as $t\to+\infty$. Since $0<\phi^\beta\leq1$ and $\phi'$ is bounded, we obtain
\[
 \phi(r-a(t)+b_2)-\eta(t,r)\leq u(t,x)\leq\phi(r-a(t)+b_1)+\eta(t,r),
 \quad x\in\overline{\Omega^+},
\]
where $0\leq\eta(t,r)\to0$ as $\min\{t,r\}\to+\infty$.
For $\lambda\in(0,1)$, choose $a^*,\varepsilon>0$ such that
\[
 \phi(a^*+b_1)+\varepsilon<\lambda<\phi(-a^*+b_2)-\varepsilon.
\]
Taking $A\geq L$ with $\eta(t,r)<\varepsilon$ for $t,r\geq A$ and using the convergence on
$\mathcal C_A$, we deduce that
\[
 u(t,x)>\lambda\quad\text{on }\mathcal C_{a(t)-a^*},\quad
 u(t,x)<\lambda\quad\text{on }\overline{\Omega^+}\cap\{r\geq a(t)+a^*\}
\]
for all sufficiently large $t$. This proves \eqref{lse4}, namely
\begin{equation}\label{tf:561}
 \mathcal C_{a(t)-a^*}\subset\mathcal B_\lambda(t)\subset\mathcal C_{a(t)+a^*}.
\end{equation}
For fixed $T\geq\tau_1$ and $x\in\overline{\Omega^+}$ with $r\geq L$, it follows from $u_t>0$ and Lemma~\ref{lem:funnel51} that
\[
 0<\sup_{t\leq T}u(t,x)=u(T,x)\leq\phi(\xi^+(T,x))+2\delta\phi^\beta(\xi^+(T,x))
 \to0\quad\text{as }x_1\to+\infty.
\]
Let $\Gamma_t$ and $\Omega_t^\pm$ be given by \eqref{lse1}--\eqref{lse2}.
Each $\Gamma_t$ is a graph over $x'$ separating $\Omega_t^+$ and $\Omega_t^-$.
For $M>0$ and $x\in\Gamma_t$, we can choose $y^\pm\in\Omega_t^\pm$ with
$d_\Omega(y^\pm,\Gamma_t)\geq M$ and $d_\Omega(x,y^\pm)\leq C_M$.
Indeed, we take $y^\pm=(1\mp M/r)x$ if $t>t_0$ and $a(t)\geq L+M$.
Otherwise, we take $y^\pm$ on the axis, since the remaining interfaces have uniformly bounded
diameter for fixed $M$.
From \eqref{def of Omega}--\eqref{def of h}, we then have
\begin{gather*}
 d_\Omega(x,\Gamma_t)\leq(1+\tan\alpha)|x_1-ct|+h(ct_0),\quad t\leq t_0,\\
 d_\Omega(x,\Gamma_t)=|r-a(t)|,\quad t>t_0,\quad x\in\Omega^+,\quad r\geq L.
\end{gather*}
Fix $\varepsilon\in(0,1/2)$. Using \eqref{past condition} for
$t\leq-T$ and \eqref{tf:561} with $\lambda=1-\varepsilon$
and $\lambda=\varepsilon$ for $t\geq T$, we can choose
$T>t_0$ and $D>0$ such that
\[
 \inf_{\substack{x\in\Omega_t^+\\d_\Omega(x,\Gamma_t)\geq D}}
 u(t,x)\geq1-\varepsilon,\quad
 \sup_{\substack{x\in\Omega_t^-\\d_\Omega(x,\Gamma_t)\geq D}}
 u(t,x)\leq\varepsilon,\quad |t|\geq T.
\]
Since $d_\Omega(x,\Gamma_t)\leq|x'|+|x_1|+C_T$ for $|t|\leq T$,
we deduce from \eqref{tf:560} and
$\lim_{x_1\to+\infty}\sup_{t\leq T}u(t,x)=0$ that
the same estimates hold for $|t|\leq T$ after increasing
$D$ if necessary. Consequently, we obtain
\[
 \lim_{D\to+\infty}
 \inf_{\substack{t\in\mathbb R,\ x\in\Omega_t^+\\
 d_\Omega(x,\Gamma_t)\geq D}}u(t,x)=1,\quad
 \lim_{D\to+\infty}
 \sup_{\substack{t\in\mathbb R,\ x\in\Omega_t^-\\
 d_\Omega(x,\Gamma_t)\geq D}}u(t,x)=0.
\]
Hence $u$ is a transition front.

For $s<t$ with $t\leq t_0$ or $s>t_0$, we have
\[
 d_\Omega(\Gamma_s,\Gamma_t)=
 \begin{cases}
 c(t-s),& t\leq t_0,\\
 |a(t)-a(s)|,& s>t_0.
 \end{cases}
\]
For $s\leq t_0<t$, it follows from \eqref{lse1} that
$d_\Omega(\Gamma_s,\Gamma_t)\leq|a(t)-cs|$.
Since $0\leq|y|-cs\leq h(ct_0)$ for $y\in\Gamma_s$
when $0<s\leq t_0$, and every path joining $\Gamma_s$
and $\Gamma_t$ intersects $\Gamma_0$ when $s\leq0$, we obtain
\[
 d_\Omega(\Gamma_s,\Gamma_t)\geq
 \begin{cases}
 -cs+a(t)-R,& s\leq0,\\
 |a(t)-cs|-h(ct_0),& 0<s\leq t_0.
 \end{cases}
\]
Combining these estimates with \eqref{lse5}, we deduce that
\[
 \big|d_\Omega(\Gamma_s,\Gamma_t)-c(t-s)\big|
 \leq h(ct_0)+\frac{N-1}{c}
 \left(|\ln t_0|+\ln\left(1+\frac{t-s}{t_0}\right)\right)
\]
for all $s<t$. Consequently, we have
\[
 \gamma=\lim_{t-s\to+\infty}
 \frac{d_\Omega(\Gamma_s,\Gamma_t)}{t-s}=c.
\]

\textit{Step 2. Local convergence along level sets.}
Fix $\lambda\in(0,1)$ and let $t_n\to+\infty$ and $x_n=(x_{n,1},x_n')\in\overline\Omega$
satisfy $u(t_n,x_n)=\lambda$. Set $r_n=|x_n|$. From the strict bounds preceding \eqref{tf:561},
we have $|r_n-a(t_n)|<a^*$ and $x_{n,1}\geq r_n\cos\alpha\to+\infty$ for all large $n$.
From any subsequence we may extract a further subsequence such that
\[
 d_n:=d(x_n,\partial\Omega)\to d_0\in[0,+\infty],\quad
 r_n-a(t_n)\to\ell\in\mathbb R,\quad e_n:=x_n/r_n\to e\in\mathbb S^{N-1}.
\]
Set $\Omega_n=\Omega-x_n$, $u_n(t,x)=u(t+t_n,x+x_n)$ and
$\mathcal D_i=\ell+b_i$ for $i=1,2$. For $m>0$, denote
\[
 K_m=[-m,m]\times\overline{B_m(0)},\quad K_{m,n}=K_m\cap(\mathbb R\times\overline{\Omega_n}).
\]
Since $|x+x_n|=r_n+x\cdot e+o(1)$ and $a(t+t_n)=a(t_n)+ct+o(1)$ locally uniformly,
we deduce from Step~1 that
\begin{equation}\label{tf:562}
 \phi(x\cdot e-ct+\mathcal D_2)-o(1)\leq u_n(t,x)\leq\phi(x\cdot e-ct+\mathcal D_1)+o(1)
\end{equation}
uniformly on $K_{m,n}$ as $n\to+\infty$ for each fixed $m>0$.
If $d_0=+\infty$, set $H=\mathbb R^N$ and let $\Psi_n$ be the identity map.
If $d_0<+\infty$, the nearest boundary points lie on $\{|x'|=x_1\tan\alpha\}$ for all large $n$.
Computing the distance in the $(x_1,|x'|)$-plane and using $d_n/r_n\to0$, we have
\[
 d_n=x_{n,1}\sin\alpha-|x_n'|\cos\alpha,\quad
 e=(\cos\alpha,e'),\quad |e'|=\sin\alpha.
\]
Set $\nu=(-\sin\alpha,\cos\alpha\,e'/|e'|)$, so that $\nu\cdot e=0$.
On each fixed ball $B_m(0)$, the sets $\Omega_n$ and $\{F_n<0\}$ coincide for all large $n$, where
\[
 F_n(x)=|x_n'+x'|\cos\alpha-(x_{n,1}+x_1)\sin\alpha
 \to F(x):=x\cdot\nu-d_0\quad\text{in }C^3(\overline{B_m(0)}).
\]
Set $H=\{F<0\}$ and define $\Psi_n(x)=x+(F_n(x)-F(x))\mathbf e_1/\sin\alpha$,
where $\mathbf e_1=(1,0,\ldots,0)$. Since $F_n-F$ is independent of $x_1$, we have
\[
 F_n\circ\Psi_n=F,\quad \Psi_n^{\pm1}\to\mathrm{Id}\quad\text{in }C^3(\overline{B_m(0)}).
\]
In both cases, using standard parabolic estimates up to the boundary, we may pass to a further
subsequence such that $u_n(t,\Psi_n(x))\to v(t,x)$ in $C^{1,2}_{\mathrm{loc}}(\mathbb R\times\overline H)$, where
\begin{equation}\label{tf:563}
 v_t=\Delta v+f(v)\quad\text{in }\mathbb R\times H,\quad
 \partial_\nu v=0\quad\text{on }\mathbb R\times\partial H.
\end{equation}
The boundary condition is void if $H=\mathbb R^N$.
Since $u_t>0$, $u_n(0,0)=\lambda$ and $\Psi_n^{-1}(0)\to0$, we have $v_t\geq0$ and $v(0,0)=\lambda$.
For $(t,x)\in K_m\cap(\mathbb R\times\overline H)$, we have $(t,\Psi_n(x))\in K_{m+1,n}$ for all large $n$.
Passing to the limit in \eqref{tf:562} at these points, we obtain
\begin{equation}\label{tf:564}
 \phi(x\cdot e-ct+\mathcal D_2)\leq v(t,x)\leq\phi(x\cdot e-ct+\mathcal D_1),
 \quad(t,x)\in\mathbb R\times\overline H.
\end{equation}
If $H$ is a half-space, extend $v$ evenly across $\partial H$.
The Neumann condition in \eqref{tf:563} gives a classical solution in the whole space.
Since $\nu\cdot e=0$, one has $(x+2(d_0-x\cdot\nu)\nu)\cdot e=x\cdot e$, so \eqref{tf:564} still holds.
Thus $v$ is an almost planar transition front with interfaces $\{x\cdot e=ct\}$.
By \cite[Theorem~3.1]{Berestycki2007} and $v_t\geq0$, we have
$v(t,x)=\psi(x\cdot e-ct)$ for some decreasing profile $\psi$.
Choose $s_0$ such that $\psi(s_0)=\theta$.
Solving $\psi''+c\psi'=0$ on $[s_0,+\infty)$ with $\psi(+\infty)=0$, we find
$\psi'(s_0)=-c\theta=\phi'(0)$.
Uniqueness for the Cauchy problem in \eqref{planart-f} and $v(0,0)=\lambda$ yield
$v(t,x)=\phi(x\cdot e-ct+\phi^{-1}(\lambda))$.
Since $\Psi_n^{-1}\to\mathrm{Id}$ locally in $C^2$ and $e_n\to e$, we deduce from the chain rule that
\[
 \big\|u_n(t,x)-\phi(x\cdot e_n-ct+\phi^{-1}(\lambda))\big\|_{C^{1,2}(K_{m,n})}
 \to0\quad\text{for every }m>0.
\]
Since the initial subsequence was arbitrary, we obtain \eqref{lse3}.
This completes the proof.$\quad\Box$\\
\\
\noindent\textbf{Proof of Theorem \ref{blocked-front-thm}}.
Since $0<\phi<1$, it follows from \eqref{past condition} that
\[
 \sup_{x\in\overline\Omega}|u(t,x)-\phi(x_1-ct)|\to0
 \quad\text{as }t\to-\infty.
\]
Using $u_t>0$, \eqref{tf:560} and \eqref{def block}, we obtain
\[
 \begin{aligned}
 \inf_{t\geq T}u(t,x)&=u(T,x)\to1 &&\quad\text{as }x_1\to-\infty,\\
 \sup_{t\in\mathbb R}u(t,x)&=U(x)\to0 &&\quad\text{as }x_1\to+\infty
 \end{aligned}
\]
for every fixed $T\in\mathbb R$.
As in the proof of \cite[Theorem~1.7]{Hamel2023}, these limits show that $u$ is a
transition front connecting $1$ and $0$ with the sets given by
\eqref{blocked-front-interfaces}. For $s>0$, one has
\[
 \frac{d_\Omega(\Gamma_{-s},\Gamma_0)}{s}=c,\quad
 \frac{d_\Omega(\Gamma_0,\Gamma_s)}{s}=0.
\]
Since $c>0$, $u$ has no global mean speed. This completes the proof.
$\quad\Box$

\section{Geometric conditions for complete propagation and blocking}\label{sectionGeometric}
In this section, we prove Theorems~\ref{pr:large} and~\ref{pr:small}
by adapting the arguments of Hamel and Zhang~\cite{Hamel2023}
to the combustion case.
For sufficiently large $R$, we establish complete propagation
by applying the sliding method to a compactly supported
radial subsolution.
To prove blocking, we employ a variational approach on truncated
domains to construct a stationary upper bound for $u$
that tends to zero as $x_1\to+\infty$.
However, since $f$ vanishes on $[0,\theta]$, the uniform coercivity
estimate with respect to the full $H^1$ norm used in the bistable
case is no longer available.
To overcome this difficulty, we establish a uniform Sobolev
inequality and derive a coercivity estimate in terms of the
$L^2$ norm of the gradient. First of all,
let $u$ and $U$ be as in Theorem~\ref{wellposedness} and \eqref{DefoU}, respectively.
For $z\in\mathbb R$, write $\mathcal F(z)=\int_0^z f(s)\,ds$ and set $F_1=\mathcal F(1)>0$.

\begin{lemma}\label{pr:ball}
There exist $a>0$ and a radial function $\psi\in C^2(\overline{B_a})$ such that
\[
 -\Delta\psi=f(\psi),\quad 0<\psi<1\quad\text{in }B_a\quad\text{and}\quad
 \psi=0\quad\text{on }\partial B_a.
\]
Its radial profile, also denoted by $\psi$, satisfies $\psi(0)>\theta$ and
$\psi'(r)<0$ for $0<r\leq a$.
The extension of $\psi$ by zero is a weak subsolution of $-\Delta v=f(v)$ in $\mathbb R^N$.
\end{lemma}

\begin{proof}
Choose $a>1$ so large that $|B_a|<(1+2F_1)|B_{a-1}|$. We minimize
\[
 I_a(z)=\int_{B_a}\left(\frac{1}{2}|\nabla z|^2-\mathcal F(z)\right)\,dx
\]
over the radial subspace $H^1_{0,\mathrm{rad}}(B_a)$ of $H^1_0(B_a)$.
Since $\mathcal F\leq F_1$, every minimizing sequence is bounded in $H^1_0(B_a)$.
Truncation to $[0,1]$ does not increase $I_a$. Since $\mathcal F$ is Lipschitz
on $[0,1]$, compactness in $L^2(B_a)$ and weak lower semicontinuity of the
Dirichlet integral yield a minimizer $\psi$ with $0\leq\psi\leq1$.
Taking $z_a(x)=\min\{1,a-|x|\}$ and using $\mathcal F\geq0$ on $[0,1]$, we find that
\[
 I_a(\psi)\leq I_a(z_a)
 \leq -F_1|B_{a-1}|+\frac{1}{2}\big(|B_a|-|B_{a-1}|\big)<0.
\]
For $\eta\in C_c^\infty(B_a)$, let $\bar\eta$ denote its
rotational average. By radial symmetry and minimality, we obtain
\[
 \int_{B_a}\big(\nabla\psi\cdot\nabla\eta-f(\psi)\eta\big)\,dx
 =I_a'(\psi)[\bar\eta]=0.
\]
By elliptic regularity, we have $\psi\in C^2(\overline{B_a})$.
Since $\psi\not\equiv0$ and $f$ is Lipschitz on $[0,1]$, the strong maximum
principle applied to $\psi$ and $1-\psi$ yields $0<\psi<1$ in $B_a$.
The radial equation gives
\[
 r^{N-1}\psi'(r)=-\int_0^r s^{N-1}f(\psi(s))\,ds\leq0,\quad 0<r\leq a.
\]
If $\psi(0)\leq\theta$, then $\psi(r)\leq\theta$ for $0\leq r\leq a$,
so $\mathcal F(\psi)\equiv0$ and $I_a(\psi)\geq0$, a contradiction.
Thus $\psi(0)>\theta$. Since $f(\psi(s))>0$ near $s=0$, we have
$\psi'(r)<0$ for every $0<r\leq a$.
Finally, let $\widetilde\psi$ be the extension of $\psi$ by zero.
For every nonnegative $\eta\in C_c^\infty(\mathbb R^N)$,
we obtain by integration by parts
\[
 \int_{\mathbb R^N}\big(\nabla\widetilde\psi\cdot\nabla\eta
 -f(\widetilde\psi)\eta\big)\,dx
 =\psi'(a)\int_{\partial B_a}\eta\,dS\leq0.
\]
This completes the proof.
\end{proof}

\begin{lemma}\label{pr:slide}
Assume that $\alpha>0$ and let $a$ and $\psi$ be as in Lemma~\ref{pr:ball}.
Let $V\in C^2(\overline\Omega)$ satisfy $0<V\leq1$ in $\overline\Omega$ and
\[
 -\Delta V=f(V)\quad\text{in }\Omega,\quad
 \partial_\nu V=0\quad\text{on }\partial\Omega.
\]
If $B_a(z_0)\subset\Omega$ and $V\geq\psi(\cdot-z_0)$ in $B_a(z_0)$
for some $z_0\in\Omega$, then $V\equiv1$ in $\overline\Omega$.
\end{lemma}

\begin{proof}
We follow the sliding argument of Hamel and Zhang \cite[Lemma~3.3]{Hamel2023}.
Extend $\psi$ by zero outside $B_a$ and set
$\psi_z(x)=\psi(x-z)$ for $x,z\in\mathbb R^N$. Denote $z_0=(z_{0,1},z_0')$ and fix
$s>\max\{z_{0,1},L\cos\alpha+a\}$ and $e\in\mathbb S^{N-2}$.
Let $\mathcal P$ be the polygonal path with successive vertices
\[
 z_0,\quad (z_{0,1},0),\quad (s,0),\quad (s,h(s)e).
\]
For $z\in\mathcal P$, set $D_z=\Omega\cap B_a(z)$.
Since $B_a(z_0)\subset\Omega$, we have
\[
 |z_0'|+\sqrt{a^2-t^2}\leq h(z_{0,1}+t),\quad -a<t<a.
\]
Using $h'\geq0$, we deduce that $D_z=B_a(z)$ on the first two segments.
On the last segment, $z=(s,\sigma e)$ with $0\leq\sigma\leq h(s)$.
Since $s-a>L\cos\alpha$, it follows from \eqref{def of Omega}--\eqref{def of h} that
\[
 D_z=\{x\in B_a(z):|x'|<x_1\tan\alpha\}.
\]
For $x\in\partial\Omega\cap B_a(z)$, we obtain
\[
 \nu(x)\cdot(x-z)
 =s\sin\alpha-\sigma\cos\alpha\,e\cdot\frac{x'}{|x'|}
 \geq s\sin\alpha-h(s)\cos\alpha=0.
\]
It follows from Lemma~\ref{pr:ball} and $\nabla\psi(0)=0$ that
$\partial_\nu\psi_z\leq0$ on $\partial\Omega\cap B_a(z)$.
Choose $M>a+\max_{z\in\mathcal P}|z|$ and set
\[
 d_z=V-\psi_z,\quad m(z)=\min_{x\in\overline\Omega\cap\overline{B_M}}d_z(x),
 \quad z\in\mathcal P.
\]
Then $m$ is continuous on $\mathcal P$ and $m(z_0)\geq0$.
Suppose that $m(z)=0$ for some $z\in\mathcal P$.
Since $B_a(z)\subset B_M$ and $d_z=V>0$ on $\overline\Omega\setminus B_a(z)$,
we have $d_z\geq0$ in $\overline\Omega$ and $d_z(x_*)=0$ for some
$x_*\in\overline\Omega\cap B_a(z)$. With $K=\|f'\|_{L^\infty(0,1)}$, we obtain
\[
 -\Delta d_z+K d_z\geq0\quad\text{in }D_z,\quad
 \partial_\nu d_z\geq0\quad\text{on }\partial\Omega\cap B_a(z).
\]
For $\mathbf e_1=(1,0,\ldots,0)$, we have $z+a\mathbf e_1\in\overline{D_z}\cap\partial B_a(z)$
and $d_z(z+a\mathbf e_1)>0$. Thus $d_z\not\equiv0$ in $D_z$.
Since $D_z$ is convex, we deduce from the strong maximum principle that $d_z>0$
in $D_z$. Hence $x_*\in\partial\Omega\cap B_a(z)$, and by the Hopf lemma we have
$\partial_\nu d_z(x_*)<0$, a contradiction.
Since $\mathcal P$ is connected, we have $m>0$ on $\mathcal P$.
Taking $x=z=(s,\sigma e)$, we obtain $V(s,\sigma e)>\psi(0)$ for every
$0\leq\sigma\leq h(s)$ and $e\in\mathbb S^{N-2}$. Thus
\[
 \min_{|x'|\leq h(s)}V(s,x')\geq\psi(0)>\theta\quad\text{and}\quad
 s>\max\{z_{0,1},L\cos\alpha+a\}.
\]
It follows from Lemma \ref{thm uinfty>theta} that $V\equiv1$ in $\overline\Omega$.
This completes the proof.
\end{proof}\\
\\
\noindent\textbf{Proof of Theorem \ref{pr:large}}.
Let $a$ and $\psi$ be as in Lemma~\ref{pr:ball}. Set $R_0=a$ and assume that
$R\geq R_0$. Since $\phi(-\infty)=1>\psi(0)$, we can choose $s>a$ such that
$\phi(a-s)>\psi(0)$. It follows from \eqref{past condition} and $0<\phi<1$
that there exists $t<0$ such that
\[
 \varepsilon:=\sup_{y\in\overline\Omega}|u(t,y)-\phi(y_1-ct)|
 <\phi(a-s)-\psi(0).
\]
Set $z_t=(ct-s,0)$. For every $x\in B_a(z_t)$, we have $x_1<ct+a-s<0$
and $|x'|<a\leq R$. Thus $B_a(z_t)\subset\Omega$.
Using $u_t>0$, $\phi'<0$ and the radial monotonicity of $\psi$, we obtain
\[
 U(x)\geq u(t,x)\geq\phi(a-s)-\varepsilon>\psi(0)\geq\psi(x-z_t),\quad x\in B_a(z_t).
\]
Applying Lemma~\ref{pr:slide} with $V=U$, we deduce that $U\equiv1$
in $\overline\Omega$. Thus $u$ propagates completely in the sense of
\eqref{def compro}. This completes the proof.$\quad\Box$

\begin{lemma}\label{pr:sob}
Let $q=2N/(N-2)$. There exist constants $S>0$ and $\delta>0$,
independent of $\alpha\in[\alpha_*,\pi/2)$ and $r\geq L_*$,
such that every $z\in H^1(C_r)$ with zero trace on $\Gamma_r^+$ satisfies
\begin{gather}
 \|z\|_{L^q(C_r)}\leq S\|\nabla z\|_{L^2(C_r)},\label{pr:sob1}\\
 J_{C_r}(z)-J_{C_r}(0)\geq\frac{1}{4}\|\nabla z\|_{L^2(C_r)}^2
 \quad\text{if }\|\nabla z\|_{L^2(C_r)}\leq\delta.\label{pr:sob2}
\end{gather}
\end{lemma}

\begin{proof}
Let $\widetilde z$ be the extension of $z$ by zero to $\mathcal C$.
Since $z$ has zero trace on $\Gamma_r^+$, we have
$\widetilde z\in H^1(\mathcal C)$. Set $g(x')=|x'|\cot\alpha$, so that
$\mathcal C=\{x\in\mathbb R^N:x_1>g(x')\}$. Define
\[
 Q(x)=(2g(x')-x_1,x'),\quad
 Ez(x)=
 \begin{cases}
 \widetilde z(x) &\text{if }x_1>g(x'),\\
 \widetilde z(Q(x)) &\text{if }x_1<g(x').
 \end{cases}
\]
Since $Q$ is bi-Lipschitz and fixes $\partial\mathcal C$ pointwise,
the two traces coincide on $\partial\mathcal C$. Hence $Ez\in H^1(\mathbb R^N)$.
For $x'\ne0$, we have
\[
 |\det DQ(x)|=1,\quad
 \|DQ(x)\|_{\mathrm{op}}\leq1+2\cot\alpha\leq1+2\cot\alpha_*.
\]
By the chain rule and a change of variables, we obtain
\[
 \|\nabla Ez\|_{L^2(\mathbb R^N)}^2
 \leq\big[1+(1+2\cot\alpha_*)^2\big]\|\nabla z\|_{L^2(C_r)}^2.
\]
Let $S_N$ be the Sobolev constant in $\mathbb R^N$.
It follows from the Sobolev inequality applied to $Ez$ that
\eqref{pr:sob1} holds with $S=S_N\sqrt{1+(1+2\cot\alpha_*)^2}$.
Since $\mathcal F(t)=0$ for $t\leq\theta$ and $\mathcal F(t)\leq F_1$
for all $t\in\mathbb R$, we have
\[
 \mathcal F(t)\leq K|t|^q,\quad t\in\mathbb R,\quad K=F_1\theta^{-q}.
\]
Setting $X=\|\nabla z\|_{L^2(C_r)}$, we deduce from \eqref{pr:sob1} that
\[
 J_{C_r}(z)-J_{C_r}(0)
 =\frac{1}{2}X^2-\int_{C_r}\mathcal F(z)\,dx
 \geq\frac{1}{2}X^2-KS^qX^q.
\]
Taking $\delta=(4KS^q)^{-1/(q-2)}$, we obtain \eqref{pr:sob2}.
This completes the proof.
\end{proof}

\begin{remark}
{\rm
In \eqref{pr:sob2}, the gradient norm on the right-hand side
cannot be replaced by the full $H^1(C_r)$ norm uniformly in $r$.
Take $0\leq\zeta\in C_c^\infty(C_1)$, $\zeta\not\equiv0$,
and $\epsilon>0$ with $\epsilon\|\zeta\|_2<\delta$.
Set $z_r(x)=\epsilon r^{-N/2}\zeta(x/r)$ for $x\in C_r$.
For all sufficiently large $r$, we have $0\leq z_r\leq\theta$.
It follows from the ignition assumption that
$\mathcal F(z_r)\equiv0$. Hence, we obtain
\[
 \|z_r\|_2=\epsilon\|\zeta\|_2,\quad
 J_{C_r}(z_r)-J_{C_r}(0)
 =\frac{\epsilon^2}{2r^2}\|\nabla\zeta\|_2^2.
\]
Thus, as $r\to+\infty$, we have
$\|z_r\|_{H^1(C_r)}\to\epsilon\|\zeta\|_2\in(0,\delta)$,
while the energy difference tends to zero.
}
\end{remark}

\begin{lemma}\label{pr:gap}
Let $R_0$ and $\delta$ be as in Theorem~\ref{pr:large} and Lemma~\ref{pr:sob},
respectively. Set $\omega_d=|B_1^d|$ and $C_A=N\omega_{N-1}L_*^{N-2}$.
For $r\geq L_*$ and $w\in\mathcal H_r$ with
$X:=\|\nabla(w-w_0)\|_{L^2(D_r)}\leq\delta$, we have
\begin{equation}\label{pr:gap1}
 J_{D_r}(w)-J_{D_r}(w_0)\geq\frac{1}{4}X^2-C_2R,\quad C_2=(1+F_1)C_A.
\end{equation}
In particular, $J_{D_r}(w)-J_{D_r}(w_0)\geq\delta^2/8$ whenever $X=\delta$ and
\begin{equation}\label{pr:rstar}
 0<R\leq R_*:=\min\left\{\frac{L_*}{2},\frac{R_0}{2},\frac{\delta^2}{8C_2}\right\}.
\end{equation}
\end{lemma}

\begin{proof}
Set $T_0=L\cos\alpha$. It follows from \eqref{def of h} that
\[
 0\leq h(s)-s\tan\alpha\leq R,\quad h(s)\leq L\sin\alpha,\quad 0\leq s\leq T_0.
\]
Since $h(s)=s\tan\alpha$ for $s\geq T_0$, we have $\mathcal C\subset D$.
Moreover, for $x\in D$ with $0\leq x_1\leq T_0$, we have
$|x|^2<T_0^2+L^2\sin^2\alpha=L^2$. Thus
$A:=D\setminus\mathcal C=D_r\setminus C_r$ for every $r\geq L_*$.
Integrating over the cross sections, we obtain
\[
 |A|=\omega_{N-1}\left(R^{N-1}
 +\int_0^{T_0}\big(h(s)^{N-1}-(s\tan\alpha)^{N-1}\big)\,ds\right).
\]
Since $R<L\leq L_*$ and $T_0\leq L_*$, we deduce from the mean value theorem that
\begin{equation}\label{pr:vol}
 |A|\leq\omega_{N-1}\big(R^{N-1}+(N-1)L_*^{N-2}RT_0\big)\leq C_A R.
\end{equation}
Since $w\in\mathcal H_r$ and $w_0=0$ in $C_r$, we have $w|_{\Gamma_r^+}=0$
and $\|\nabla w\|_{L^2(C_r)}\leq X\leq\delta$. It follows from \eqref{pr:sob2} that
\[
 J_{C_r}(w)-J_{C_r}(w_0)\geq\frac{1}{4}\int_{C_r}|\nabla(w-w_0)|^2\,dx.
\]
On $A$, we have $|\nabla w_0|\leq1$ and $\mathcal F(w_0)\geq0$.
Using Young's inequality and the bound $\mathcal F\leq F_1$ on $\mathbb R$, we obtain
\[
 \frac{1}{2}\big(|\nabla w|^2-|\nabla w_0|^2\big)
 +\mathcal F(w_0)-\mathcal F(w)
 \geq\frac{1}{4}|\nabla(w-w_0)|^2-(1+F_1).
\]
Integrating over $A$ and using the estimate on $C_r$ together with \eqref{pr:vol},
we deduce that
\[
 J_{D_r}(w)-J_{D_r}(w_0)
 \geq\frac{1}{4}X^2-(1+F_1)|A|
 \geq\frac{1}{4}X^2-C_2R.
\]
If $X=\delta$ and \eqref{pr:rstar} holds, then
$\delta^2/4-C_2R\geq\delta^2/8$.
This completes the proof.
\end{proof}

\begin{lemma}\label{pr:min}
Assume that \eqref{pr:rstar} holds. For each $r\geq L_*$, there exists a weak solution
$w_r\in\mathcal H_r$ of
\begin{equation}\label{pr:mixed}
 -\Delta w_r=f(w_r)\quad\text{in }D_r,\quad
 \partial_\nu w_r=0\quad\text{on }\partial D_r\cap\partial\Omega,
\end{equation}
such that $0\leq w_r\leq1$ in $D_r$ and
\begin{equation}\label{pr:norm}
 \|\nabla(w_r-w_0)\|_{L^2(D_r)}<\delta,\quad
 \|w_r\|_{L^q(C_r)}\leq S\delta.
\end{equation}
\end{lemma}

\begin{proof}
Fix $r\geq L_*$ and set
\[
 K_r=\big\{w\in\mathcal H_r:\|\nabla(w-w_0)\|_{L^2(D_r)}\leq\delta\big\}.
\]
The set $K_r$ is closed and convex in $H^1(D_r)$ and contains $w_0$.
For $w\in K_r$, we have $w=w_0=1$ on $\Gamma^-$ in the trace sense.
Since $D_r$ is a bounded Lipschitz domain and $\Gamma^-$ has positive surface
measure, it follows from Poincar\'e's inequality that
\[
 \|w-w_0\|_{L^2(D_r)}
 \leq P_r\|\nabla(w-w_0)\|_{L^2(D_r)}\leq P_r\delta,
\]
where $P_r>0$ is independent of $w$. Thus $K_r$ is bounded in $H^1(D_r)$ and weakly compact.
Let $(v_n)$ be a minimizing sequence for $J_{D_r}$ on $K_r$.
By weak compactness of $K_r$ and compactness in $L^2(D_r)$, we have,
up to a subsequence,
\[
 v_n\rightharpoonup w_r\quad\text{in }H^1(D_r),\quad
 v_n\to w_r\quad\text{in }L^2(D_r)\text{ and almost everywhere in }D_r
\]
for some $w_r\in K_r$. Since $\mathcal F$ is continuous and $\mathcal F\leq F_1$ on $\mathbb R$,
we deduce from Fatou's lemma that
\[
 \int_{D_r}\big(F_1-\mathcal F(w_r)\big)\,dx
 \leq\liminf_{n\to+\infty}\int_{D_r}\big(F_1-\mathcal F(v_n)\big)\,dx.
\]
By weak lower semicontinuity of the Dirichlet integral, we then obtain
\[
 J_{D_r}(w_r)\leq\liminf_{n\to+\infty}J_{D_r}(v_n)
 =\inf_{w\in K_r}J_{D_r}(w).
\]
Thus $w_r$ minimizes $J_{D_r}$ on $K_r$. By \eqref{pr:gap1}, \eqref{pr:rstar}
and $J_{D_r}(w_r)\leq J_{D_r}(w_0)$, we have
\[
 \|\nabla(w_r-w_0)\|_{L^2(D_r)}^2\leq4C_2R\leq\frac{\delta^2}{2}<\delta^2.
\]
Let $\varphi\in H^1(D_r)$ have zero trace on $\Gamma^-\cup\Gamma_r^+$.
Then $w_r+t\varphi\in K_r$ for all sufficiently small $|t|$.
Differentiating $J_{D_r}(w_r+t\varphi)$ at $t=0$, we obtain
\[
 \int_{D_r}\nabla w_r\cdot\nabla\varphi\,dx
 =\int_{D_r}f(w_r)\varphi\,dx.
\]
Thus $w_r$ is a weak solution of \eqref{pr:mixed}.
Set $\varphi_1=\min\{w_r,0\}$ and $\varphi_2=(w_r-1)_+$.
Both functions have zero trace on $\Gamma^-\cup\Gamma_r^+$.
Using them in turn as test functions and recalling the extension of $f$, we obtain
\[
 \|\nabla\varphi_1\|_{L^2(D_r)}^2=0,\quad
 \|\nabla\varphi_2\|_{L^2(D_r)}^2
 =f'(1)\|\varphi_2\|_{L^2(D_r)}^2\leq0.
\]
Applying Poincar\'e's inequality again, we have
\[
 \|\varphi_i\|_{L^2(D_r)}\leq P_r\|\nabla\varphi_i\|_{L^2(D_r)}=0,\quad i=1,2.
\]
Hence $0\leq w_r\leq1$ throughout $D_r$ by interior elliptic regularity.
Since $w_0=0$ in $C_r$ and $w_r|_{\Gamma_r^+}=0$, we deduce from \eqref{pr:sob1} that
\[
 \|w_r\|_{L^q(C_r)}\leq S\|\nabla w_r\|_{L^2(C_r)}
 \leq S\|\nabla(w_r-w_0)\|_{L^2(D_r)}<S\delta.
\]
This completes the proof.
\end{proof}

\begin{lemma}\label{pr:infinite}
Assume that \eqref{pr:rstar} holds. There exists a weak solution
$W\in H^1_{\mathrm{loc}}(\overline D)$ of
\begin{equation}\label{pr:W}
 -\Delta W=f(W)\text{ in }D,\quad W|_{\Gamma^-}=1,\quad
 \partial_\nu W=0\text{ on }\partial\Omega\cap\{x_1>-1\},
\end{equation}
with $0\leq W\leq1$ in $D$, $\|W\|_{L^q(\mathcal C)}\leq S\delta$
and $W(x)\to0$ uniformly as $|x|\to+\infty$ in~$\overline D$.
\end{lemma}

\begin{proof}
Let $w_r$ be as in Lemma~\ref{pr:min}. Since $0\leq w_r\leq1$, it follows from
\eqref{pr:norm} that $(w_r)_{r\geq b}$ is bounded in $H^1(D_b)$ for each
$b\geq L_*$. By compactness and a diagonal argument, there exist
$r_n\to+\infty$ and $W\in H^1_{\mathrm{loc}}(\overline D)$ such that, for every $b\geq L_*$,
\[
 w_{r_n}\rightharpoonup W\quad\text{in }H^1(D_b),\quad
 w_{r_n}\to W\quad\text{in }L^2(D_b).
\]
Thus $0\leq W\leq1$ almost everywhere in $D$. By weak continuity of the trace,
we have $W|_{\Gamma^-}=1$. Since $f$ is Lipschitz on $[0,1]$,
$f(w_{r_n})\to f(W)$ in $L^2(D_b)$. Passing to the limit in the weak
formulation of \eqref{pr:mixed}, we obtain
\[
 \int_D\nabla W\cdot\nabla\varphi\,dx=\int_D f(W)\varphi\,dx
\]
for every $\varphi\in H^1(D)$ with compact support in $\overline D$ and zero trace
on $\Gamma^-$. Indeed, $\varphi$ vanishes on $\Gamma_{r_n}^+$ for all large $n$.
By elliptic regularity, $W$ is continuous on $\overline D\cap\{x_1>-1\}$.
Since $q>2$ and $|w_{r_n}-W|\leq1$, we have
\[
 \|w_{r_n}-W\|_{L^q(C_b)}^q\leq\|w_{r_n}-W\|_{L^2(D_b)}^2\to0
 \quad\text{as }n\to+\infty.
\]
It follows from \eqref{pr:norm} that $\|W\|_{L^q(C_b)}\leq S\delta$.
Letting $b\to+\infty$, we obtain $\|W\|_{L^q(\mathcal C)}\leq S\delta$.
Fix $y\in\overline D$ with $|y|>L+2$. Since $D$ and $\mathcal C$ coincide outside $B_{L+1}$, we have
\[
 E_t:=D\cap B_t(y)=\mathcal C\cap B_t(y),\quad 0<t\leq1.
\]
Let $m\geq2$, $v=W^{m/2}$ and $K=\max_{[0,1]}|f'|$.
Testing \eqref{pr:W} with $\eta^2W^{m-1}$, where $\eta\in C_c^1(B_1(y))$,
and using $f(W)\leq KW$, we obtain
\[
 \frac{4(m-1)}{m}\int_{E_1}\eta^2|\nabla v|^2\,dx
 \leq mK\int_{E_1}\eta^2v^2\,dx
 -4\int_{E_1}\eta v\,\nabla v\cdot\nabla\eta\,dx.
\]
Since $4(m-1)/m\geq2$, we deduce from Young's inequality and the product rule that
\begin{gather*}
 \int_{E_1}\eta^2|\nabla v|^2\,dx
 \leq mK\int_{E_1}\eta^2v^2\,dx+4\int_{E_1}v^2|\nabla\eta|^2\,dx,\\
 \int_{E_1}|\nabla(\eta v)|^2\,dx
 \leq2mK\int_{E_1}\eta^2W^m\,dx+10\int_{E_1}W^m|\nabla\eta|^2\,dx.
\end{gather*}

For $1/2\leq s<t\leq1$, choose a cutoff function $\eta\in C_c^1(B_t(y))$
such that $0\leq\eta\leq1$, $\eta=1$ in $B_s(y)$ and $|\nabla\eta|\leq C/(t-s)$.
For $r>\max\{L_*,|y|+1\}$, we have $\eta v\in H^1(C_r)$ with zero trace
on $\Gamma_r^+$. Setting $\lambda=q/2$ and applying \eqref{pr:sob1} to $\eta v$,
we obtain
\[
 \|W\|_{L^{\lambda m}(E_s)}^m
 \leq S^2\int_{E_1}|\nabla(\eta v)|^2\,dx
 \leq CS^2\big(mK+(t-s)^{-2}\big)\|W\|_{L^m(E_t)}^m.
\]
Set $m_j=q\lambda^j$ and $t_j=(1+2^{-j})/2$ for $j\geq0$.
Taking $(m,s,t)=(m_j,t_{j+1},t_j)$ and using $1<\lambda\leq3$ and
$t_j-t_{j+1}=2^{-j-2}$, we obtain
\[
 \|W\|_{L^{m_{j+1}}(E_{t_{j+1}})}
 \leq (C4^j)^{1/m_j}\|W\|_{L^{m_j}(E_{t_j})},
\]
where $C$ is independent of $j$ and $y$. Since $\lambda>1$, the product
$\prod_{j\geq0}(C4^j)^{1/m_j}$ is finite. By iteration and continuity up to
the lateral boundary, we obtain
\[
 0\leq W(y)\leq\|W\|_{L^\infty(E_{1/2})}\leq C\|W\|_{L^q(E_1)}
 \leq C\|W\|_{L^q(\mathcal C\setminus B_{|y|-1})}\to0
\]
as $|y|\to+\infty$, since $W\in L^q(\mathcal C)$.
This completes the proof.
\end{proof}\\
\\
\noindent\textbf{Proof of Theorem \ref{pr:small}}.
Let $R_*$ be as in \eqref{pr:rstar}. This choice is independent of $L$ and $\alpha$.
Assume that $0<R\leq R_*$, $\alpha_*\leq\alpha<\pi/2$ and $R<L\leq L_*$,
and let $W$ be as in Lemma~\ref{pr:infinite}. Since $0<\phi<1$ and $\phi'<0$,
it follows from \eqref{past condition} that
\[
 \sup_{x\in D}u(t,x)\leq\phi(-1-ct)
 +\sup_{x\in\overline\Omega}|u(t,x)-\phi(x_1-ct)|\to0
 \quad\text{as }t\to-\infty.
\]
Thus $u\leq\theta$ in $(-\infty,t_-]\times D$ for some $t_-<0$.
By the ignition assumption and \eqref{pr:W}, we have
\[
 (\partial_t-\Delta)(u-W)=f(u)-f(W)=-f(W)\leq0
 \quad\text{in }(-\infty,t_-]\times D.
\]
Fix $s<t_-$ and set $b_s=\sup_{x\in D}u(s,x)$ and $z=(u-W-b_s)_+$ on $[s,t_-]\times D$.
Then $z(s,\cdot)=0$ and $z$ has zero trace on $\Gamma^-$ since $u\leq1=W$ there.
For $J>1$, choose a cutoff function $\chi_J\in C_c^1(B_{2J})$ such that
$0\leq\chi_J\leq1$, $\chi_J=1$ in $B_J$ and $|\nabla\chi_J|\leq C/J$. Set
\[
 p(x)=e^{-\sqrt{1+|x|^2}},\quad q_J=p\chi_J,\quad
 Y_J(t)=\int_D q_J^2z(t,x)^2\,dx.
\]
Testing the inequality for $u-W$ with $q_J^2z$ and using the homogeneous
Neumann conditions on $\partial\Omega\cap\{x_1>-1\}$, we obtain
\[
 \frac{1}{2}Y_J'(t)+\int_Dq_J^2|\nabla z|^2\,dx
 \leq-2\int_D q_Jz\,\nabla q_J\cdot\nabla z\,dx.
\]
By Young's inequality, we have $Y_J'(t)\leq4\int_Dz^2|\nabla q_J|^2\,dx$.
Since $0\leq z\leq1$ and $|\nabla p|\leq p$, we deduce from
$|\nabla q_J|^2\leq2q_J^2+2p^2|\nabla\chi_J|^2$ that
\begin{equation}\label{pr:comp}
 Y_J'(t)\leq8Y_J(t)+\frac{C}{J^2}\int_{D\setminus B_J}p^2\,dx,\quad Y_J(s)=0.
\end{equation}
Here $C$ is independent of $J$. For fixed $s\leq t\leq t_-$, we deduce from
Gronwall's inequality and $p\in L^2(D)$ that
\[
 0\leq\int_{D\cap B_J}p^2z(t,x)^2\,dx\leq Y_J(t)
 \leq\frac{C(e^{8(t-s)}-1)}{J^2}\int_{D\setminus B_J}p^2\,dx
 \to0\quad\text{as }J\to+\infty.
\]
Thus $u\leq W+b_s$ on $[s,t_-]\times D$. Since $b_s\to0$ as $s\to-\infty$,
we obtain $u\leq W$ for $t\leq t_-$.
For $t\geq t_-$, set $z=(u-W)_+$ and define $Y_J$ as before. Then $Y_J(t_-)=0$.
Since $(f(u)-f(W))z\leq Kz^2$ with $K=\max_{[0,1]}|f'|$, we obtain
\eqref{pr:comp} with $s=t_-$ and $8+2K$ in place of $8$.
Applying Gronwall's inequality again and letting $J\to+\infty$, we get
$u\leq W$ for $t\geq t_-$. Letting $t\to+\infty$ and using continuity up to the
lateral boundary, we deduce that $0<U\leq W$ on $\overline\Omega\cap\{x_1>-1\}$.
By Lemma~\ref{pr:infinite}, we can choose $b>L$ such that $W\leq\theta$ on
$\overline{\mathcal C}\setminus B_b$. For $\rho>b$, set
\[
 \varepsilon_\rho=\max_{\overline{\mathcal C}\cap\partial B_\rho}W,\quad
 H_\rho(x)=\theta\left(\frac{b}{|x|}\right)^{N-2}+\varepsilon_\rho.
\]
Since $f(W)=0$ in $A_\rho=\mathcal C\cap(B_\rho\setminus\overline{B_b})$,
both $W$ and $H_\rho$ are harmonic there. On the lateral boundary,
we have $\partial_\nu W=0$ by \eqref{pr:W} and $\partial_\nu H_\rho=0$ since
$x\cdot\nu(x)=0$. Testing the equation for $W-H_\rho$ with $(W-H_\rho)_+$,
which vanishes on both spherical faces, we obtain $W\leq H_\rho$ in $A_\rho$.
Letting $\rho\to+\infty$ and using $\varepsilon_\rho\to0$, we obtain
\begin{gather*}
 0<U(x)\leq W(x)\leq\theta\left(\frac{b}{|x|}\right)^{N-2},
 \quad x\in\overline{\mathcal C},\quad |x|\geq b,\\
 0\leq\sup_{\substack{x\in\overline\Omega\\ x_1\geq a}}U(x)
 \leq\theta\left(\frac{b}{a}\right)^{N-2}\to0\quad\text{as }a\to+\infty.
\end{gather*}
Thus $u$ is blocked in the sense of \eqref{def block}. This completes the proof.$\quad\Box$

\section*{Acknowledgements}

The first and fourth authors were supported by National Natural Science Foundation of China (No. 12471164, 12071193). The second were supported by National Natural Science Foundation of China (No. 12501219), China Postdoctoral Science Foundation (No. 2025M773066), Natural Science Basic Research Program of Shaanxi (No. 2025JC-YBQN-010), and Postdoctoral Research Project of Shaanxi Province, China (No. 2024BSHSDZZ165). The third author was supported by National Natural Science Foundation of China (No. 12671234, 12171120).

\section*{Conflict of interest}

All authors declare no conflicts of interest in this paper.

\section*{Data availability statement}

No data was used and no new data was generated in this study.

\end{document}